\documentclass[11pt]{amsart}
\usepackage{amsmath,amssymb,amsthm,times}
\usepackage{mathtools,mathrsfs,microtype}
\usepackage{xcolor}
\definecolor{journalblue}{RGB}{31,65,97}
\usepackage[colorlinks=true,linkcolor=journalblue,citecolor=journalblue,urlcolor=journalblue]{hyperref}

\numberwithin{equation}{section}
\theoremstyle{plain}
\newtheorem{theorem}{Theorem}[section]
\newtheorem{lemma}[theorem]{Lemma}
\newtheorem{proposition}[theorem]{Proposition}
\newtheorem{corollary}[theorem]{Corollary}
\theoremstyle{remark}
\newtheorem{remark}[theorem]{Remark}

\allowdisplaybreaks[4]
\newcommand{\R}{\mathbb{R}}
\newcommand{\La}{\mathcal{L}}
\DeclareMathOperator{\sech}{sech}
\hypersetup{pdftitle={Classification of positive solutions of the planar cubic Schrodinger equation decaying in one direction},
  pdfauthor={Juncheng Wei and Wen Yang}}

\begin{document}
\title[Positive solutions of the planar cubic Schr\"odinger equation]
{Classification of positive solutions of the planar cubic Schr\"odinger equation decaying in one direction}

\author[J.C. Wei]{Juncheng Wei}
\address{Juncheng Wei, Department of Mathematics, The Chinese University of Hong Kong, Shatin,
New Territories, Hong Kong}
\email{wei@math.cuhk.edu.hk}
\author[W. Yang]{Wen Yang}
\address{Wen Yang, Department of Mathematics, University of Macau, Taipa, Macau, China}
\email{wenyang@um.edu.mo}
\date{}

\begin{abstract}
We classify all positive classical solutions of the planar stationary cubic Schr\"odinger equation \(-\Delta u + u = u^3\) in \(\R^2\) that decay to zero as \(|x| \to \infty\), uniformly in \(y \in \R\). Every such solution is, up to translation in \(\R^2\), either the radial ground state, the one-dimensional ground state, or a member of Dancer's family of \(y\)-periodic solutions. Furthermore, the periodic solutions are uniquely determined up to translation by their Hamiltonian \(H \in (0, \frac{4}{3})\), and their least period in \(y\) is a real-analytic, strictly decreasing function of \(H\) ranging from \(\infty\) as \(H \to 0^+\) to \(\frac{2\pi}{\sqrt{3}}\) as \(H \to (\frac{4}{3})^-\). This is the first classification result for semilinear elliptic equations with one directional decaying.
\end{abstract}
\subjclass[2020]{35J61, 35B10, 35B06}
\keywords{Stationary Schr\"odinger equation, periodic solutions, Hamiltonian identity, classification}
\maketitle

\section{Introduction}\label{sec:intro}

In this paper we classify all positive solutions \(u \in C^2(\R^2)\) of the planar stationary cubic Schr\"odinger equation
\begin{equation}\label{eq:pde}
 -\Delta u + u = u^3 \qquad \text{in } \R^2
\end{equation}
that decay to zero in the \(x\)-direction uniformly with respect to \(y\):
\begin{equation}\label{eq:decay}
 \lim_{R\to\infty}\ \sup_{\{(x,y)\in\R^2 : |x|\ge R\}} u(x,y) = 0.
\end{equation}
Three families of positive solutions satisfying~\eqref{eq:pde}--\eqref{eq:decay} are classical. First, if \(\lim_{|(x,y)|\to\infty} u(x,y) = 0\), then by Gidas, Ni and Nirenberg~\cite{GNN} and Kwong~\cite{K}, \(u\) is a translate of the unique positive radial ground state \(Q(\sqrt{x^2+y^2})\), where \(Q \in C^2([0,\infty))\) solves \(Q'' + \frac{1}{r}Q' - Q + Q^3 = 0\) with \(Q'(0) = 0\) and \(\lim_{r\to\infty} Q(r) = 0\). Second, any \(y\)-independent solution is a translate in \(x\) of the one-dimensional ground state
\[
 w(x) = \sqrt{2}\,\sech x.
\]
Third, interpolating between \(w\) and \(Q\) is Dancer's branch of \(y\)-periodic positive solutions~\cite[Theorem~1 and Section~2]{D}. Since the linearized operator \(-\partial_x^2 + 1 - 3w^2\) on \(L^2(\R)\) has a unique negative eigenvalue \(-3\) with positive even eigenfunction \(\phi(x) = \sech^2 x\), a continuum of \(y\)-periodic solutions bifurcates from \(w\) at period \(\frac{2\pi}{\sqrt{3}}\). For large periods, Malchiodi~\cite[Proposition~3.1 and Corollary~3.2]{Mal} constructed \(y\)-periodic solutions approximating an infinite array of translates of \(Q\) along the \(y\)-axis (see also~\cite{BW,ALW}).

A natural question is whether~\eqref{eq:pde}--\eqref{eq:decay} admits any positive solutions outside these three families, and whether the periodic solutions form a unique monotone curve. A central invariant is Gui's Hamiltonian~\cite[Theorem~1.2]{GuiH},
\begin{equation}\label{eq:H}
 H[u] = \int_{-\infty}^{\infty}\left(\frac{u_x^2 - u_y^2}{2} + V(u)\right)dx,
 \qquad V(s) = \frac{s^2}{2} - \frac{s^4}{4}.
\end{equation}
Gui, Malchiodi and Xu~\cite[Proposition~2]{GMX} proved that under~\eqref{eq:decay}, \(H[u]\) is finite and independent of \(y \in \R\), with \(H[Q] = 0\) and \(H[w] = \frac{4}{3}\). Using the moving-plane method, they showed~\cite[Theorems~3 and~4]{GMX} that \(u\) is symmetric and strictly monotone in \(x\) about some vertical line whenever \(H[u] \ne 0\) or \(u\) is even in \(y\), and conjectured~\cite[p.~1024]{GMX} that \(H[u] = 0\) forces \(u\) to be a translate of \(Q\). Farina, Malchiodi and Rizzi verified this conjecture under the extra decay assumption \(\lim_{y\to+\infty} u(x_0, y) = 0\) for some \(x_0 \in \R\)~\cite[Theorem~1.13 and Remark~1.14]{FMR} or \(\lim_{|y|\to\infty} u_y(x,y) = 0\) for all \(x \in \R\)~\cite[Proposition~5.5]{FMR}.

The question of nonperiodic solutions is further explored by higher-dimensional phenomena. Pol\'a\v{c}ik and Valdebenito constructed entire solutions decaying uniformly in \(x \in \R^N\) and quasiperiodic in \(y \in \R\), first in heterogeneous equations~\cite{PVK} and later in autonomous equations in \(\R^{N+1}\) for \(N \ge 2\)~\cite[Theorem~2.1]{PV},~\cite[Theorems~1.1 and~1.2]{PV2}, using ground states in \(\R^N\) of Morse index at least two. In the planar case \(N = 1\), \(w\) has Morse index one~\cite[Section~1]{PV2}, leaving open whether any nonperiodic positive solutions exist besides translates of \(Q\) (the multiple-end solutions in~\cite{Mal,DPKPW} escape every strip \(\{(x,y)\in\R^2 : |x|\le R\}\) and do not satisfy~\eqref{eq:decay}).

Even for \(y\)-periodic solutions, a global description of Dancer's branch remained incomplete. By~\cite[Theorem~1.2]{FMR}, every \(y\)-dependent periodic positive solution is, after an \(x\)-translation, even and strictly decreasing in \(|x|\). We call a positive solution \(U \in C^2(\R^2)\) of~\eqref{eq:pde}--\eqref{eq:decay} a \emph{symmetric periodic solution} if it has least period \(2L > 0\) in \(y\), attains its maximum at \((0,0)\), and satisfies
\[
 \begin{gathered}
 U(-x,y) = U(x,-y) = U(x,y) \quad ((x,y)\in\R^2), \\
 U_x(x,y) < 0 \ (x > 0), \qquad U_y(x,y) < 0 \ (0 < y < L).
 \end{gathered}
\]
Allain and Beaulieu~\cite[Theorem~1.2]{AB} proved that symmetric periodic solutions lie on the primary bifurcation continuum, established uniqueness near period \(\frac{2\pi}{\sqrt{3}}\), and extracted a continuous branch to arbitrarily large periods; in~\cite{AB2} they proved large-period uniqueness under a peak-separation condition. Alessio and Montecchiari~\cite[Theorem~1.1]{AM} obtained existence for every \(H \in (0, \frac{4}{3})\), and Malchiodi~\cite[Lemma~7.1]{Mal} proved that \(H\) decreases with the period when the period is large (see also~\cite[Remark~6]{GuiC},~\cite[Remarks~17 and~19]{GMX}). Global uniqueness for prescribed Hamiltonian or period, and strict monotonicity of the period along the full branch, remained open.

In this paper we settle both problems completely. Our first main theorem establishes global uniqueness, real-analytic parametrization by \(H\), and strict monotonicity of the least period for symmetric periodic solutions.

\begin{theorem}\label{th:branch}
For each \(H \in (0, \frac{4}{3})\), there exists a unique symmetric periodic solution \(U_H \in C^2(\R^2)\) of~\eqref{eq:pde}--\eqref{eq:decay} satisfying \(H[U_H] = H\), and \(\{U_H : 0 < H < \frac{4}{3}\}\) exhausts all symmetric periodic solutions. Moreover, the least period \(P(H)\) of \(U_H\) in \(y\) is a real-analytic, strictly decreasing function on \((0, \frac{4}{3})\) satisfying \(\lim_{H\to 0^+} P(H) = \infty\) and \(\lim_{H\to (\frac{4}{3})^-} P(H) = \frac{2\pi}{\sqrt{3}}\).
\end{theorem}

Without assuming any symmetry, monotonicity, or periodicity in \(y\), our second main result classifies all positive solutions of~\eqref{eq:pde}--\eqref{eq:decay}.

\begin{theorem}\label{th:main}
Let \(u \in C^2(\R^2)\) be a positive solution of~\eqref{eq:pde} satisfying~\eqref{eq:decay}. Then \(H[u] \in [0, \frac{4}{3}]\), and up to a translation in \(\R^2\), \(u\) coincides with one of the following solutions:
\[
 \begin{array}{rcl}
 H[u] = 0 &:& u(x,y) = Q\bigl(\sqrt{x^2+y^2}\bigr),\\[2pt]
 0 < H[u] < \frac{4}{3} &:& u(x,y) = U_{H[u]}(x,y),\\[2pt]
 H[u] = \frac{4}{3} &:& u(x,y) = \sqrt{2}\,\sech x.
 \end{array}
\]
Conversely, every function on this list satisfies~\eqref{eq:pde}--\eqref{eq:decay}; its center in \(x\) is unique, while the \(y\)-coordinate of a maximum is unique for \(Q\) and unique modulo \(P(H[u])\) for \(U_{H[u]}\).
\end{theorem}

In particular, Theorem~\ref{th:main} confirms the conjecture of~\cite{GMX} and rules out quasiperiodic or other nonperiodic positive solutions besides translates of \(Q\). Combining Theorems~\ref{th:branch} and~\ref{th:main} also determines the exact number of \(T\)-periodic solutions.

\begin{corollary}\label{cor:period}
Let \(T > 0\). Apart from translates of \(w\), the positive \(T\)-periodic solutions of~\eqref{eq:pde}--\eqref{eq:decay}, modulo translations in \(\R^2\), are in bijection with integers \(m\) satisfying \(1 \le m < \frac{T\sqrt{3}}{2\pi}\). The solution corresponding to \(m\) has least period \(\frac{T}{m}\) and exactly \(m\) local maxima in \(\R \times [y_0, y_0 + T)\) for every \(y_0 \in \R\).
\end{corollary}
\begin{proof}
By Theorems~\ref{th:branch} and~\ref{th:main}, any \(y\)-dependent \(T\)-periodic positive solution is a translate of \(U_H\) with \(T = m P(H)\) for some integer \(m \ge 1\). Since \(P\) maps \((0, \frac{4}{3})\) bijectively onto \((\frac{2\pi}{\sqrt{3}}, \infty)\), the equation \(P(H) = \frac{T}{m}\) has a unique solution \(H \in (0, \frac{4}{3})\) if and only if \(1 \le m < \frac{T\sqrt{3}}{2\pi}\).
\end{proof}

When \(T \le \frac{2\pi}{\sqrt{3}}\), the nonexistence of \(y\)-dependent \(T\)-periodic positive solutions also follows from Dolbeault, Esteban and Loss~\cite[Corollary~1.3]{DEL} via \(\varphi(s,\theta) = a\,u(as, a\theta)\) with \(a = \frac{T}{2\pi}\) on \(\R \times \mathbb{S}^1\).

We now outline the organization of the paper. After collecting a priori bounds, Hamiltonian identities, and uniform asymptotics for symmetric periodic solutions in Section~\ref{sec:pre}, we prove in Section~\ref{sec:rad} that \(Q\) provides a sharp pointwise upper bound for every positive entire solution \(u\) of~\eqref{eq:pde}: putting \(M = Q(0)\) and \(F(Q(r)) = Q'(r)^2\), we show \(u \le M\) and \(|\nabla u|^2 \le F(u)\) in \(\R^2\), with equality at a single point only for translates of \(Q\) (Theorem~\ref{th:rad}). For every other solution, \((u, u_x, u_y)\) takes values in the open domain
\begin{equation}\label{eq:ball}
 \mathcal{O} = \bigl\{(a,p,q) \in \R^3 : 0 < a < M,\ p^2 + q^2 < F(a)\bigr\}.
\end{equation}

Sections~\ref{sec:order}--\ref{sec:evaluation} analyze the continuous family \(\{U_\omega : 0 < \omega < \sqrt{3}\}\) of Dancer~\cite{D} and Allain--Beaulieu~\cite{AB}. Writing \(f(x) = U(x,0)\), \(g = -\frac{f'}{x}\), and \(k(x) = -U_{yy}(x,0) > 0\), we establish in Section~\ref{sec:order} the positivity of all \(\Gamma\)-derivatives (\(\Gamma = -\frac{1}{x}\partial_x\)) of \(f, g, k, g - k\) together with \((\log g)_{xy} > 0\) and \((\log(-U_y))_{xy} > 0\) on \((0,\infty) \times (0,L)\). Combined with the derivative-ratio bound \(g\Gamma^2 g/(\Gamma g)^2 < \frac{5}{3}\) proved in Appendix~\ref{sec:moments}, this yields in Section~\ref{sec:coercivity} the strict positivity of \(A_f = -\partial_x^2 + 1 - 3f^2\) on \(\{\varphi \in H^1(0,\infty) : \int_0^\infty k\varphi\,dx = 0\}\) (Theorem~\ref{th:coercivity}). In Section~\ref{sec:branch}, this spectral gap yields a global real-analytic parametrization \(\{U_H : 0 < H < \frac{4}{3}\}\) with strictly decreasing half-period \(L(H)\) and Morse index one for \(-\Delta + 1 - 3U_H^2\) on \(\R \times (0, L(H))\). Section~\ref{sec:evaluation} uses nodal-domain arguments to prove that evaluation at the origin, \(\Psi(U) = (U(0,0), U_x(0,0), U_y(0,0))\), is a global real-analytic diffeomorphism from the family \(\mathcal{M}\) of spatial translates of \(\{U_H : 0 < H < \frac{4}{3}\}\) and \(w\) onto \(\mathcal{O}\) (Proposition~\ref{prop:evaluation}).

Finally, Section~\ref{sec:comparison} proves Theorems~\ref{th:branch} and~\ref{th:main} by comparing \(R_u(x,y) = \int_x^\infty u_x(t,y)u_y(t,y)\,dt\) with the function \(R_c(u, u_x, u_y)\) defined via \(\Psi^{-1}\). Showing that \((\partial_p R_c, \partial_q R_c) \ne (0,0)\) on \(\mathcal{O}\) and \(R_c \in C(\overline{\mathcal{O}})\), we obtain \(|\Delta S| \le C|\nabla S|\) for \(S = R_u - R_c(u, u_x, u_y)\). The strong maximum principle forces \(S \equiv 0\), hence \(D^2 u = M_c(u, u_x, u_y)\), and ODE uniqueness along rays identifies \(u\) in \(\mathcal{M}\). As a byproduct of Section~\ref{sec:order}, Appendix~\ref{app:height} proves \(2 < Q(0) < \frac{4}{\sqrt{3}}\).

\section{Preliminaries}\label{sec:pre}

We first state the universal \(L^\infty(\R^2)\) bound of Pol\'a\v{c}ik, Quittner and Souplet~\cite[Theorem~2.1 and Corollary~2.1]{PQS} and the exponential decay in \(x\) of Busca and Felmer~\cite[Lemma~2.1]{BF} and Gui, Malchiodi and Xu~\cite[Lemma~7]{GMX}.

\begin{lemma}\label{lem:decay}
There exists a universal constant \(M_0 > 0\) such that every positive solution \(u \in C^2(\R^2)\) of~\eqref{eq:pde} satisfies \(u \le M_0\) in \(\R^2\). If \(u\) also satisfies~\eqref{eq:decay}, then for every \(\eta \in (0,1)\) there exists \(C_\eta > 0\) such that \(u(x,y) + |\nabla u(x,y)| + |D^2 u(x,y)| \le C_\eta e^{-\eta|x|}\) for all \((x,y) \in \R^2\).
\end{lemma}

Next we recall the divergence identities and Hamiltonian invariants established by Gui~\cite[Theorem~1.2 and Corollary~1.3]{GuiH} and Gui, Malchiodi and Xu~\cite[Propositions~2 and~6, and Lemma~8]{GMX}.

\begin{lemma}\label{lem:flux}
Let \(u \in C^2(\R^2)\) be a positive solution of~\eqref{eq:pde}, and set \(E_u = \frac{1}{2}(u_x^2 - u_y^2) + V(u)\), where \(V(s) = \frac{s^2}{2} - \frac{s^4}{4}\). Then
\begin{equation}\label{eq:localflux}
 \partial_y E_u = \partial_x(u_x u_y), \qquad
 \partial_y(u_x u_y) = \partial_x\bigl(2V(u) - E_u\bigr) \qquad \text{in } \R^2.
\end{equation}
If in addition \(u\) satisfies~\eqref{eq:decay}, then \(H[u] = \int_{-\infty}^{\infty} E_u(x,y)\,dx\) is finite and independent of \(y \in \R\), \(\int_{-\infty}^{\infty} u_x(x,y)u_y(x,y)\,dx = 0\) for all \(y \in \R\), \(H[Q] = 0\), and \(H[w] = \frac{4}{3}\).
\end{lemma}

The existence, monotonicity, and uniqueness of the radial ground state \(Q\) follow from Weinstein~\cite[Section~II]{Wein}, Gidas, Ni and Nirenberg~\cite[Theorem~2]{GNN}, and Kwong~\cite[Theorem~1]{K}.

\begin{lemma}\label{lem:radial-foundation}
There exists a unique positive radial solution \(Q \in C^2([0,\infty))\) of~\eqref{eq:pde} with \(\lim_{r\to\infty} Q(r) = 0\); moreover, \(Q'(0) = 0\) and \(Q'(r) < 0\) for \(r > 0\). Every positive solution \(u \in C^2(\R^2)\) of~\eqref{eq:pde} with \(\lim_{|(x,y)|\to\infty} u(x,y) = 0\) satisfies \(u(x,y) = Q(|(x,y) - c|)\) for a unique \(c \in \R^2\).
\end{lemma}

Extending Malchiodi~\cite[Corollary~3.2]{Mal} and Dancer~\cite[Section~2]{D}, we now establish uniform exponential decay in \(x\) and large-period convergence to \(Q\) for arbitrary symmetric periodic solutions.

\begin{lemma}\label{lem:large-period}
For each \(\eta \in (0,1)\), there exists \(C_\eta > 0\) such that every symmetric periodic solution \(U \in C^2(\R^2)\) of~\eqref{eq:pde}--\eqref{eq:decay} satisfies
\[
 U(x,y) + |\nabla U(x,y)| + |D^2 U(x,y)| \le C_\eta e^{-\eta|x|} \qquad \text{for all } (x,y) \in \R^2.
\]
Moreover, if \(\{U_j\}_{j=1}^\infty\) are symmetric periodic solutions of~\eqref{eq:pde}--\eqref{eq:decay} with half-periods \(L_j \to \infty\), then \(U_j(x,y) \to Q(\sqrt{x^2 + y^2})\) in \(C^2_{\mathrm{loc}}(\R^2)\).
\end{lemma}
\begin{proof}
Whenever \(U \in C^2(\Omega)\) solves~\eqref{eq:pde} on an open set \(\Omega \subset \R^2\) and \(\varphi \in C^2(\Omega)\) is a positive solution of \((-\Delta + 1 - 3U^2)\varphi = 0\), integrating \(|\nabla\zeta|^2 - \varphi^2|\nabla(\zeta/\varphi)|^2 = \nabla(\zeta^2/\varphi)\cdot\nabla\varphi\) by parts yields, for every \(\zeta \in C_c^\infty(\Omega)\),
\begin{equation}\label{eq:picone-stability}
 \int_{\Omega} \bigl(|\nabla\zeta|^2 + (1 - 3U^2)\zeta^2\bigr)\,dx\,dy
 = \int_{\Omega} \varphi^2\left|\nabla\left(\frac{\zeta}{\varphi}\right)\right|^2 dx\,dy \ge 0.
\end{equation}
We claim that no bounded positive solution \(\tilde{u} \in C^2(\R^2)\) of~\eqref{eq:pde} can satisfy
\begin{equation}\label{eq:global-stability}
 \int_{\R^2} \bigl(|\nabla\zeta|^2 + (1 - 3\tilde{u}^2)\zeta^2\bigr)\,dx\,dy \ge 0 \qquad \text{for all } \zeta \in C_c^\infty(\R^2).
\end{equation}
Indeed, for \(R > 1\) take the radial Lipschitz cutoff \(\chi_R\) equal to \(1\) on \(B_R(0)\), \(0\) on \(\R^2 \setminus B_{R^2}(0)\), and \(\frac{2\log R - \log|(x,y)|}{\log R}\) on \(B_{R^2}(0) \setminus B_R(0)\). Testing~\eqref{eq:global-stability} with \(\zeta = \chi_R\tilde{u}\) (by approximation) and integrating \(-\Delta\tilde{u} + \tilde{u} = \tilde{u}^3\) against \(\chi_R^2\tilde{u}\) using \(|\nabla(\chi_R\tilde{u})|^2 = \nabla\tilde{u}\cdot\nabla(\chi_R^2\tilde{u}) + \tilde{u}^2|\nabla\chi_R|^2\) gives
\[
 2\int_{B_R(0)} \tilde{u}^4\,dx\,dy
 \le \int_{\R^2} \tilde{u}^2|\nabla\chi_R|^2\,dx\,dy
 \le \frac{2\pi\|\tilde{u}\|_{L^\infty(\R^2)}^2}{\log R} \to 0 \qquad (R \to \infty),
\]
contradicting \(\tilde{u} > 0\).

It follows that \(\sup_{\{(x,y)\in\R^2 : |x|\ge R\}} U(x,y) \to 0\) as \(R \to \infty\) uniformly over all symmetric periodic solutions \(U\). Otherwise, there exist \(\delta > 0\), symmetric periodic solutions \(U_j\), and points \((x_j, y_j)\) with \(x_j \to +\infty\) and \(U_j(x_j, y_j) \ge \delta\). By Lemma~\ref{lem:decay} and interior elliptic estimates, \(\tilde{u}_j(x,y) = U_j(x + x_j, y + y_j)\) subconverges in \(C^2_{\mathrm{loc}}(\R^2)\) to a bounded positive solution \(\tilde{u}\) of~\eqref{eq:pde}. Since \(-\partial_x U_j > 0\) on \(\{(x,y)\in\R^2 : x > 0\}\), applying~\eqref{eq:picone-stability} to \(\tilde{u}_j\) on \(\{(x,y)\in\R^2 : x > -x_j\}\) and letting \(j \to \infty\) yields~\eqref{eq:global-stability}, a contradiction.

For any \(\eta \in (0,1)\), choose \(R_\eta > 0\) independent of \(U\) such that \(U^2 \le 1 - \eta^2\) for \(|x| \ge R_\eta\). On \(\{(x,y)\in\R^2 : x \ge R_\eta\}\), the barrier \(\bar{u}(x) = M_0 e^{-\eta(x - R_\eta)}\) satisfies \((-\Delta + \eta^2)(\bar{u} - U) = (1 - \eta^2 - U^2)U \ge 0\), \(\bar{u}(R_\eta) \ge U(R_\eta, y)\), and \(\lim_{x\to\infty}(\bar{u} - U) = 0\). By the maximum principle, evenness in \(x\), and interior Schauder estimates on \(B_1(x,y)\), we obtain \(U(x,y) + |\nabla U(x,y)| + |D^2 U(x,y)| \le C_\eta e^{-\eta|x|}\).

Finally, let \(U_j\) have half-periods \(L_j \to \infty\). We claim that
\begin{equation}\label{eq:large-period-y}
 \lim_{R\to\infty}\ \sup_{\{j\in\mathbb{N} : L_j \ge 2R\}}\ \sup_{\{(x,y)\in\R^2 : R \le |y| \le L_j\}} U_j(x,y) = 0.
\end{equation}
By symmetry and monotonicity, \(U_j(x,y) \le U_j(0,R)\) for \(R \le |y| \le L_j\). If~\eqref{eq:large-period-y} failed, then for some \(\delta > 0\), \(R_k \to \infty\), and \(L_{j_k} \ge 2R_k\) we would have \(U_{j_k}(0, R_k) \ge \delta\); since \(-\partial_y U_{j_k} > 0\) on \(\R \times (0, L_{j_k})\), the shifts \(U_{j_k}(x, y + R_k)\) would subconverge in \(C^2_{\mathrm{loc}}(\R^2)\) to a bounded positive solution satisfying~\eqref{eq:global-stability}, a contradiction. Since \(0 \le -\Delta U_j(0,0) = U_j(0,0)^3 - U_j(0,0)\) gives \(U_j(0,0) \ge 1\), every subsequence of \(\{U_j\}\) subconverges in \(C^2_{\mathrm{loc}}(\R^2)\) to a positive even solution \(U_\infty\) of~\eqref{eq:pde} decaying to \(0\) as \(|(x,y)| \to \infty\) by uniform \(x\)-decay and~\eqref{eq:large-period-y}. By Lemma~\ref{lem:radial-foundation}, \(U_\infty(x,y) = Q(\sqrt{x^2+y^2})\), so the entire sequence converges to \(Q\).
\end{proof}

Next we make use of the continuous one-parameter family of symmetric periodic solutions bifurcating from \(w\), due to Dancer~\cite[Theorem~1]{D} and Allain and Beaulieu~\cite[Theorem~1.2(iv)]{AB}.

\begin{proposition}\label{prop:AB-continuum}
There exists a family \(\{U_\omega : 0 < \omega < \sqrt{3}\}\) of symmetric periodic solutions of~\eqref{eq:pde}--\eqref{eq:decay} with half-period \(L_\omega = \frac{\pi}{\omega}\) such that \(\omega \mapsto U_\omega(\frac{\cdot}{\omega}, \frac{\cdot}{\omega})\) is continuous from \((0,\sqrt{3})\) into \(H^1(\R \times (-\pi,\pi)) \cap L^\infty(\R \times (-\pi,\pi))\) and \(\lim_{\omega\to\sqrt{3}^-} \|U_\omega - w\|_{L^\infty(\R^2)} = 0\).
\end{proposition}

We conclude this section with a two-mode asymptotic expansion as \(x \to \infty\).

\begin{lemma}\label{lem:asymptotic-decay}
Let \(U \in C^2(\R^2)\) be a symmetric periodic solution of~\eqref{eq:pde}--\eqref{eq:decay} of half-period \(L = \frac{\pi}{\omega}\) (\(\omega \in (0, \sqrt{3})\)), and set \(\kappa_n = \sqrt{1 + n^2\omega^2}\) for \(n \ge 0\). For every \(\beta \in (\kappa_1, \min\{3, \kappa_2\})\), there exist \(c_0 > 0\) and \(c_1 > 0\) such that as \(x \to \infty\),
\begin{equation}\label{eq:asymptotic-decay}
 U(x,y) = c_0 e^{-x} + c_1 e^{-\kappa_1 x}\cos(\omega y) + O(e^{-\beta x}),
\end{equation}
together with all fixed spatial derivatives, locally uniformly for \(\omega \in (0, \sqrt{3}]\) (with \(U_{\sqrt{3}} = w\) and \(c_1 = 0\)).
\end{lemma}
\begin{proof}
Fix \(\eta \in (\frac{\beta}{3}, 1)\) and expand \(U(x, \frac{\theta}{\omega}) = \sum_{n=0}^\infty u_n(x)\cos(n\theta)\), together with \(U(x, \frac{\theta}{\omega})^3 = \sum_{n=0}^\infty f_n(x)\cos(n\theta)\). By Lemma~\ref{lem:large-period}, elliptic regularity, and integration by parts in \(\theta\), we have
\begin{equation}\label{eq:tail-fn}
 |\partial_x^m f_n(x)| \le C_{m,N}(1 + n)^{-N} e^{-3\eta|x|} \qquad (x \in \R,\ n, m, N \ge 0).
\end{equation}
Since \(u_n\) is even, decays at infinity, and solves \(-u_n'' + \kappa_n^2 u_n = f_n\) on \(\R\), Green's formula gives, for \(x > 0\),
\begin{equation}\label{eq:tail-green}
 \begin{aligned}
 u_n(x) &= \frac{1}{2\kappa_n}\int_{-\infty}^{\infty} e^{-\kappa_n|x - s|} f_n(s)\,ds \\
 &= c_n e^{-\kappa_n x} - \frac{1}{\kappa_n}\int_x^{\infty} \sinh\bigl(\kappa_n(s - x)\bigr) f_n(s)\,ds \qquad (n=0,1),
 \end{aligned}
\end{equation}
where \(c_n = \frac{1}{\kappa_n}\int_0^{\infty} \cosh(\kappa_n s)f_n(s)\,ds\) for \(n=0,1\). Here~\eqref{eq:tail-fn} with \(3\eta > \kappa_n\) bounds the remainder by \(O(e^{-3\eta x})\) (and likewise for all \(x\)-derivatives via \(-u_n'' + \kappa_n^2 u_n = f_n\)). Clearly \(f_0 > 0\) gives \(c_0 > 0\), while integrating by parts in \(\theta\) gives
\[
 \begin{aligned}
 f_1(s) &= \frac{2}{\pi}\int_0^\pi U\left(s, \frac{\theta}{\omega}\right)^3\cos\theta\,d\theta \\
 &= \frac{6}{\pi\omega}\int_0^\pi U\left(s, \frac{\theta}{\omega}\right)^2(-\partial_y U)\left(s, \frac{\theta}{\omega}\right)\sin\theta\,d\theta > 0,
 \end{aligned}
\]
whence \(c_1 > 0\). For \(n \ge 2\), \(\kappa_n \ge \kappa_2 > \beta\) and \(3\eta > \beta\) yield, after shifting \(t = x - s\) and differentiating \(m\) times in \(x\),
\[
 |\partial_x^m u_n(x)| \le \frac{C_{m,N}(1 + n)^{-N}}{2\kappa_n}\int_{-\infty}^{\infty} e^{-\beta|x - s| - 3\eta|s|}\,ds
 \le \frac{C_{m,N}(1 + n)^{-N}}{\kappa_n(3\eta - \beta)} e^{-\beta x}.
\]
Choosing \(N\) large and summing over \(n \ge 2\) proves~\eqref{eq:asymptotic-decay}.
\end{proof}

\section{Pointwise gradient bounds}\label{sec:rad}

Put \(M = Q(0)\). Since \(Q'(r) < 0\) for \(r > 0\) by Lemma~\ref{lem:radial-foundation}, we may define a smooth function \(F : (0, M] \to [0, \infty)\) by \(F(Q(r)) = Q'(r)^2\) (\(r \ge 0\)). We prove that \(Q\) provides a sharp pointwise upper bound on the height and gradient of every positive entire solution of~\eqref{eq:pde}.

\begin{theorem}\label{th:rad}
Every positive solution \(u \in C^2(\R^2)\) of~\eqref{eq:pde} satisfies
\[
 u(x,y) \le M \qquad \text{and} \qquad |\nabla u(x,y)|^2 \le F\bigl(u(x,y)\bigr) \qquad \text{for all } (x,y) \in \R^2.
\]
Moreover, if equality holds in either inequality at some point of \(\R^2\), then there exists \(c \in \R^2\) such that \(u(x,y) = Q(|(x,y) - c|)\) for all \((x,y) \in \R^2\).
\end{theorem}

We begin with two auxiliary lemmas, first establishing the monotonicity of \(\mu(r) = -\frac{Q'(r)}{r Q(r)}\).

\begin{lemma}\label{lem:rad-slope}
Define \(\mu(r) = -\frac{Q'(r)}{rQ(r)}\) for \(r > 0\) and \(\mu(0) = \frac{1}{2}(M^2 - 1)\). Then \(M > \sqrt{2}\), \(\lim_{r\to\infty} \frac{-Q'(r)}{Q(r)} = \lim_{a\to 0^+} \frac{F(a)}{a^2} = 1\), \(\lim_{r\to\infty}\mu(r) = 0\), and \(\mu'(r) \le 0\) for all \(r > 0\). Consequently,
\begin{equation}\label{eq:rad-sign}
 \begin{aligned}
 B_Q(r) &:= Q'(r)^2 + \frac{3Q(r)Q'(r)}{r} + Q(r)^4 - Q(r)^2 \\
 &= Q(r)^2\bigl(r\mu'(r) - \mu(r)\bigr) < 0 \qquad (r > 0).
 \end{aligned}
\end{equation}
\end{lemma}
\begin{proof}
Multiplying \(Q'' + \frac{1}{r}Q' = Q - Q^3\) by \(Q'\) yields \(\frac{d}{dr}(\frac{1}{2}Q'(r)^2 - V(Q(r))) = -\frac{Q'(r)^2}{r} < 0\). Integrating over \((0,\infty)\) gives \(\frac{1}{4}M^2(M^2 - 2) = -V(M) = \int_0^\infty \frac{Q'(r)^2}{r}\,dr > 0\), so \(M > \sqrt{2}\) (see~\cite[Section~1]{FMR}). For any \(r_j \to \infty\), applying Harnack's inequality and elliptic estimates on \(B_1(r_j, 0)\) shows that \(q_j(s) = \frac{Q(r_j + s)}{Q(r_j)}\) subconverges in \(C^2_{\mathrm{loc}}(\R)\) to a positive nonincreasing solution of \(q_\infty'' = q_\infty\) with \(q_\infty(0) = 1\), hence \(q_\infty(s) = e^{-s}\). Thus \(-\frac{Q'(r)}{Q(r)} \to 1\), \(\frac{F(a)}{a^2} \to 1\), and \(\mu(r) \to 0\).

Substituting \(Q' = -rQ\mu\) into \(Q'' + \frac{1}{r}Q' = Q - Q^3\) gives
\begin{equation}\label{eq:mu-ode}
 r\mu'(r) = r^2\mu(r)^2 - 2\mu(r) - 1 + Q(r)^2 \qquad (r > 0).
\end{equation}
Differentiating~\eqref{eq:mu-ode} yields \(r\mu'' + 3\mu' = 2r\mu(\mu - Q^2) + 2r^2\mu\mu'\). Dividing by \(r\) and letting \(r \to 0^+\) gives \(4\mu''(0) = -\frac{1}{2}(M^2 - 1)(M^2 + 1) < 0\), so \(\mu\) decreases near \(0\). At any critical point \(r > 0\) where \(\mu'(r) = 0\), we have \(\mu''(r) = 2\mu(r)(\mu(r) - Q(r)^2)\). If \(\mu\) were not nonincreasing on \((0,\infty)\), then since \(\mu(r) \to 0\) it would have a local minimum \(r_1 > 0\) followed by a local maximum \(r_2 > r_1\) with \(\mu(r_1) < \mu(r_2)\), contradicting \(\mu(r_1) \ge Q(r_1)^2 > Q(r_2)^2 \ge \mu(r_2)\). Thus \(\mu' \le 0\), and~\eqref{eq:mu-ode} immediately gives~\eqref{eq:rad-sign}.
\end{proof}

Next we control the logarithmic gradient where \(u\) is small.

\begin{lemma}\label{lem:small-height-slope}
Let \(u \in C^2(\R^2)\) be a positive solution of~\eqref{eq:pde} with \(\inf_{z\in\R^2} u(z) = 0\). Then
\[
 \limsup_{\epsilon\to 0^+}\ \sup_{\{z\in\R^2 : u(z)\le \epsilon\}} \frac{|\nabla u(z)|^2}{u(z)^2} \le 1.
\]
\end{lemma}
\begin{proof}
By Lemma~\ref{lem:decay}, Harnack's inequality, and gradient estimates on unit balls \(B_1(z)\), we have \(|\nabla u| \le C u\) in \(\R^2\), so \(S := \lim_{\epsilon\to 0^+}\sup_{\{z\in\R^2 : u(z)\le\epsilon\}} \frac{|\nabla u(z)|^2}{u(z)^2} < \infty\). Assume \(S > 0\) and choose \(z_j \in \R^2\) with \(u(z_j) \to 0\) and \(\frac{|\nabla u(z_j)|^2}{u(z_j)^2} \to S\). Then \(v_j(z) = \frac{u(z_j + z)}{u(z_j)}\) solves \(-\Delta v_j + v_j = u(z_j)^2 v_j^3\) and subconverges in \(C^2_{\mathrm{loc}}(\R^2)\) to a positive solution \(v\) of \(\Delta v = v\) in \(\R^2\) satisfying \(P := |\nabla\log v|^2 \le S = P(0)\). Putting \(b = \log v\), we have \(\Delta b = 1 - P\), and direct differentiation gives
\[
 \Delta P + 2\nabla b\cdot\nabla P = 2|D^2 b|^2 \ge (\Delta b)^2 = (1 - P)^2 \qquad \text{in } \R^2.
\]
At the maximum point \(z = 0\) of \(P\), we have \(\nabla P(0) = 0\) and \(\Delta P(0) \le 0\), forcing \(S = 1\).
\end{proof}

We now prove Theorem~\ref{th:rad}.

\begin{proof}[Proof of Theorem~\ref{th:rad}]
For \(\lambda \ge 1\), set \(Q_\lambda(r) = \sqrt{\lambda}\,Q(\sqrt{\lambda}\,r)\), \(a_\lambda = \sqrt{\lambda}\,M\), \(F_\lambda(a) = \lambda^2 F(\frac{a}{\sqrt{\lambda}})\) on \((0, a_\lambda]\), and \(f_\lambda(a) = \lambda a - a^3\). Then \(\Delta Q_\lambda = f_\lambda(Q_\lambda)\), \(F_\lambda(Q_\lambda(r)) = Q_\lambda'(r)^2\), \(F_\lambda'(Q_\lambda(r)) = 2Q_\lambda''(r)\), and \(F_\lambda'(a_\lambda) = f_\lambda(a_\lambda)\). For any positive solution \(\tilde{u}\) of \(\Delta\tilde{u} = f_1(\tilde{u})\) with \(\tilde{u} \le a_\lambda\), setting \(D_\lambda = |\nabla\tilde{u}|^2 - F_\lambda(\tilde{u})\) and differentiating directly yields
\begin{equation}\label{eq:Dlambda-lap}
 \Delta D_\lambda = 2|D^2\tilde{u}|^2 + \bigl(2f_1'(\tilde{u}) - F_\lambda''(\tilde{u})\bigr)|\nabla\tilde{u}|^2 - F_\lambda'(\tilde{u})f_1(\tilde{u}).
\end{equation}
Applying the same identity to \(Q_\lambda\) (for which \(|\nabla Q_\lambda|^2 = F_\lambda(Q_\lambda)\)) gives, at \(a = Q_\lambda(r)\) (\(r > 0\)),
\begin{equation}\label{eq:Qlambda-id}
 2\left(Q_\lambda''(r)^2 + \frac{Q_\lambda'(r)^2}{r^2}\right) + \bigl(2f_\lambda'(a) - F_\lambda''(a)\bigr)F_\lambda(a) - F_\lambda'(a)f_\lambda(a) = 0.
\end{equation}

Let \(\mathcal{P}(\lambda)\) denote the property that \(u \le a_\lambda\) and \(|\nabla u|^2 \le F_\lambda(u)\) in \(\R^2\). Since \(u \le M_0\), \(|\nabla u|^2 \le C u^2\), and \(\frac{F_\lambda(a)}{a^2} = \lambda(1 + o(1))\) uniformly on \((0, M_0]\) as \(\lambda \to \infty\) by Lemma~\ref{lem:rad-slope}, \(\mathcal{P}(\lambda)\) holds for large \(\lambda\). Put \(\lambda_* = \inf\{\lambda \ge 1 : \mathcal{P}(t) \text{ holds for all } t \ge \lambda\}\).

Suppose \(\lambda_* > 1\). Choosing \(\lambda_j \to \lambda_*^-\) and points \(z_j \in \R^2\) violating \(\mathcal{P}(\lambda_j)\), Lemma~\ref{lem:small-height-slope} and \(\lim_{a\to 0^+} \frac{F_{\lambda_*}(a)}{a^2} = \lambda_* > 1\) bound \(u(z_j)\) away from \(0\). Translating \(u(z_j + \cdot)\) and passing to a \(C^2_{\mathrm{loc}}(\R^2)\) limit yields a positive solution \(\tilde{u}\) of~\eqref{eq:pde} satisfying \(\mathcal{P}(\lambda_*)\) in \(\R^2\) with equality at \(0\). Write \(\lambda = \lambda_* > 1\), \(a = \tilde{u}(0)\), and \(D = |\nabla\tilde{u}|^2 - F_\lambda(\tilde{u}) \le 0\). If \(a < a_\lambda\) with \(a = Q_\lambda(r)\) (\(r > 0\)), then \(D(0) = 0\), \(|\nabla\tilde{u}(0)| = \sqrt{F_\lambda(a)} > 0\), and \(\nabla D(0) = 0\). In the orthonormal frame \(e_1 = \frac{\nabla\tilde{u}(0)}{|\nabla\tilde{u}(0)|}\), \(e_2 \perp e_1\), the condition \(\nabla D(0) = 0\) gives \(\tilde{u}_{11}(0) = \frac{1}{2}F_\lambda'(a) = Q_\lambda''(r)\), \(\tilde{u}_{12}(0) = 0\), and hence \(\tilde{u}_{22}(0) = f_1(a) - Q_\lambda''(r) = \frac{Q_\lambda'(r)}{r} + (1 - \lambda)a\). Subtracting~\eqref{eq:Qlambda-id} from~\eqref{eq:Dlambda-lap} at \(0\) cancels \(F_\lambda''(a)\) and gives, with \(\rho = \sqrt{\lambda}\,r\),
\[
 \begin{aligned}
 \Delta D(0) &= 2\left(\tilde{u}_{22}(0)^2 - \frac{Q_\lambda'(r)^2}{r^2}\right) + 2(1 - \lambda)F_\lambda(a) - (1 - \lambda)a F_\lambda'(a) \\
 &= 2(1 - \lambda)\Bigl(\lambda^2 B_Q(\rho) + \lambda(1 - \lambda)Q(\rho)^2\Bigr) > 0
 \end{aligned}
\]
by~\eqref{eq:rad-sign}, contradicting \(\Delta D(0) \le 0\). If instead \(a = a_\lambda\), then \(\nabla\tilde{u}(0) = 0\), \(f_1(a_\lambda) < 0\), and~\eqref{eq:Dlambda-lap} with \(2|D^2\tilde{u}(0)|^2 \ge f_1(a_\lambda)^2\) yields
\[
 \Delta D(0) \ge f_1(a_\lambda)\bigl(f_1(a_\lambda) - f_\lambda(a_\lambda)\bigr) = (1 - \lambda)a_\lambda f_1(a_\lambda) > 0,
\]
again a contradiction. Hence \(\lambda_* = 1\), establishing both inequalities.

For the equality cases at \(\lambda = 1\), put \(D = |\nabla u|^2 - F(u) \le 0\). Suppose first that \(D(z_0) = 0\) and \(u(z_0) < M\). Choose \(\delta > 0\) so that \(|\nabla u| > 0\) and \(u < M\) on \(B_\delta(z_0)\), and set \(r(z) = Q^{-1}(u(z)) > 0\). In the orthonormal frame \(\{e_1 = \frac{\nabla u}{|\nabla u|}, e_2\}\), writing \(D_i = e_i\cdot\nabla D\), differentiating \(D\) and using \(\Delta u = Q''(r) + \frac{Q'(r)}{r}\) gives
\[
 D^2 u = \begin{pmatrix}
 Q''(r) + \frac{D_1}{2|\nabla u|} & \frac{D_2}{2|\nabla u|} \\[3pt]
 \frac{D_2}{2|\nabla u|} & \frac{Q'(r)}{r} - \frac{D_1}{2|\nabla u|}
 \end{pmatrix}.
\]
Subtracting~\eqref{eq:Qlambda-id} from~\eqref{eq:Dlambda-lap} at \(\lambda = 1\) then yields
\[
 \Delta D - \frac{2}{|\nabla u|^2}\left(Q''(r) - \frac{Q'(r)}{r}\right)\nabla u\cdot\nabla D - \bigl(2f_1'(u) - F''(u)\bigr)D = \frac{|\nabla D|^2}{|\nabla u|^2} \ge 0
\]
in \(B_\delta(z_0)\). By the strong maximum principle, \(D \equiv 0\) in \(B_\delta(z_0)\). Hence \(|\nabla r| = \frac{|\nabla u|}{|Q'(r)|} = 1\), \(\Delta r = \frac{1}{r}\), and \((D^2 r)\nabla r = 0\), which implies \(D^2(\frac{1}{2}r^2) = \nabla r \otimes \nabla r + r D^2 r = I_2\) in \(B_\delta(z_0)\). Integrating using \(|\nabla(\frac{1}{2}r^2)|^2 = r^2\) gives \(r(z) = |z - c|\) in \(B_\delta(z_0)\) for some \(c \in \R^2\), so \(u(z) = Q(|z - c|)\) in \(\R^2\) by real analyticity.

Finally, if \(u(c) = M\) at some \(c \in \R^2\), extend \(r = Q^{-1}(u)\) by \(0\) on \(\{z \in \R^2 : u(z) = M\}\). Since \(|\nabla r| \le 1\) on \(\{z \in \R^2 : u(z) < M\}\), \(\max\{r, \epsilon\}\) is \(1\)-Lipschitz on \(\R^2\) for every \(\epsilon > 0\); letting \(\epsilon \to 0^+\) gives \(r(z) \le |z - c|\), so \(\varphi(z) := u(z) - Q(|z - c|) \ge 0\) satisfies \(\varphi(c) = 0\) and \((-\Delta + 1)\varphi = (u^2 + u Q(|z - c|) + Q(|z - c|)^2)\varphi \ge 0\) in \(\R^2\), forcing \(\varphi \equiv 0\) by the strong minimum principle.
\end{proof}

\section{Monotonicity properties of periodic solutions}\label{sec:order}

Let \(U \in C^2(\R^2)\) be a symmetric periodic solution of~\eqref{eq:pde}--\eqref{eq:decay} with half-period \(L = \frac{\pi}{\omega} > 0\). Consider the half-strip \(\Omega_L = \{(x,y) \in \R^2 : x > 0,\ 0 < y < L\}\) with boundary segments \(\Sigma_0 = \{(x,0) \in \R^2 : x > 0\}\), \(\Sigma_L = \{(x,L) \in \R^2 : x > 0\}\), and \(\Sigma_{\mathrm{ax}} = \{(0,y) \in \R^2 : 0 < y < L\}\). Set \(\sigma = \frac{x^2}{2}\) and \(\Gamma = -\partial_\sigma = -\frac{1}{x}\partial_x\), together with
\[
 g(x,y) = (\Gamma U)(x,y) = -\frac{U_x(x,y)}{x}, \quad v(x,y) = -U_y(x,y) \quad ((x,y) \in \overline{\Omega_L}).
\]
Along \(y = 0\), write \(f(x) = U(x,0)\), \(g(x) = -\frac{f'(x)}{x}\), and \(k(x) = -U_{yy}(x,0)\) (\(x \ge 0\)). Since \(v > 0\) solves \((-\Delta + 1 - 3U^2)v = 0\) in \(\R \times (0,L)\) with \(v(\cdot, 0) = 0\), Hopf's lemma gives \(k(x) > 0\) on \([0,\infty)\).

The following proposition summarizes the higher-order positivity and monotonicity properties to be used in Section~\ref{sec:coercivity}.

\begin{proposition}\label{prop:order}
Let \(U \in C^2(\R^2)\) be a symmetric periodic solution of~\eqref{eq:pde}--\eqref{eq:decay} of half-period \(L > 0\), and let \(f, g, k\) be defined on \([0,\infty)\) as above. Then for every \(x \ge 0\) and every integer \(m \ge 0\),
\[
 (\Gamma^m f)(x) > 0, \quad (\Gamma^m g)(x) > 0, \quad (\Gamma^m k)(x) > 0, \quad \bigl(\Gamma^m(g - k)\bigr)(x) > 0.
\]
Moreover, setting \(A_f = -\partial_x^2 + 1 - 3f^2\) and \(V_k(x) = -\frac{(A_f k)(x)}{k(x)}\), we have \(\left(\frac{k}{g}\right)'(x) < 0\) and \(V_k'(x) \le 0\) for all \(x > 0\), and \(\lim_{x\to\infty} V_k(x) = \left(\frac{\pi}{L}\right)^2\).
\end{proposition}

Introduce the \(d\)-dimensional radial Laplacian \(\Delta_d = \partial_{xx} + \frac{d - 1}{x}\partial_x = 2\sigma\partial_{\sigma\sigma} + d\,\partial_\sigma\) (\(d \ge 1\)), which satisfies the commutation identity
\begin{equation}\label{eq:gamma-delta}
 \Gamma\Delta_d = -\partial_\sigma\bigl(2\sigma\partial_{\sigma\sigma} + d\,\partial_\sigma\bigr) = \Delta_{d+2}\Gamma.
\end{equation}
Set \(\La_d = -\Delta_d - \partial_{yy} + 1 - 3U^2\) on \(\Omega_L\) for \(u = U\) (\(n = 1\)), and \(\La_d = -\Delta_d + 1 - 3Q^2\) on \((0,\infty)\) for \(u = Q\) (\(n = 2\)). Any smooth even function of \(x\) identifies with a radial function on \(\R^d\) on which \(\Delta_\xi\) equals \(\Delta_d\). For smooth \(h\) positive off the Dirichlet boundary, with \(\partial_\nu h=0\) on the Neumann boundary and \(\La_d h/h\in L^\infty(\Omega_L)\), integration by parts gives the weighted Picone identity for smooth tests compactly supported in \(\overline{\Omega_L}\) away from the Dirichlet boundary. By density it extends to their closure in \(H^1(\Omega_L,x^{d-1}\,dx\,dy)\):
\begin{equation}\label{eq:weighted-picone}
 \begin{aligned}
 &\int_{\Omega_L} \bigl(|\nabla\varphi|^2 + (1 - 3U^2)\varphi^2\bigr)x^{d-1}\,dx\,dy \\
 &\qquad = \int_{\Omega_L} \left(h^2\left|\nabla\left(\frac{\varphi}{h}\right)\right|^2 + \frac{\La_d h}{h}\varphi^2\right)x^{d-1}\,dx\,dy,
 \end{aligned}
\end{equation}
with the analogous one-dimensional version on \((0,\infty)\) weighted by \(x^{d-1}\,dx\) for \(Q\).

Applying \(\Gamma\) inductively together with~\eqref{eq:weighted-picone} yields positivity of all \(\Gamma\)-derivatives.

\begin{lemma}\label{lem:dim-raising}
For every integer \(m \ge 0\) and every \(x \ge 0\), \((\Gamma^m Q)(x) > 0\). Furthermore, for any symmetric periodic solution \(U \in C^2(\R^2)\) of~\eqref{eq:pde}--\eqref{eq:decay} of half-period \(L > 0\) and every integer \(m \ge 0\),
\[
 \begin{gathered}
 (\Gamma^m U)(x,y) > 0 \quad ((x,y) \in \overline{\Omega_L}), \\
 (\Gamma^m v)(x,y) > 0, \qquad \bigl(\Gamma^m(y g - v)\bigr)(x,y) > 0 \quad ((x,y) \in \Omega_L \cup \Sigma_{\mathrm{ax}}).
 \end{gathered}
\]
In particular, \(\Gamma^m f > 0\), \(\Gamma^m g > 0\), \(\Gamma^m k > 0\), and \(\Gamma^m(g - k) > 0\) on \([0,\infty)\) for every \(m \ge 0\).
\end{lemma}
\begin{proof}
We treat \(u = U\) (\(n = 1\), on \(\Omega_L\)) and \(u = Q\) (\(n = 2\), on \((0,\infty)\)) simultaneously, omitting \(y\) when \(n = 2\). By Hopf's lemma on \(\La_1(-U_x) = 0\) (and \(Q''(0) = \frac{1}{2}M(1 - M^2) < 0\) for \(Q\)), we have \(g = \Gamma u > 0\) up to \(x = 0\). Applying \(\Gamma\) to \(-\Delta_n u - u_{yy} + u - u^3 = 0\) via~\eqref{eq:gamma-delta} gives
\begin{equation}\label{eq:Lg-zero}
 \La_{n+2} g = 0.
\end{equation}
Differentiating~\eqref{eq:Lg-zero} in \(x\) and applying \(\Gamma\) yield \((\La_{n+2} + \frac{n+1}{x^2})g_x = 6u u_x g < 0\) (\(x > 0\)) and \(\La_{n+4}(\Gamma g) = 6u g^2 > 0\). Since \(g_x = 0\) on \(x = 0\) and \(g_x\) decays exponentially as \(x \to \infty\), testing against \(g_x^+ x^{n+1}\) via~\eqref{eq:weighted-picone} with \(d = n + 2\) and \(h = g\) gives
\[
 \begin{aligned}
 0 &\ge \int_{\Omega_L} 6u u_x g g_x^+ x^{n+1}\,dx\,dy \\
 &= \int_{\Omega_L} \left(g^2\left|\nabla\left(\frac{g_x^+}{g}\right)\right|^2 + \frac{n + 1}{x^2}(g_x^+)^2\right)x^{n+1}\,dx\,dy \ge 0
 \end{aligned}
\]
(with \(\Omega_L\) replaced by \((0,\infty)\) and \(dx\,dy\) by \(dx\) when \(n = 2\)). Thus \(g_x^+ \equiv 0\), so \(\Gamma g \ge 0\); viewing \(\Gamma g\) radially on \(\R^{n+4}\) (or \(\R^{n+4}\times(0,L)\)), the strong minimum principle and Hopf's lemma yield \(\Gamma g > 0\) up to \(x = 0\) (and on \(y = 0, L\)).

Assume inductively for \(m \ge 2\) that \(\Gamma^j u > 0\) for \(0 \le j \le m - 1\). Applying \(\Gamma^m\) to~\eqref{eq:pde} via~\eqref{eq:gamma-delta} and using~\eqref{eq:Lg-zero} yields
\[
 \La_{n+2m}(\Gamma^m u) = \sum_{\substack{i+j+l=m\\ 0 \le i,j,l < m}} \frac{m!}{i!\,j!\,l!}(\Gamma^i u)(\Gamma^j u)(\Gamma^l u) > 0,
\]
and \(\La_{n+2m} g = 2(m - 1)\Gamma g > 0\).
Testing against \(-(\Gamma^m u)^- x^{n+2m-1}\) via~\eqref{eq:weighted-picone} with \(d = n + 2m\) and \(h = g\) forces \((\Gamma^m u)^- \equiv 0\), and the strong minimum principle and Hopf's lemma on \(\R^{n+2m}\) give \(\Gamma^m u > 0\) up to \(x = 0\) (and on \(y = 0, L\)).

Next consider \(v = -U_y\) and \(Z = y g - v\) on \(\Omega_L\). Since \(g_y = -\Gamma v = \frac{1}{x}v_x\), \(\La_3 g = 0\), and \(\La_1 v = 0\), we have
\[
 \La_3 Z = (y\La_3 g - 2g_y) - \left(\La_1 v - \frac{2}{x}v_x\right) = 0 \qquad \text{in } \Omega_L,
\]
with \(Z(\cdot, 0) = 0\), \(Z(\cdot, L) = L g(\cdot, L) > 0\), and \(Z_x(0,\cdot) = 0\). Testing \(\La_3 Z = 0\) against \(-Z^- x^2\) via~\eqref{eq:weighted-picone} with \(d = 3\), \(h = g\) gives \(\int_{\Omega_L} g^2|\nabla(Z^-/g)|^2 x^2\,dx\,dy = 0\), whence \(Z^- \equiv 0\), and the strong minimum principle on \(\R^3 \times (0,L)\) yields \(Z > 0\) on \(\Omega_L \cup \Sigma_{\mathrm{ax}}\).

Finally, for \((d_0, \Phi) \in \{(1, v), (3, Z)\}\) and \(m \ge 1\), applying \(\Gamma^m\) to \(\La_{d_0}\Phi = 0\) inductively yields
\[
 \La_{d_0 + 2m}(\Gamma^m\Phi) = 3\sum_{j=1}^m \binom{m}{j}\Gamma^j(U^2)\,\Gamma^{m-j}\Phi > 0 \qquad \text{in } \Omega_L,
\]
with \((\Gamma^m\Phi)^- = 0\) on \(\Sigma_0 \cup \Sigma_L\) and \(\La_{d_0+2m} g = (d_0 + 2m - 3)\Gamma g \ge 0\). Testing against \(-(\Gamma^m\Phi)^- x^{d_0+2m-1}\) via~\eqref{eq:weighted-picone} with \(h = g\) gives \((\Gamma^m\Phi)^- \equiv 0\), so \(\Gamma^m\Phi > 0\) on \(\Omega_L \cup \Sigma_{\mathrm{ax}}\) by the strong minimum principle on \(\R^{d_0+2m} \times (0,L)\). Since \(\Gamma^m v = \Gamma^m Z = 0\) on \(y = 0\), Hopf's lemma yields \(\Gamma^m k = \partial_y(\Gamma^m v)(\cdot, 0) > 0\) and \(\Gamma^m(g - k) = \partial_y(\Gamma^m Z)(\cdot, 0) > 0\) on \([0,\infty)\).
\end{proof}

By Bernstein's theorem (Widder~\cite[Chapter~IV, Theorem~12a]{Wid}), any \(h \in C^\infty([0,\infty))\) satisfying \(\Gamma^j h \ge 0\) for all \(j \ge 0\) admits a unique nonnegative Borel measure \(\nu\) on \([0,\infty)\) such that
\begin{equation}\label{eq:bernstein}
 (\Gamma^j h)(\sigma) = \int_0^{\infty} t^j e^{-t\sigma}\,d\nu(t) \qquad (\sigma \ge 0,\ j \ge 0).
\end{equation}
This representation yields two immediate inequalities.

\begin{lemma}\label{lem:positive-derivatives}
Let \(h \in C^\infty([0,\infty))\) satisfy \((\Gamma^j h)(\sigma) \ge 0\) for all integers \(j \ge 0\) and all \(\sigma \ge 0\). Then \((p(\Gamma)h)(\sigma) \ge 0\) for every polynomial \(p \ge 0\) on \([0,\infty)\), and
\[
 h(\sigma)(\Gamma^2 h)(\sigma) \ge \bigl((\Gamma h)(\sigma)\bigr)^2 \qquad (\sigma \ge 0).
\]
If \(h > 0\) on \([0,\infty)\), equality holds at some \(\sigma_0 \ge 0\) if and only if \(h(\sigma) = c e^{-b\sigma}\) (\(c > 0\), \(b \ge 0\)).
\end{lemma}
\begin{proof}
By~\eqref{eq:bernstein}, \((p(\Gamma)h)(\sigma) = \int_0^\infty p(t)e^{-t\sigma}\,d\nu(t) \ge 0\), and Cauchy--Schwarz with respect to \(e^{-t\sigma}\,d\nu(t)\) gives \(((\Gamma h)(\sigma))^2 \le h(\sigma)(\Gamma^2 h)(\sigma)\), with equality if and only if \(\nu\) is a single point mass at some \(b \ge 0\).
\end{proof}

Since \(-Q'(r)/Q(r)\to 1\) by Lemma~\ref{lem:rad-slope}, \(Q(\sqrt{2\sigma})\) cannot equal \(c e^{-b\sigma}\). Hence Lemmas~\ref{lem:dim-raising} and~\ref{lem:positive-derivatives} give
\begin{equation}\label{eq:radial-order}
 (\Gamma^j Q)(\sigma) > 0 \ (j \ge 0), \qquad
 (\log Q)_{\sigma\sigma} = \frac{Q\Gamma^2 Q - (\Gamma Q)^2}{Q^2} > 0 \ (\sigma \ge 0).
\end{equation}

We next establish the positivity of \((\log g)_{xy}\) and \((\log v)_{xy}\) in \(\Omega_L\) and deduce that \(\frac{k}{g}\) is strictly decreasing.

\begin{lemma}\label{lem:mixed-log}
Under the hypotheses of Proposition~\ref{prop:order}, we have
\begin{equation}\label{eq:mixed}
 (\log g)_{xy}(x,y) > 0 \qquad \text{and} \qquad (\log v)_{xy}(x,y) > 0 \qquad \text{for all } (x,y) \in \Omega_L,
\end{equation}
and \(\left(\frac{k}{g}\right)'(x) < 0\) for all \(x > 0\).
\end{lemma}
\begin{proof}
Set \(c(x,y) = 1 - 3U(x,y)^2\) on \(\Omega_L\). Since \(U_{xy} = -v_x = x\Gamma v > 0\) in \(\Omega_L\) by Lemma~\ref{lem:dim-raising}, while \(U > 0\) and \(U_x, U_y < 0\), we have \(c_{xy} = -6U_x U_y - 6U U_{xy} < 0\) in \(\Omega_L\).

For \((d, h) \in \{(3, g), (1, v)\}\), define \(D(x_1, y_1, x_2, y_2) = h(x_1, y_1)h(x_2, y_2) - h(x_1, y_2)h(x_2, y_1)\) on \(\mathcal{D}_L = \{(x_1, y_1, x_2, y_2) \in \Omega_L \times \Omega_L : x_1 < x_2,\ y_1 < y_2\}\), and let \(\La_d^{(i)} = -\Delta_{d,x_i} - \partial_{y_i y_i} + c(x_i, y_i)\) (\(i = 1, 2\)). Using \(\La_d h = 0\) gives
\[
 \bigl(\La_d^{(1)} + \La_d^{(2)}\bigr)D
 = -\left(\int_{x_1}^{x_2}\int_{y_1}^{y_2} c_{xy}(s,t)\,dt\,ds\right)h(x_1, y_2)h(x_2, y_1) > 0 \quad \text{in } \mathcal{D}_L.
\]
Extending \(D^-\) by zero to \(\Omega_L \times \Omega_L\), noting that \(D = 0\) on \(x_1 = x_2\) and \(y_1 = y_2\) while \(h = 0\) or \(\partial_\nu h = 0\) on the remaining boundary faces, testing against \(-D^-\) and applying~\eqref{eq:weighted-picone} with \(h\) in each variable pair yields
\[
 \begin{aligned}
 0 &\ge \int_{\Omega_L\times\Omega_L} h(x_1,y_1)^2\left|\nabla_{(x_1,y_1)}\frac{D^-}{h(x_1,y_1)}\right|^2 x_1^{d-1}x_2^{d-1}\,dx_1\,dy_1\,dx_2\,dy_2 \\
 &\quad + \int_{\Omega_L\times\Omega_L} h(x_2,y_2)^2\left|\nabla_{(x_2,y_2)}\frac{D^-}{h(x_2,y_2)}\right|^2 x_1^{d-1}x_2^{d-1}\,dx_1\,dy_1\,dx_2\,dy_2 \ge 0.
 \end{aligned}
\]
Thus \(D \ge 0\) in \(\mathcal{D}_L\), so \(\beta := (\log h)_{xy} \ge 0\) in \(\Omega_L\). Putting \(\phi = \log h\), the equation \(\Delta_d\phi + \phi_{yy} + |\nabla\phi|^2 = c\) differentiates in \(x\) and \(y\) to
\[
 \Delta_d\beta + \beta_{yy} + 2\nabla\phi\cdot\nabla\beta + \left(2(\phi_{xx} + \phi_{yy}) - \frac{d - 1}{x^2}\right)\beta = c_{xy} < 0 \qquad \text{in } \Omega_L,
\]
which excludes any interior zero of \(\beta \ge 0\), proving~\eqref{eq:mixed}.

Next define \(q = y - \frac{v}{g} = \frac{Z}{g}\) and \(\rho = x^2 g^2\) on \(\Omega_L\). By Lemma~\ref{lem:dim-raising}, \(0 < q < y\) in \(\Omega_L\), \(q(\cdot, 0) = 0\), \(q(\cdot, L) = L\), \(q_x(0,\cdot) = 0\), and \(q_y(x,0) = 1 - \frac{k(x)}{g(x)} > 0\), \(q_y(x,L) = 1 + \frac{U_{yy}(x,L)}{g(x,L)} > 0\). Since \(\operatorname{div}(x^2\nabla Z) = x^2 c Z\) and \(\operatorname{div}(x^2\nabla g) = x^2 c g\), we have \(\operatorname{div}(\rho\nabla q) = 0\), or equivalently \(\Delta q + \nabla\log\rho\cdot\nabla q = 0\) in \(\Omega_L\). Taking the gradient yields
\begin{equation}\label{eq:grad-q-sys}
 \begin{aligned}
 \operatorname{div}(\rho\nabla q_x) + \rho\bigl((\log\rho)_{xx} q_x + (\log\rho)_{xy} q_y\bigr) &= 0, \\
 \operatorname{div}(\rho\nabla q_y) + \rho\bigl((\log\rho)_{xy} q_x + (\log\rho)_{yy} q_y\bigr) &= 0
 \end{aligned}
 \qquad \text{in } \Omega_L.
\end{equation}
For any smooth field \(\Phi = (\Phi_1, \Phi_2)\) with \(a_1 = (\log\rho)_x\) and \(a_2 = (\log\rho)_y\), direct expansion verifies
\[
 \begin{aligned}
 &\rho\Bigl(\bigl(\operatorname{div}\Phi + \nabla\log\rho\cdot\Phi\bigr)^2 + (\partial_x\Phi_2 - \partial_y\Phi_1)^2\Bigr) \\
 &\quad - \rho\bigl(|\nabla\Phi_1|^2 + |\nabla\Phi_2|^2 - \Phi\cdot(D^2\log\rho)\Phi\bigr) \\
 &\qquad = \partial_x\Bigl(\rho\bigl(2\Phi_1\Phi_{2y} + a_1\Phi_1^2 + 2a_2\Phi_1\Phi_2\bigr)\Bigr)
 + \partial_y\Bigl(\rho\bigl(-2\Phi_1\Phi_{2x} + a_2\Phi_2^2\bigr)\Bigr).
 \end{aligned}
\]
Take \(\Phi = (q_x^-, q_y^-)\). Since \(q_x = 0\) and \(q_y > 0\) on \(\Sigma_0 \cup \Sigma_L\), \(\Phi = 0\) on \(\Sigma_0 \cup \Sigma_L\); near \(x = 0\), \(\rho = O(x^2)\), \(a_1 = O(x^{-1})\), and \(\Phi_1 = O(x)\); and as \(x \to \infty\), Lemma~\ref{lem:asymptotic-decay} gives \(\rho = O(e^{-2x})\) and \(\nabla q = (0,1) + O(x e^{-(\kappa_1 - 1)x})\), so \(\Phi_2 = 0\) for large \(x\). Approximating \(\Phi\) by smooth fields vanishing near \(\Sigma_0 \cup \Sigma_L\) and for large \(x\), integrating over \(\Omega_L\) yields
\begin{equation}\label{eq:hodge-id}
 \begin{aligned}
 &\int_{\Omega_L} \rho\bigl(|\nabla\Phi_1|^2 + |\nabla\Phi_2|^2 - \Phi\cdot(D^2\log\rho)\Phi\bigr)\,dx\,dy \\
 &\qquad = \int_{\Omega_L} \rho\Bigl(\bigl(\operatorname{div}\Phi + \nabla\log\rho\cdot\Phi\bigr)^2 + (\partial_x\Phi_2 - \partial_y\Phi_1)^2\Bigr)\,dx\,dy.
 \end{aligned}
\end{equation}
On the other hand, testing~\eqref{eq:grad-q-sys} against \((-\Phi_1, -\Phi_2)\), integrating by parts, and substituting \(q_x = q_x^+ - \Phi_1\), \(q_y = q_y^+ - \Phi_2\) gives
\[
 \begin{aligned}
 0 &= -\int_{\Omega_L} \rho(\log\rho)_{xy}\bigl(q_x^- q_y^+ + q_y^- q_x^+\bigr)\,dx\,dy \\
 &\quad - \int_{\Omega_L} \rho\bigl(|\nabla\Phi_1|^2 + |\nabla\Phi_2|^2 - \Phi\cdot(D^2\log\rho)\Phi\bigr)\,dx\,dy.
 \end{aligned}
\]
Since \((\log\rho)_{xy} = 2(\log g)_{xy} > 0\) by~\eqref{eq:mixed}, combining with~\eqref{eq:hodge-id} forces \(\operatorname{div}(\rho\Phi) = 0\) in \(\Omega_L\). Testing against \(-(y - e^{-x})\) gives
\[
 0 = -\int_{\Omega_L} (y - e^{-x})\operatorname{div}(\rho\Phi)\,dx\,dy
 = \int_{\Omega_L} \rho(e^{-x}q_x^- + q_y^-)\,dx\,dy,
\]
so \(q_x \ge 0\) and \(q_y \ge 0\) in \(\Omega_L\). The first equation in~\eqref{eq:grad-q-sys} now reads \(\Delta q_x + \nabla\log\rho\cdot\nabla q_x + (\log\rho)_{xx} q_x = -2(\log g)_{xy} q_y \le 0\). If \(q_x\equiv0\), this equation gives \(q_y\equiv0\), contrary to \(q(x,0)=0<L=q(x,L)\). Thus \(q_x\not\equiv0\), so the strong minimum principle gives \(q_x > 0\) in \(\Omega_L\). Since \(q_x(\cdot, 0) = 0\), Hopf's lemma at \(\Sigma_0\) yields \(0 < q_{xy}(x,0) = -\left(\frac{k}{g}\right)'(x)\) for all \(x > 0\).
\end{proof}

Proposition~\ref{prop:order} now follows directly.

\begin{proof}[Proof of Proposition~\ref{prop:order}]
By Lemmas~\ref{lem:dim-raising} and~\ref{lem:mixed-log}, it remains to treat \(V_k\). Since \(v = -U_y\) is odd in \(y\) with \(v_y(x,0) = k(x)\) and \(v_{yyy}(x,0) = (A_f k)(x) = -V_k(x)k(x)\), we have \(v(x,y) = y k(x)\bigl(1 - \frac{y^2}{6}V_k(x) + O(y^4)\bigr)\) as \(y \to 0^+\), whence \((\log v)_{xy}(x,y) = -\frac{y}{3}V_k'(x) + O(y^3)\). By~\eqref{eq:mixed}, \(V_k'(x) \le 0\) for all \(x > 0\). Finally, Lemma~\ref{lem:asymptotic-decay} gives \(k(x) = \omega^2 c_1 e^{-\kappa_1 x} + O(e^{-\beta x})\) and \(k''(x) = \kappa_1^2\omega^2 c_1 e^{-\kappa_1 x} + O(e^{-\beta x})\), so \(\lim_{x\to\infty} V_k(x) = \kappa_1^2 - 1 = \omega^2 = \left(\frac{\pi}{L}\right)^2\).
\end{proof}

\section{Coercivity of the linearized operator}\label{sec:coercivity}

For a symmetric periodic solution \(U\) in the family \(\{U_\omega : 0 < \omega < \sqrt{3}\}\) of Proposition~\ref{prop:AB-continuum}, retain \(f(x) = U(x,0)\), \(g(x) = -\frac{f'(x)}{x}\), and \(k(x) = -U_{yy}(x,0) > 0\) on \((0,\infty)\). Consider the quadratic form
\[
 Q_f[\varphi] = \int_0^{\infty} \bigl(|\varphi'|^2 + (1 - 3f^2)\varphi^2\bigr)\,dx \qquad (\varphi \in H^1(0,\infty)),
\]
associated with the Neumann operator \(A_f = -\partial_x^2 + 1 - 3f^2\) on \(\{\varphi \in H^2(0,\infty) : \varphi'(0) = 0\}\), and write \(\langle \varphi, \psi \rangle = \int_0^{\infty} \varphi\psi\,dx\). The main theorem of this section establishes positivity of \(Q_f\) on \(k^\perp\).

\begin{theorem}\label{th:coercivity}
For every solution \(U\) in the family \(\{U_\omega : 0 < \omega < \sqrt{3}\}\) of Proposition~\ref{prop:AB-continuum},
\[
 \lambda_f := \inf\Bigl\{Q_f[\varphi] : \varphi \in H^1(0,\infty),\ \langle k, \varphi \rangle = 0,\ \|\varphi\|_{L^2(0,\infty)} = 1\Bigr\} > 0.
\]
In particular, if \(\varphi \in H^1(0,\infty)\) satisfies \(\langle k, \varphi \rangle = 0\) and \(Q_f[\varphi] \le 0\), then \(\varphi = 0\).
\end{theorem}

More generally, for any nonzero \(p \in L^2(0,\infty)\), define
\[
 \lambda(p) = \inf\Bigl\{Q_f[\varphi] : \varphi \in H^1(0,\infty),\ \langle p, \varphi \rangle = 0,\ \|\varphi\|_{L^2(0,\infty)} = 1\Bigr\},
\]
so \(\lambda_f = \lambda(k)\). If \(\varphi_j \rightharpoonup \varphi\) weakly in \(H^1(0,\infty)\) with \(\|\varphi_j\|_{L^2(0,\infty)} = 1\), Rellich compactness and \(\lim_{x\to\infty} f(x) = 0\) yield
\begin{equation}\label{eq:coercivity-compact}
 \liminf_{j\to\infty} Q_f[\varphi_j] \ge Q_f[\varphi] + 1 - \|\varphi\|_{L^2(0,\infty)}^2.
\end{equation}
Hence whenever \(\lambda(p) < 1\), \(\lambda(p)\) is attained by a unit vector \(\varphi \in H^2(0,\infty)\) with \(\varphi'(0) = 0\), \(\langle p, \varphi \rangle = 0\), and \((A_f - \lambda(p))\varphi = b p\) for some \(b \in \R\).

We begin with a Sturm comparison lemma for \(A_f\).

\begin{lemma}\label{lem:sturm-comparison}
Let \(f \in C^2([0,\infty))\) satisfy \(\lim_{x\to\infty} f(x) = 0\), let \(\psi \in H^2(0,\infty)\) be a positive Neumann ground-state eigenfunction of \(A_f = -\partial_x^2 + 1 - 3f^2\) with eigenvalue \(\lambda_1 < 1\), and let \(\lambda_2 > \lambda_1\) be the second min--max level of \(A_f\) on \(H^1(0,\infty)\).
\begin{enumerate}
\item If \(p \in H^2(0,\infty)\) satisfies \(p > 0\) on \([0,\infty)\), \(p'(0) = 0\), and \(A_f p = -q p\) with \(q\) bounded and nonincreasing on \((0,\infty)\), then \(\frac{p}{\psi}\) is nondecreasing on \((0,\infty)\), and strictly increasing if \(q\) is nonconstant.
\item If in addition \(\lambda_1 < \lambda < \lambda_2\) and \(\varphi \in H^2(0,\infty)\) solves \((A_f - \lambda)\varphi = p\) with \(\varphi'(0) = 0\), then \(\frac{\varphi}{\psi}\) is nondecreasing on \((0,\infty)\).
\end{enumerate}
\end{lemma}
\begin{proof}
For~(1), the Wronskian \(\mathcal{W} = \psi p' - \psi' p\) satisfies \(\mathcal{W}' = (q + \lambda_1)\psi p\), \(\mathcal{W}(0) = 0\), and \(\lim_{x\to\infty} \mathcal{W}(x) = 0\). Since \(q\) is nonincreasing and \(\psi p > 0\), \(\mathcal{W}'\) changes sign at most once, from nonnegative to nonpositive, so \(\mathcal{W} \ge 0\) on \((0,\infty)\) (strictly if \(q\) is nonconstant), proving~(1).

For~(2), writing \(\eta = \psi\Phi\) with \(\langle \psi, \eta \rangle = 0\), the min--max characterization of \(\lambda_2\) and the Picone identity \(Q_f[\psi\Phi] - \lambda_1\int_0^\infty \psi^2\Phi^2\,dx = \int_0^\infty \psi^2|\Phi'|^2\,dx\) yield
\[
 (\lambda_2 - \lambda_1)\int_0^{\infty} \psi^2\Phi^2\,dx \le \int_0^{\infty} \psi^2|\Phi'|^2\,dx.
\]
For any \(\zeta \in C_c^\infty((0,\infty))\), set \(\Phi(x) = \int_0^x \frac{\zeta(t)}{\psi(t)^2}\,dt - c\) with \(\int_0^\infty \psi^2\Phi\,dx = 0\). Integrating by parts and applying Cauchy--Schwarz gives
\[
 \int_0^{\infty} \frac{\zeta^2}{\psi^2}\,dx = -\int_0^{\infty} \zeta'\Phi\,dx
 \le \left(\int_0^{\infty} \frac{|\zeta'|^2}{\psi^2}\,dx\right)^{1/2}
 \left(\frac{1}{\lambda_2 - \lambda_1}\int_0^{\infty} \frac{\zeta^2}{\psi^2}\,dx\right)^{1/2},
\]
and hence, by approximation, for every locally absolutely continuous \(\zeta\) with \(\zeta(0) = 0\) and \(\frac{\zeta}{\psi}, \frac{\zeta'}{\psi} \in L^2(0,\infty)\),
\begin{equation}\label{eq:dual-dirichlet}
 (\lambda_2 - \lambda_1)\int_0^{\infty} \frac{\zeta^2}{\psi^2}\,dx \le \int_0^{\infty} \frac{|\zeta'|^2}{\psi^2}\,dx.
\end{equation}
Now put \(\beta = \psi^2(\frac{\varphi}{\psi})' = \varphi'\psi - \varphi\psi'\). Then \(\beta(0) = 0\), \(\beta' = -(\lambda - \lambda_1)\varphi\psi - p\psi\), and both \(\frac{\beta}{\psi}, \frac{\beta'}{\psi} \in L^2(0,\infty)\) (since \(\frac{\psi'}{\psi} \to -\sqrt{1 - \lambda_1}\) is bounded). Dividing \(\beta'\) by \(\psi^2\) and differentiating gives
\[
 -\left(\frac{\beta'}{\psi^2}\right)' - (\lambda - \lambda_1)\frac{\beta}{\psi^2} = \left(\frac{p}{\psi}\right)' \ge 0 \qquad \text{on } (0,\infty)
\]
by~(1). Testing against \(-\beta^-\) and applying~\eqref{eq:dual-dirichlet} to \(\zeta = \beta^-\) yields
\[
 0 \ge \int_0^{\infty} \left(\frac{|(\beta^-)'|^2}{\psi^2} - (\lambda - \lambda_1)\frac{(\beta^-)^2}{\psi^2}\right)dx
 \ge (\lambda_2 - \lambda)\int_0^{\infty} \frac{(\beta^-)^2}{\psi^2}\,dx.
\]
Since \(\lambda < \lambda_2\), \(\beta^- \equiv 0\), proving~(2).
\end{proof}

From Lemma~\ref{lem:sturm-comparison} we deduce weight monotonicity of \(\lambda(p)\).

\begin{lemma}\label{lem:coercivity-transfer}
Under the hypotheses of Proposition~\ref{prop:order}, if \(p \in L^2(0,\infty)\) is positive on \((0,\infty)\) and \(\frac{p}{k}\) is nondecreasing on \((0,\infty)\), then \(\lambda(k) \ge \lambda(p)\).
\end{lemma}
\begin{proof}
Suppose to the contrary that \(\lambda := \lambda(k) < \lambda(p)\). By Proposition~\ref{prop:order}, \(A_f k = -V_k k\) with \(V_k \ge (\frac{\pi}{L})^2 > 0\) nonincreasing, so \(Q_f[k] < 0\), the first eigenvalue \(\lambda_1\) of \(A_f\) is negative with positive eigenfunction \(\psi\), and \(\lambda_1 < \lambda < \lambda(p) \le \lambda_2 \le 1\). By~\eqref{eq:coercivity-compact}, rescaling a minimizer gives \(\varphi \in H^2(0,\infty)\) with \(\varphi'(0) = 0\), \(\langle k, \varphi \rangle = 0\), and \((A_f - \lambda)\varphi = k\) (the multiplier is nonzero since \(\lambda \in (\lambda_1, \lambda_2)\)). By Lemma~\ref{lem:sturm-comparison}(2), \(\frac{\varphi}{\psi}\) is nondecreasing, so there exists \(x_0 > 0\) with \(\varphi \le 0\) on \((0, x_0)\) and \(\varphi \ge 0\) on \((x_0, \infty)\). Because \(\frac{p}{k}\) is nondecreasing, \(\langle p, \varphi \rangle = \int_0^\infty (\frac{p}{k} - \frac{p(x_0)}{k(x_0)})k\varphi\,dx \ge 0\). Setting \(t = \frac{\langle p, \varphi \rangle}{\langle p, \psi \rangle} \ge 0\) and \(\tilde{\varphi} = \varphi - t\psi \ne 0\), we have \(\langle p, \tilde{\varphi} \rangle = 0\) and, using \((\lambda_1 - \lambda)\langle \varphi, \psi \rangle = \langle k, \psi \rangle\),
\[
 Q_f[\tilde{\varphi}] - \lambda\|\tilde{\varphi}\|_{L^2(0,\infty)}^2
 = -2t\langle k, \psi \rangle + t^2(\lambda_1 - \lambda)\|\psi\|_{L^2(0,\infty)}^2 \le 0,
\]
contradicting \(\lambda < \lambda(p)\).
\end{proof}

Before proving Theorem~\ref{th:coercivity} in general, we treat the two limiting cases \(\omega \to \sqrt{3}^-\) (near \(w\)) and \(\omega \to 0^+\) (near \(Q\)), which are also needed in Section~\ref{sec:branch} and Appendix~\ref{sec:moments}. Set \(e_j(x) = \frac{\sech^j x}{\|\sech^j(\cdot)\|_{L^2(0,\infty)}}\) for \(j = 1, 2, 3\) (so \(e_1(x) = \sech x\)).

\begin{proposition}\label{prop:coercivity-1d}
Every symmetric periodic solution \(U \in C^2(\R^2)\) of~\eqref{eq:pde}--\eqref{eq:decay} satisfies \(f''(0) + 2f(0) - \sqrt{2} \le 0\) and \(f(x) \le f(0)\sech x\) on \([0,\infty)\); if moreover \(f(0)^2 \le \frac{8}{3}\), then \(\lambda_f > \frac{\pi^2}{4} - \frac{22}{9} > 0\). At \(w\), \(Q_w[\varphi] \ge \|\varphi\|_{L^2(0,\infty)}^2\) whenever \(\varphi \in H^1(0,\infty)\) satisfies \(\langle e_2, \varphi \rangle = 0\), with equality only for \(\varphi = 0\). Along \(\{U_\omega : 0 < \omega < \sqrt{3}\}\), \(\lim_{\omega\to\sqrt{3}^-} \lambda_{f_\omega} = 1\).
\end{proposition}
\begin{proof}
Define \(B(x,y) = U_x(x,y) + (2U(x,y) - w(x))\tanh x\) on \(\Omega_L\). Using \(\La_1(U_x) = 0\), \(-w'' + w = w^3\), and \(w' = -w\tanh x\), direct differentiation yields
\begin{equation}\label{eq:1d-barrier}
 (\La_1 + 2w^2)B = -(U - w)^2(4U + 5w)\tanh x \le 0 \qquad \text{in } \Omega_L.
\end{equation}
Since \(B(0,y) = 0\), \(\partial_y B = 0\) on \(\Sigma_0 \cup \Sigma_L\), and \(B\) decays exponentially as \(x \to \infty\), testing~\eqref{eq:1d-barrier} against \(B^+\) via~\eqref{eq:weighted-picone} with \(d = 1\) and \(h = -U_x > 0\) gives \(B \le 0\) in \(\Omega_L\). Evaluating \(B_x(0,0) \le 0\) gives \(f''(0) + 2f(0) - \sqrt{2} \le 0\). Along \(y = 0\), where \(f \ge w\) we have \(2f - w \ge f\), so \(B \le 0\) yields \(-\frac{f'}{f} \ge \tanh x\). Where \(f < w\), integrating \(\frac{d}{dx}(\frac{1}{2}(f')^2 - V(f)) = f'k < 0\) from \(x\) to \(\infty\) gives \((f')^2 > f^2 - \frac{1}{2}f^4\), hence \(-\frac{f'}{f} > \sqrt{1 - \frac{1}{2}f^2} > \tanh x\). Thus \((\frac{\sech x}{f(x)})' \ge 0\) on \((0,\infty)\) and \(f(x) \le f(0)\sech x\). Since \(\frac{g}{k}\) and \(\frac{f}{g}\) increase (Proposition~\ref{prop:order} and Lemma~\ref{lem:positive-derivatives}), \(\frac{e_1}{k}\) increases strictly, so Lemma~\ref{lem:coercivity-transfer} gives \(\lambda_f \ge \lambda(e_1)\).

For \(j = 2, 3\), consider \(Q_j[\varphi] = \int_0^\infty (|\varphi'|^2 + (1 - j(j+1)\sech^2 x)\varphi^2)\,dx\) and \(A_j = -\partial_x^2 + 1 - j(j+1)\sech^2 x\) (\(A_2 = A_w\)). With \(D = \partial_x + 2\tanh x\) and \(D^* = -\partial_x + 2\tanh x\), we have \(A_2 = D^* D - 3\), \(D e_2 = 0\), and \((D D^* - 3)\tanh x = \tanh x\); by the Picone identity with \(\tanh x \notin L^2(0,\infty)\), \(D D^* - 3\) on \(H^1_0(0,\infty)\) has spectrum in \([1,\infty)\) with no eigenvalue at \(1\). Thus \(A_2\) has simple eigenvalue \(-3\) with eigenfunction \(e_2\) and remaining spectrum in \([1,\infty)\) with no eigenvalue at \(1\). For \(A_3\), direct differentiation shows \(\sech^3 x\) and \(\sech x(1 - 5\tanh^2 x)\) are Neumann eigenfunctions with eigenvalues \(-8\) and \(0\) having \(0\) and \(1\) zeros on \((0,\infty)\), so these are the first two eigenvalues. Hence for all \(\varphi \in H^1(0,\infty)\),
\begin{equation}\label{eq:PT-forms}
 Q_2[\varphi] \ge \|\varphi\|_{L^2(0,\infty)}^2 - 4|\langle e_2, \varphi \rangle|^2, \qquad
 Q_3[\varphi] \ge -8|\langle e_3, \varphi \rangle|^2,
\end{equation}
with equality in the first iff \(\varphi \in \R e_2\); this proves the statement at \(w\).

If \(f(0)^2 \le \frac{8}{3}\), then \(3f^2 \le 8\sech^2 x\), so \(Q_f \ge \frac{2}{3}Q_2 + \frac{1}{3}Q_3\). Since \(\langle e_1, e_2 \rangle^2 = \frac{3\pi^2}{32}\) and \(\langle e_1, e_3 \rangle^2 = \frac{5}{6}\), for every nonzero \(\varphi\) with \(\langle e_1, \varphi \rangle = 0\), Bessel's inequality gives \(|\langle e_j, \varphi \rangle|^2 \le (1 - \langle e_1, e_j \rangle^2)\|\varphi\|_{L^2(0,\infty)}^2\), and~\eqref{eq:PT-forms} yields
\[
 \begin{aligned}
 Q_f[\varphi] &> \left[\frac{2}{3} - \frac{8}{3}\left(1 - \frac{3\pi^2}{32}\right) - \frac{8}{3}\left(1 - \frac{5}{6}\right)\right]\|\varphi\|_{L^2(0,\infty)}^2 \\
 &= \left(\frac{\pi^2}{4} - \frac{22}{9}\right)\|\varphi\|_{L^2(0,\infty)}^2,
 \end{aligned}
\]
giving \(\lambda_f \ge \lambda(e_1) > \frac{\pi^2}{4} - \frac{22}{9} > 0\) by~\eqref{eq:coercivity-compact}.

Finally, let \(\xi_\omega = \frac{k_\omega}{\|k_\omega\|_{L^2(0,\infty)}}\). Since \(V_{k_\omega} \ge \omega^2\) (Proposition~\ref{prop:order}), \(Q_{f_\omega}[\xi_\omega] \le -\omega^2\). By~\eqref{eq:PT-forms} and Proposition~\ref{prop:AB-continuum}, \(4(1 - \langle e_2, \xi_\omega \rangle^2) \le Q_w[\xi_\omega] + 3 \le (3 - \omega^2) + 3\|f_\omega^2 - w^2\|_{L^\infty(0,\infty)} \to 0\) as \(\omega \to \sqrt{3}^-\). For any unit \(\varphi \in H^1(0,\infty)\) orthogonal to \(\xi_\omega\), Bessel's inequality and~\eqref{eq:PT-forms} give
\[
 1 - 4\bigl(1 - \langle e_2, \xi_\omega \rangle^2\bigr) - 3\|f_\omega^2 - w^2\|_{L^\infty(0,\infty)} \le \lambda_{f_\omega} \le 1,
\]
so \(\lim_{\omega\to\sqrt{3}^-} \lambda_{f_\omega} = 1\).
\end{proof}

We next treat the large-period limit \(\omega \to 0^+\) via positivity at the radial ground state \(Q\).

\begin{proposition}\label{prop:coercivity-radial}
For the radial ground state \(Q\) and \(g_Q(x) = -\frac{Q'(x)}{x}\), the form \(Q_Q\) is strictly positive definite on \(\{\varphi \in H^1(0,\infty) : \langle g_Q, \varphi \rangle = 0\}\). Consequently, there exists \(\omega_0 \in (0, \sqrt{3})\) such that \(\inf_{\omega\in(0,\omega_0]} \lambda_{f_\omega} > 0\).
\end{proposition}
\begin{proof}
Write \(g = g_Q = \Gamma Q\), \(a = \frac{\Gamma g}{g}\), \(\mu = \frac{g}{Q}\), and \(R_Q = \frac{Q\Gamma g}{g^2}\). By~\eqref{eq:radial-order} and Lemma~\ref{lem:positive-derivatives}, \(\partial_\sigma(\frac{Q}{g}) = R_Q - 1 > 0\) and \(\partial_\sigma a < 0\) on \([0,\infty)\).

We first prove \(1 < R_Q < 2\) on \([0,\infty)\). Putting \(F_0(\sigma) = \frac{Q(\sqrt{2\sigma})}{M}\), strict convexity of \(\log F_0\) in~\eqref{eq:radial-order} gives \(F_0(\sigma)^4 < F_0(2\sigma)^2\) for \(\sigma > 0\). Pohozaev's identity \(\int_{\R^2} V(Q)\,dx\,dy = 0\) therefore gives
\[
 \begin{aligned}
 2\int_0^{\infty} F_0(\sigma)^2\,d\sigma &= M^2\int_0^{\infty} F_0(\sigma)^4\,d\sigma \\
 &< M^2\int_0^{\infty} F_0(2\sigma)^2\,d\sigma = \frac{M^2}{2}\int_0^{\infty} F_0(\sigma)^2\,d\sigma,
 \end{aligned}
\]
so \(M > 2\). Rewriting \(Q'' + \frac{1}{r}Q' = Q - Q^3\) in \(\sigma = \frac{r^2}{2}\) and dividing by \(Q\) gives
\begin{equation}\label{eq:RQ-id}
 2\sigma\mu^2 R_Q = 2\mu + 1 - Q^2 \qquad (\sigma \ge 0).
\end{equation}
Thus \(\lim_{\sigma\to\infty} R_Q(\sigma) = 1\) by Lemma~\ref{lem:rad-slope}. Differentiating~\eqref{eq:RQ-id} using \(\mu_\sigma = (1 - R_Q)\mu^2\) and \(Q_\sigma = -\mu Q\) yields \(\sigma\mu(R_Q)_\sigma = (R_Q - 1) - \mu + (2 - R_Q)Q^2\). At \(\sigma = 0\), \(\mu(0) = \frac{1}{2}(M^2 - 1)\) and \(M > 2\) give \(R_Q(0) = \frac{3M^2 - 1}{2(M^2 - 1)} < \frac{11}{6} < 2\). If \(\max_{\sigma\ge 0} R_Q(\sigma) \ge 2\), there exist \(0 < \sigma_1 \le \sigma_2\) with \(R_Q(\sigma_1) = R_Q(\sigma_2) = 2\), \((R_Q)_\sigma(\sigma_1) \ge 0\), and \((R_Q)_\sigma(\sigma_2) \le 0\); evaluating at \(R_Q = 2\) gives \(\mu(\sigma_1) \le 1 \le \mu(\sigma_2)\), forcing \(\sigma_1 = \sigma_2\), \(\mu(\sigma_1) = 1\), and \((R_Q)_\sigma(\sigma_1) = 0\), whence \(\sigma_1(R_Q)_{\sigma\sigma}(\sigma_1) = -\mu_\sigma(\sigma_1) = 1 > 0\), impossible at a maximum. Hence \(1 < R_Q < 2\).

Define \(T(x) = \frac{1}{2}Q(x) + x Q'(x)\). Direct differentiation gives \(A_Q T = -Q - \frac{1}{2}g\), while integration by parts yields \(\langle g, T \rangle = -\frac{1}{2}\int_0^\infty x Q^2(g/Q)'\,dx > 0\). For each \(\lambda \le 0\), the ratio
\[
 S_\lambda(x) := \frac{(A_Q - \lambda)T(x)}{g(x)} = -\left(1 + \frac{\lambda}{2}\right)\frac{Q(x)}{g(x)} + \lambda x^2 - \frac{1}{2}
\]
satisfies \(\partial_\sigma S_\lambda = -(R_Q - 1) + \frac{\lambda}{2}(5 - R_Q) < 0\), so \(S_\lambda\) is strictly decreasing on \((0,\infty)\).

Suppose for contradiction that \(\lambda := \inf\{Q_Q[\varphi] : \varphi \in H^1(0,\infty),\ \langle g, \varphi \rangle = 0,\ \|\varphi\|_{L^2(0,\infty)} = 1\} \le 0\). Since \(\La_4 g = 0\) gives \(A_Q g = -3a g\) with \(a\) strictly decreasing, we have \(\lambda_1 < 0\) (with positive eigenfunction \(\psi\)) and \((\frac{g}{\psi})' > 0\) by Lemma~\ref{lem:sturm-comparison}(1). Any second eigenfunction \(\eta\) of \(A_Q\) (if \(\lambda_2 < 1\)) changes sign once at some \(x_1 > 0\), giving \(\langle g, \eta \rangle = \int_0^\infty (\frac{g}{\psi} - \frac{g(x_1)}{\psi(x_1)})\psi\eta\,dx > 0\) (choosing the sign of \(\eta\)), so \(\lambda_1 < \lambda < \lambda_2\). By~\eqref{eq:coercivity-compact}, rescaling a minimizer yields \(\varphi \in H^2(0,\infty)\) with \(\varphi'(0) = 0\), \(\langle g, \varphi \rangle = 0\), and \((A_Q - \lambda)\varphi = g\). By Lemma~\ref{lem:sturm-comparison}(2), \(\varphi\) changes sign once at some \(x_0 > 0\) from nonpositive to nonnegative, yielding the contradiction
\[
 0 < \langle g, T \rangle = \langle (A_Q - \lambda)\varphi, T \rangle = \int_0^{\infty} \bigl(S_\lambda(x) - S_\lambda(x_0)\bigr)g(x)\varphi(x)\,dx < 0.
\]
Hence \(Q_Q\) is strictly positive definite on \(g_Q^\perp\). Finally, if \(\lambda_{f_{\omega_j}} \le \frac{1}{j}\) for some \(\omega_j \to 0^+\) with unit vectors \(\varphi_j \in H^1(0,\infty)\) orthogonal to \(k_{\omega_j}\), Lemma~\ref{lem:large-period} gives \(f_{\omega_j} \to Q\) in \(L^\infty(0,\infty)\) and \(k_{\omega_j} \to g_Q\) in \(L^2(0,\infty)\); passing to a weak limit \(\varphi_j \rightharpoonup \varphi\) in \(H^1(0,\infty)\) gives \(\langle g_Q, \varphi \rangle = 0\) and \(0 \ge Q_Q[\varphi] + 1 - \|\varphi\|_{L^2(0,\infty)}^2\), a contradiction.
\end{proof}

To prove Theorem~\ref{th:coercivity} globally, we rely on the following derivative-ratio bounds, proved in Appendix~\ref{sec:moments}.

\begin{lemma}\label{lem:derivative-ratios}
For every \(U\) in \(\{U_\omega : 0 < \omega < \sqrt{3}\}\), put \(R = \frac{f\Gamma g}{g^2}\) and \(r = \frac{g\Gamma^2 g}{(\Gamma g)^2}\). Then \(\lim_{x\to\infty} R(x) = \lim_{x\to\infty} r(x) = 1\), and \(1 < R(x) < 2\), \(1 \le r(x)\), \(\sup_{x\ge 0} r(x) < \frac{5}{3}\) for all \(x \ge 0\).
\end{lemma}

The bound \(\sup_{x\ge 0} r(x) < \frac{5}{3}\) yields a weighted Hardy--Poincar\'e inequality.

\begin{lemma}\label{lem:weighted}
Let \(U\) lie in \(\{U_\omega : 0 < \omega < \sqrt{3}\}\), with \(g = \Gamma f\) and \(a = \frac{\Gamma g}{g}\). If \(q\) is locally absolutely continuous on \([0,\infty)\) with \(\int_0^\infty g^2 |q'|^2\,dx < \infty\) and \(\int_0^\infty g^2 q\,dx = 0\), then
\begin{equation}\label{eq:schur}
 \int_0^{\infty} a g^2 q^2\,dx \le \frac{1}{3}\int_0^{\infty} g^2 |q'|^2\,dx,
\end{equation}
with equality if and only if \(q \equiv 0\).
\end{lemma}
\begin{proof}
Put \(I = \int_0^\infty g^2\,dx\), \(\bar{a} = \frac{1}{I}\int_0^\infty a g^2\,dx\), \(m = \frac{1}{I}\int_0^\infty \sigma g^2\,dx\), and \(C(x) = \int_x^\infty (\bar{a} - a)g^2\,dt\) (\(C(0) = C(\infty) = 0\)). Since \(\sigma a g^2 = -\frac{x}{4}(g^2)'\), integrating by parts gives \(\int_x^\infty \sigma a g^2\,dt = \frac{1}{4}(x g(x)^2 + \int_x^\infty g^2\,dt)\) and \(\int_0^x \sigma a g^2\,ds = \frac{1}{4}(-x g(x)^2 + \int_0^x g^2\,ds)\), whence
\[
 J(x) := \int_0^x\int_x^{\infty} \bigl(\sigma(t) - \sigma(s)\bigr)a(s)g(s)^2 a(t)g(t)^2\,dt\,ds = \frac{I}{4}\bigl(\bar{a}\,x g(x)^2 + C(x)\bigr).
\]
By Lemma~\ref{lem:derivative-ratios}, \(0 \le \partial_\sigma(\frac{1}{a}) = r - 1 < \frac{2}{3}\), so \(0 \le \frac{1}{a(t)} - \frac{1}{a(s)} < \frac{2}{3}(\sigma(t) - \sigma(s))\) for \(0 < s < x < t\). Multiplying by \(a(s)g(s)^2 a(t)g(t)^2\) and integrating gives \(0 \le I C(x) < \frac{2}{3}J(x)\), whence \(0 \le C(x) < \frac{1}{5}\bar{a}\,x g(x)^2\). Integrating by parts using \(C' = -(\bar{a} - a)g^2\) yields
\[
 \int_0^{\infty} x C(x)\,dx = -\int_0^{\infty} \sigma C'\,dx = I\left(m\bar{a} - \frac{1}{4}\right);
\]
combining with \(C(x) < \frac{2}{5}\bar{a}\,\sigma(x)g(x)^2\) gives \(m\bar{a} - \frac{1}{4} < \frac{2}{5}m\bar{a}\), so \(m\bar{a} < \frac{5}{12}\).

Assume first that \(q\) is bounded with \(\int_0^\infty g^2 q\,dx = 0\). Integration by parts gives \(\int_0^\infty a g^2 q\,dx = \int_0^\infty C' q\,dx = -\int_0^\infty C q'\,dx\), so expanding \((q(t) - q(s))^2\) yields
\[
 \begin{aligned}
 I\bar{a}\int_0^{\infty} a g^2 q^2\,dx
 &= \int_0^{\infty}\int_s^{\infty} \bigl(q(t) - q(s)\bigr)^2 a(s)g(s)^2 a(t)g(t)^2\,dt\,ds \\
 &\quad + \left(\int_0^{\infty} C q'\,dx\right)^2.
 \end{aligned}
\]
By Cauchy--Schwarz, we have \((q(t) - q(s))^2 \le (\sigma(t) - \sigma(s))\int_s^t \frac{|q'|^2}{x}\,dx\) and \((\int_0^\infty C q'\,dx)^2 \le (\int_0^\infty t C\,dt)(\int_0^\infty \frac{C}{x}|q'|^2\,dx)\). Applying Fubini's theorem and inserting \(J(x)\) and \(\int_0^\infty t C\,dt\) gives
\[
 \begin{aligned}
 I\bar{a}\int_0^{\infty} a g^2 q^2\,dx
 &\le \int_0^{\infty} \frac{J(x) + C(x)\int_0^{\infty} t C(t)\,dt}{x}|q'(x)|^2\,dx \\
 &= I\bar{a}\int_0^{\infty} \left(\frac{1}{4}g^2 + \frac{m C}{x}\right)|q'|^2\,dx \\
 &\le I\bar{a}\left(\frac{1}{4} + \frac{1}{5}m\bar{a}\right)\int_0^{\infty} g^2 |q'|^2\,dx.
 \end{aligned}
\]
For general \(q\), apply this bound to the truncations \(q_n = \max\{-n, \min\{n, q\}\} - c_n\) (with \(\int_0^\infty g^2 q_n\,dx = 0\), \(c_n \to 0\)) and let \(n \to \infty\) via Fatou's lemma to obtain~\eqref{eq:schur} with constant \(\frac{1}{4} + \frac{1}{5}m\bar{a} < \frac{1}{3}\); hence equality forces \(q' \equiv 0\) and thus \(q \equiv 0\).
\end{proof}

We now complete the proof of Theorem~\ref{th:coercivity}.

\begin{proof}[Proof of Theorem~\ref{th:coercivity}]
Evaluating \(\La_3 g = 0\) along \(y = 0\) gives \(A_f g = -W_g g\) with \(W_g = 2a + \frac{\Gamma k}{g}\), and Proposition~\ref{prop:order} gives \(3a - W_g = \frac{\Gamma(g - k)}{g} > 0\) on \([0,\infty)\). For any nonzero \(\varphi \in H^1(0,\infty)\) with \(\langle g, \varphi \rangle = 0\), put \(q = \frac{\varphi}{g}\). Since \(x a = -\frac{g'}{g} \to 1\) (Lemma~\ref{lem:asymptotic-decay}) is bounded, \(g q' = \varphi' + x a\varphi \in L^2(0,\infty)\). Applying the Picone identity with \(h = g\) and Lemma~\ref{lem:weighted} yields
\[
 Q_f[\varphi] = \int_0^{\infty} g^2 |q'|^2\,dx - \int_0^{\infty} W_g \varphi^2\,dx
 \ge \int_0^{\infty} (3a - W_g)\varphi^2\,dx > 0.
\]
Hence \(\lambda(g) > 0\) by~\eqref{eq:coercivity-compact}. Since \((\frac{g}{k})' > 0\) by Proposition~\ref{prop:order}, Lemma~\ref{lem:coercivity-transfer} gives \(\lambda_f = \lambda(k) \ge \lambda(g) > 0\).
\end{proof}

\section{Parametrization by the Hamiltonian and Morse index}\label{sec:branch}

Using Theorem~\ref{th:coercivity}, we parametrize the family \(\{U_\omega : 0 < \omega < \sqrt{3}\}\) real analytically by the Hamiltonian \(H \in (0, \frac{4}{3})\) and compute the Morse index of \(\La_1 = -\Delta + 1 - 3U_H^2\) on a half-period strip.

We first sharpen the local bifurcation from \(w(x) = \sqrt{2}\,\sech x\) at \(\omega = \sqrt{3}\) (compare~\cite[Theorem~1]{D}). Recall \(\phi(x) = \sech^2 x\). For \(\eta \in (0,1)\) and a domain \(D \subset \R^2\), set \(m_\eta(x) = e^{\eta\sqrt{1+x^2}}\) and write \(L^2_\eta(D)\) and \(H^2_\eta(D)\) for the spaces of functions \(u\) with \(m_\eta u \in L^2(D)\) and \(m_\eta u \in H^2(D)\), respectively.

\begin{lemma}\label{lem:bifurcation-branch}
Let \(\mathbb{T} = \R / 2\pi\mathbb{Z}\). Near \((\sqrt{3}, w)\) in \(\R \times \{G \in H^2(\R \times \mathbb{T}) : G(-x,\theta) = G(x,\theta)\}\), the solutions \((\omega, G)\) of \(-\partial_{xx} G - \omega^2\partial_{\theta\theta} G + G = G^3\) consist of \(G \equiv w\) together with a real-analytic two-parameter family \((\omega(b_1, b_2), G_{(b_1, b_2)})\) for \((b_1, b_2) \in B_\delta(0) \subset \R^2\) (in \(H^2(\R \times \mathbb{T})\) and \(H^2_\eta(\R \times \mathbb{T})\) for each \(\eta \in (0,1)\)), satisfying
\[
 G_{(b_1, b_2)}(x, \theta) = w(x) + b_1\phi(x)\cos\theta + b_2\phi(x)\sin\theta + O(b_1^2 + b_2^2).
\]
Moreover, along \((b_1, b_2) = (b, 0)\) with \(b > 0\) small, the half-period \(L(b) = \frac{\pi}{\omega(b, 0)}\) satisfies \(L'(b) > 0\).
\end{lemma}
\begin{proof}
Expanding even-in-\(x\) functions in Fourier series in \(\theta\), the linearization \(L_0 = -\partial_{xx} - 3\partial_{\theta\theta} + 1 - 3w^2\) acts on mode \(n \ge 0\) as \(A_w + 3n^2\). By Proposition~\ref{prop:coercivity-1d}, \(\sigma(A_w) = \{-3\} \cup [1,\infty)\) with simple ground state \(\phi\), so \(\ker L_0 = \operatorname{span}\{\phi(x)\cos\theta, \phi(x)\sin\theta\}\) and \(L_0\) is invertible on \((\ker L_0)^\perp\) in \(H^2(\R \times \mathbb{T})\) and \(H^2_\eta(\R \times \mathbb{T})\) for every \(\eta \in (0,1)\) (since the constant-coefficient decay rate is \(\sqrt{1 + 3n^2} \ge 1 > \eta\)). By Lyapunov--Schmidt reduction, \(\mathbb{O}(2)\)-equivariance in \(\theta\), and the real-analytic implicit function theorem, the bifurcation equation reduces to \(\mathbf{b}\,\Phi(\omega, |\mathbf{b}|^2) = 0\) for \(\mathbf{b} = (b_1, b_2) \in B_\delta(0)\), with \(\Phi(\omega, 0) = c(\omega^2 - 3)\) (\(c > 0\)), uniquely yielding the family.

Along \(\mathbf{b} = (b, 0)\), write \(G_{(b,0)}(x,\theta) = w(x) + b\phi(x)\cos\theta + b^2(B_0(x) + B_2(x)\cos(2\theta)) + O(b^3)\) and \(\omega(b,0)^2 = 3 + \nu b^2 + O(b^4)\). At order \(b^2\), \(A_w B_0 = \frac{3}{2}w\phi^2\) and \((A_w + 12)B_2 = \frac{3}{2}w\phi^2\) on \((0,\infty)\) with \(B_0'(0) = B_2'(0) = 0\). Direct substitution verifies \(B_0(x) = \sqrt{2}(\frac{1}{4}\sech^3 x - \frac{1}{2}\sech x)\) and \((A_w + 12)(\frac{\sqrt{2}}{4}\sech^3 x - B_2) = \sqrt{2}\sech^3 x > 0\); since \(13 - 6\sech^2 x > 0\), the maximum principle gives \(B_2(x) < \frac{\sqrt{2}}{4}\sech^3 x\). Pairing the \(O(b^3)\) coefficient of \(\cos\theta\) with \(\phi\) in \(L^2(0,\infty)\) yields
\[
 \begin{aligned}
 \nu\int_0^{\infty} \phi^2\,dx
 &= \int_0^{\infty} \left(6w\phi^2\left(B_0 + \frac{1}{2}B_2\right) + \frac{3}{4}\phi^4\right)dx \\
 &< \int_0^{\infty} \left(\frac{21}{4}\sech^8 x - 6\sech^6 x\right)dx = -\frac{4}{5} < 0.
 \end{aligned}
\]
Hence \(\nu < 0\), so \(L'(b) > 0\) for small \(b > 0\).
\end{proof}

Next we obtain a local real-analytic parametrization by \(H\) around each \(U_{\omega_0}\). Let \(\Omega = (0,\infty) \times (0,1)\), \(H^2_N(\Omega) = \{G \in H^2(\Omega) : \partial_\nu G = 0 \text{ on } \partial\Omega\}\), and \(H^2_{N,\eta}(\Omega) = \{G \in H^2_\eta(\Omega) : \partial_\nu G = 0 \text{ on } \partial\Omega\}\).

\begin{proposition}\label{prop:local-H}
Fix \(\omega_0 \in (0, \sqrt{3})\) and set \(\widetilde{U}_\omega(x,t) = U_\omega(x, L_\omega t)\) on \(\Omega\), where \(L_\omega = \frac{\pi}{\omega}\). Near \((\widetilde{U}_{\omega_0}, L_{\omega_0})\) in \(H^2_N(\Omega) \times (0,\infty)\) (and in \(H^2_{N,\eta}(\Omega) \times (0,\infty)\) for every \(\eta \in (0,1)\)), the solutions \((\widetilde{U}, L)\) of \(-\widetilde{U}_{xx} - L^{-2}\widetilde{U}_{tt} + \widetilde{U} = \widetilde{U}^3\) are uniquely determined as real-analytic functions of \(H = 2\int_0^\infty(\frac{1}{2}\widetilde{U}_x(x,0)^2 + V(\widetilde{U}(x,0)))\,dx\). Moreover, \(\omega \mapsto (\widetilde{U}_\omega, L_\omega)\) is continuous from \((0,\sqrt{3})\) into \(H^2_N(\Omega) \times (0,\infty)\).
\end{proposition}
\begin{proof}
Define \(\mathcal{A} = (\mathcal{F}, \mathcal{E}) : H^2_N(\Omega) \times (0,\infty) \to L^2(\Omega) \times \R\) by \(\mathcal{F}(G, l) = -G_{xx} - l^{-2}G_{tt} + G - G^3\) and \(\mathcal{E}(G) = \int_0^\infty (\frac{1}{2}G_x(x,0)^2 + V(G(x,0)))\,dx\). At \((\widetilde{U}, L) = (\widetilde{U}_{\omega_0}, L_{\omega_0})\), put \(U = U_{\omega_0}\), \(k_0(x) = -U_{yy}(x,0) > 0\), and \(k_L(x) = U_{yy}(x,L) > 0\). Differentiating and integrating by parts in \(x\) (using \(-U_{xx} + U - U^3 = -k_0\) on \(y = 0\)) gives
\begin{equation}\label{eq:linearized-A}
 \begin{aligned}
 D\mathcal{F}(\widetilde{U}, L)[b, \ell] &= \left(-\partial_{xx} - \frac{1}{L^2}\partial_{tt} + 1 - 3\widetilde{U}^2\right)b + \frac{2\ell}{L^3}\widetilde{U}_{tt}, \\
 D\mathcal{E}(\widetilde{U})[b] &= -\int_0^{\infty} k_0(x)b(x,0)\,dx.
 \end{aligned}
\end{equation}

Let \((b, \ell) \in \ker D\mathcal{A}(\widetilde{U}, L)\) and define \(\eta(x,y) = b(x, \frac{y}{L}) - \frac{\ell}{L}y U_y(x,y)\) on \(\Omega_L\). Using \(\La_1(y U_y) = -2U_{yy}\), we find
\begin{equation}\label{eq:physical-kernel}
 \begin{gathered}
 \La_1\eta = 0 \quad \text{in } \Omega_L, \qquad \eta_x(0,y) = 0 \quad (0 < y < L), \\
 \int_0^{\infty} k_0(x)\eta(x,0)\,dx = 0, \quad \eta_y(x,0) = 0, \quad \eta_y(x,L) = -\ell k_L(x) \quad (x > 0).
 \end{gathered}
\end{equation}
With \(A(y) = -\partial_{xx} + 1 - 3U(\cdot, y)^2\) (Neumann at \(x = 0\)), both \(\eta\) and \(v = -U_y\) solve \(w_{yy} = A(y)w\), so \(\frac{d}{dy}\int_0^\infty (v\eta_y - v_y\eta)\,dx = 0\). Evaluating at \(y = 0, L\) (where \(v = 0\), \(v_y(\cdot, 0) = k_0\), \(v_y(\cdot, L) = -k_L\)) gives \(\int_0^\infty k_L(x)\eta(x,L)\,dx = -\int_0^\infty k_0(x)\eta(x,0)\,dx = 0\). Define for \(y \in [0, L]\),
\[
 N(y) = \int_0^{\infty} \eta^2\,dx, \qquad
 E(y) = \int_0^{\infty} \bigl(\eta_y^2 - \eta_x^2 - (1 - 3U^2)\eta^2\bigr)\,dx.
\]
Then \(N'(0) = N'(L) = 0\) by~\eqref{eq:physical-kernel}, \(E(0) = -Q_f[\eta(\cdot, 0)] \le 0\) by Theorem~\ref{th:coercivity}, and differentiating using \(\eta_{yy} = A(y)\eta\) gives
\[
 E'(y) = -6\int_0^{\infty} U v \eta^2\,dx \le 0, \quad
 N''(y) = 4\int_0^{\infty} \eta_y^2\,dx - 2E(y) \ge 0
\]
for \(0 < y < L\).
Since \(N'(0) = N'(L) = 0\), we get \(N'' \equiv 0\), so \(\eta_y \equiv 0\) and \(Q_f[\eta(\cdot, 0)] = -E(0) = 0\). By Theorem~\ref{th:coercivity}, \(\eta(\cdot, 0) = 0\), hence \(\eta \equiv 0\), \(\ell = 0\), and \(b \equiv 0\).

Because \(A_l^0 = -\partial_{xx} - l^{-2}\partial_{tt} + 1\) is an isomorphism from \(H^2_N(\Omega)\) onto \(L^2(\Omega)\) and from \(H^2_{N,\eta}(\Omega)\) onto \(L^2_\eta(\Omega)\) (its \(n\)-th cosine mode decays at rate \(\sqrt{1 + (n\pi/l)^2} \ge 1 > \eta\)), while multiplication by \(-3\widetilde{U}^2\) is compact, \(D\mathcal{A}(\widetilde{U}, L)\) has Fredholm index \(0\) and trivial kernel, hence is an isomorphism in both unweighted and weighted spaces. The real-analytic implicit function theorem yields the local parametrization. Finally, by Proposition~\ref{prop:AB-continuum} and Lemma~\ref{lem:large-period}, \(A_{L_{\omega_0}}^0(\widetilde{U}_\omega - \widetilde{U}_{\omega_0}) = (\widetilde{U}_\omega^3 - \widetilde{U}_{\omega_0}^3) + (L_\omega^{-2} - L_{\omega_0}^{-2})\partial_{tt}\widetilde{U}_\omega \to 0\) in \(L^2(\Omega)\) as \(\omega \to \omega_0\), giving continuity into \(H^2_N(\Omega)\).
\end{proof}

Combining Proposition~\ref{prop:local-H} with the endpoint limits yields a global parametrization by \(H\).

\begin{proposition}\label{prop:global-H}
Along \(\{U_\omega : 0 < \omega < \sqrt{3}\}\), \(h(\omega) := H[U_\omega]\) is a strictly increasing homeomorphism from \((0, \sqrt{3})\) onto \((0, \frac{4}{3})\). Writing \(U_H = U_{\omega(H)}\) and \(L(H) = \frac{\pi}{\omega(H)}\), the least period \(P(H) = 2L(H)\) is real analytic and strictly decreasing on \((0, \frac{4}{3})\) with \(\lim_{H\to 0^+} P(H) = \infty\), \(\lim_{H\to(\frac{4}{3})^-} P(H) = \frac{2\pi}{\sqrt{3}}\), and \(\inf_{H\in(0,\frac{4}{3})} \lambda_{f_H} > 0\). In particular, \(L'(H) \le 0\) and \(L'\) has only isolated zeros.
\end{proposition}
\begin{proof}
By Proposition~\ref{prop:local-H}, \(h\) is continuous and locally injective, hence strictly monotone. By the uniform decay of Lemma~\ref{lem:large-period} together with \(U_\omega \to Q\) as \(\omega \to 0^+\) and \(U_\omega \to w\) as \(\omega \to \sqrt{3}^-\) (Proposition~\ref{prop:AB-continuum}), we obtain \(\lim_{\omega\to 0^+} h(\omega) = H[Q] = 0\) and \(\lim_{\omega\to\sqrt{3}^-} h(\omega) = H[w] = \frac{4}{3}\). Thus \(h\) is a strictly increasing homeomorphism onto \((0, \frac{4}{3})\), and \(P(H) = 2L(H)\) is real analytic and strictly decreasing, so \(L'(H) \le 0\) has only isolated zeros. Finally, \(\inf_{H\in(0,\frac{4}{3})} \lambda_{f_H} > 0\) follows from Propositions~\ref{prop:coercivity-1d} and~\ref{prop:coercivity-radial} near the endpoints and~\eqref{eq:coercivity-compact} plus Theorem~\ref{th:coercivity} on compact subintervals.
\end{proof}

We now determine the Morse index of \(\La_1 = -\Delta + 1 - 3U_H^2\) on \(\R \times (0, L(H))\) and \(\Omega_{L(H)}\).

\begin{lemma}\label{lem:index}
Let \(H \in (0, \frac{4}{3})\), \(U = U_H\), and \(L = L(H)\). Then the Neumann operator \(\La_1 = -\Delta + 1 - 3U^2\) has exactly one negative eigenvalue on \(\R \times (0, L)\) and on \(\Omega_L\). Moreover:
\begin{enumerate}
\item With Dirichlet data on \(\Sigma_{\mathrm{ax}}\) and Neumann data on \(\Sigma_0 \cup \Sigma_L\), the quadratic form of \(\La_1\) on \(\Omega_L\) is nonnegative with simple kernel \(\R U_x\).
\item With Dirichlet data on \(y = 0, L\) (and Neumann data on \(\Sigma_{\mathrm{ax}}\) on \(\Omega_L\)), the quadratic form of \(\La_1\) on \(\R \times (0, L)\) or \(\Omega_L\) is nonnegative with simple kernel \(\R U_y\).
\end{enumerate}
\end{lemma}
\begin{proof}
Assertions~(1) and~(2) follow from~\eqref{eq:weighted-picone} with \(d = 1\) and \(h = -U_x > 0\) or \(h = -U_y > 0\). Splitting functions on \(\R \times (0,L)\) into even and odd parts in \(x\) shows by~(1) that the negative Neumann eigenvalues coincide with those on \(\Omega_L\).

On \(\Omega = (0,\infty) \times (0,1)\), the self-adjoint operator \(T_H = -\partial_{xx} - L(H)^{-2}\partial_{tt} + 1 - 3\widetilde{U}_H^2\) on \(H^2_N(\Omega)\) has essential spectrum \([1,\infty)\) and satisfies \(\langle \widetilde{U}_H, T_H\widetilde{U}_H \rangle_{L^2(\Omega)} = -2\int_\Omega \widetilde{U}_H^4\,dx\,dt < 0\), so it has at least one negative eigenvalue. Along any real-analytic curve \(s \mapsto (\widetilde{U}(s), L(s))\) and simple eigenpair \(T_{H(s)} e(s) = \lambda(s) e(s)\), differentiating the equation yields \(T_{H(s)}\widetilde{U}_s = -\frac{2L_s}{L^3}\widetilde{U}_{tt}\), whence
\begin{equation}\label{eq:strip-crossing}
 \lambda(s)\langle e(s), \widetilde{U}_s(s) \rangle_{L^2(\Omega)} = -\frac{2L_s(s)}{L(s)^3}\langle e(s), \widetilde{U}_{tt}(s) \rangle_{L^2(\Omega)}.
\end{equation}
At \(H = \frac{4}{3}\) (\(\widetilde{U} = w\), \(L = \frac{\pi}{\sqrt{3}}\)), Fourier separation and Proposition~\ref{prop:coercivity-1d} show that \(T_{4/3}\) has a unique negative eigenvalue \(-3\), a simple zero eigenvalue spanned by \(e_*(x,t) = \phi(x)\cos(\pi t)\), and remaining spectrum in \([1,\infty)\). Along \(s = b > 0\) from Lemma~\ref{lem:bifurcation-branch}, \(L_b(b) > 0\), \(\langle e(b), \widetilde{U}_b(b) \rangle_{L^2(\Omega)} \to \|e_*\|_{L^2(\Omega)}^2 > 0\), and \(b^{-1}\langle e(b), \widetilde{U}_{tt}(b) \rangle_{L^2(\Omega)} \to -\pi^2\|e_*\|_{L^2(\Omega)}^2 < 0\), so~\eqref{eq:strip-crossing} gives \(\lambda(b) > 0\) for small \(b > 0\); hence \(T_H\) has Morse index one near \(H = \frac{4}{3}\).

If \(0 \in \sigma(T_{H_0})\) for some \(H_0 \in (0, \frac{4}{3})\), then \(\ker T_{H_0} = \R e_0\) is simple (otherwise some nonzero \(b \in \ker T_{H_0}\) would obey \(D\mathcal{E}(\widetilde{U}_{H_0})[b] = 0\), contradicting Proposition~\ref{prop:local-H}). Surjectivity of \(D\mathcal{F}(\widetilde{U}_{H_0}, L(H_0))\) implies \(\langle e_0, \partial_{tt}\widetilde{U}_{H_0} \rangle_{L^2(\Omega)} \ne 0\), so~\eqref{eq:strip-crossing} at \(s = H_0\) forces \(L'(H_0) = 0\), whence \(\partial_H\widetilde{U}_H|_{H_0} \in \R e_0\setminus\{0\}\) (as \(2D\mathcal{E}[\partial_H\widetilde{U}_H] = 1\)). Near \(H_0\),~\eqref{eq:strip-crossing} gives
\[
 \lambda(H) = -\frac{2L'(H)}{L(H)^3}\cdot\frac{\langle e(H), \partial_{tt}\widetilde{U}_H \rangle_{L^2(\Omega)}}{\langle e(H), \partial_H\widetilde{U}_H \rangle_{L^2(\Omega)}}.
\]
Since \(L'(H) \le 0\) has an isolated zero at \(H_0\) (Proposition~\ref{prop:global-H}), \(\lambda(H)\) does not change sign across \(H_0\). Thus the Morse index remains \(1\) on \((0, \frac{4}{3})\).
\end{proof}

\section{Invertibility of the value and gradient map}\label{sec:evaluation}

Let \(\mathcal{M}\) denote the set of all distinct spatial translates of \(\{U_H : 0 < H < \frac{4}{3}\}\) and \(w\). We prove that evaluating a solution and its gradient at the origin, \(\Psi(U) = (U(0,0), U_x(0,0), U_y(0,0))\), maps \(\mathcal{M}\) diffeomorphically onto \(\mathcal{O} = \{(a,p,q) \in \R^3 : 0 < a < M,\ p^2 + q^2 < F(a)\}\).

Fix \(H \in (0, \frac{4}{3})\) and put \(U = U_H\), \(L = L(H)\), \(\psi = \partial_H U_H\) (at fixed \((x,y)\)), \(h = -U_x\), and \(v = -U_y\). For a solution \(\varphi\) of \(\La_1\varphi = 0\) in an open set \(\Omega\), a \emph{nodal component} of \(\varphi\) is a connected component \(D\) of \(\{(x,y)\in\Omega : \varphi(x,y) > 0\}\) or \(\{(x,y)\in\Omega : \varphi(x,y) < 0\}\); we say \(D\) \emph{meets} \(\Sigma \subset \partial\Omega\) if \(\overline{D} \cap \Sigma\) contains a point where \(\varphi\) has the same strict sign as in \(D\).

We first record the boundary problem for \(\psi\) and the nodal restrictions forced by Lemma~\ref{lem:index}.

\begin{lemma}\label{lem:psi-bvp}
For each \(H \in (0, \frac{4}{3})\), put \(k_0(x) = -U_{yy}(x,0) > 0\) and \(k_L(x) = U_{yy}(x,L) > 0\). Then \(\psi = \partial_H U_H\) solves \(\La_1\psi = 0\) in \(\Omega_L\) with \(\partial_\nu\psi = 0\) on \(\Sigma_0 \cup \Sigma_{\mathrm{ax}}\), \(\partial_\nu\psi(x,L) = -L'(H)k_L(x) \ge 0\) for \(x > 0\), and
\begin{equation}\label{eq:signint}
 \int_0^{\infty} k_0(x)\psi(x,0)\,dx = -\frac{1}{2}, \qquad
 \int_0^{\infty} k_L(x)\psi(x,L)\,dx = \frac{1}{2}.
\end{equation}
Moreover, let \(\Omega \in \{\Omega_L, \R \times (0, L)\}\) and let \(\varphi\) be an exponentially decaying sign-changing solution of \(\La_1\varphi = 0\) in \(\Omega\). Writing \(\varphi_D = \varphi\,\mathbf{1}_D\) for any nodal component \(D\) of \(\varphi\), we have:
\begin{enumerate}
\item If \(\partial_\nu\varphi \ge 0\) on \(\partial\Omega\), then \(\{(x,y)\in\Omega : \varphi(x,y) < 0\}\) is connected, and no positive nodal component \(D_+\) can satisfy \(\int_{\partial\Omega}(\partial_\nu\varphi)\varphi_{D_+}\,ds \le 0\) unless \(D_+\) is the unique positive nodal component in \(\Omega\) (and symmetrically when \(\partial_\nu\varphi \le 0\)).
\item No nodal component \(D\) can vanish on the Dirichlet boundary of one of the mixed problems in Lemma~\ref{lem:index} while satisfying \(\int_{\partial\Omega}(\partial_\nu\varphi)\varphi_D\,ds \le 0\).
\end{enumerate}
\end{lemma}
\begin{proof}
Differentiating~\eqref{eq:pde}, \(U_x(0,y) = 0\), \(U_y(x,0) = 0\), and \(U_y(x, L(H)) = 0\) in \(H\) gives the boundary conditions for \(\psi\). Differentiating \(H = 2\int_0^\infty (\frac{1}{2}(U_x^2 - U_y^2) + V(U))\,dx\) at \(y_* \in \{0, L\}\) and integrating by parts in \(x\) yields \(\frac{1}{2} = \int_0^\infty (-U_{xx} + U - U^3)\psi\,dx = \int_0^\infty U_{yy}(x,y_*)\psi(x,y_*)\,dx\), giving~\eqref{eq:signint}.

On any nodal component \(D\) of \(\varphi\), testing \(\La_1\varphi = 0\) against \((\varphi - \epsilon)^+\mathbf{1}_D\) (or symmetrically for \(\varphi < 0\)) and letting \(\epsilon \to 0^+\) gives
\begin{equation}\label{eq:nodal-domain-form}
 \mathcal{Q}_\Omega[\varphi_D] := \int_{\Omega} \bigl(|\nabla\varphi_D|^2 + (1 - 3U^2)\varphi_D^2\bigr)\,dx\,dy
 = \int_{\partial\Omega} (\partial_\nu\varphi)\varphi_D\,ds.
\end{equation}
If \(\partial_\nu\varphi \ge 0\) on \(\partial\Omega\), then \(\mathcal{Q}_\Omega[\varphi_D] \le 0\) on every negative component. If there existed two disjoint nodal components \(D_1, D_2\) with \(\mathcal{Q}_\Omega[\varphi_{D_i}] \le 0\) and \(\Omega \setminus \overline{D_1 \cup D_2}\) having nonempty interior, choosing \((c_1, c_2) \ne (0,0)\) so that \(\Phi = c_1\varphi_{D_1} + c_2\varphi_{D_2}\) is orthogonal to the unique negative Neumann eigenfunction of \(\La_1\) on \(\Omega\) (Lemma~\ref{lem:index}) yields \(0 \le \mathcal{Q}_\Omega[\Phi] = c_1^2\mathcal{Q}_\Omega[\varphi_{D_1}] + c_2^2\mathcal{Q}_\Omega[\varphi_{D_2}] \le 0\). Thus \(\La_1\Phi = 0\) in \(\Omega\) while \(\Phi \equiv 0\) on a nonempty open subset, contradicting unique continuation and proving~(1). Similarly, in~(2), Lemma~\ref{lem:index} would force \(\varphi_D\) to be a nonzero multiple of \(-U_x\) or \(-U_y\), contradicting that \(\varphi\) changes sign.
\end{proof}

From Lemma~\ref{lem:psi-bvp} we deduce the corner signs of \(\psi\), constant sign along one horizontal side, and strict positivity of the axial Wronskian of \(\psi\) and \(U_y\).

\begin{lemma}\label{lem:corners-wronskian}
For every \(H \in (0, \frac{4}{3})\), \(\psi = \partial_H U_H\) satisfies
\begin{equation}\label{eq:corners}
 \psi(0,0) < 0 < \psi(0,L),
\end{equation}
at least one of \(\psi(\cdot, 0)\) or \(\psi(\cdot, L)\) has strict constant sign on \([0,\infty)\), and
\begin{equation}\label{eq:W}
 W_{\mathrm{ax}}(y) := \psi(0,y)U_{yy}(0,y) - U_y(0,y)\psi_y(0,y) > 0 \qquad \text{for all } y \in [0, L].
\end{equation}
\end{lemma}
\begin{proof}
Set \(\hat{\psi}(x,y) = -\psi(x,y) - L'(H)U_y(x,y)\) on \(\Omega_L\). Then \(\La_1\hat{\psi} = 0\), \(\partial_\nu\hat{\psi} = 0\) on \(\Sigma_{\mathrm{ax}} \cup \Sigma_L\), \(\partial_\nu\hat{\psi}(x,0) = -L'(H)k_0(x) \ge 0\), and \(\hat{\psi} = -\psi\) on \(\Sigma_0 \cup \Sigma_L\), so \(\hat{\psi}\) solves the same problem as \(\psi\) with \(\Sigma_0\) and \(\Sigma_L\) interchanged.

By~\eqref{eq:signint} and Lemma~\ref{lem:psi-bvp}(1)--(2), the negative set \(D_- = \{(x,y)\in\Omega_L : \psi(x,y) < 0\}\) is connected and meets both \(\Sigma_{\mathrm{ax}}\) and \(\Sigma_0\), while every positive nodal component \(D_+\) meets both \(\Sigma_{\mathrm{ax}} \cup \Sigma_L\) and \(\Sigma_0 \cup \Sigma_L\). Consequently, \(\psi\) has no zero of order \(m \ge 2\) in \(\Omega_L \cup \Sigma_0 \cup \Sigma_{\mathrm{ax}}\) (joining two negative sectors traps a positive sector away from the required boundary, using even reflection at a Neumann side since \(D_-\) meets it), and \(\psi\) cannot have the sign pattern \(-, +, -\) along \(\Sigma_0\) or \(\Sigma_{\mathrm{ax}}\).

Consider \(I = \{H \in (0, \frac{4}{3}) : \psi_H(0,0) < 0\}\). If \(H_0 \in (0, \frac{4}{3}) \cap \partial I\), then \(\psi_{H_0}(0,0) = 0\), so by even reflection in \(x\) and \(y\), the leading Taylor term of \(\psi_{H_0}\) at \((0,0)\) is \(c r^{2m}\cos(2m\theta)\) (\(c \ne 0\), \(m \ge 1\)). If \(c < 0\) and \(m \ge 2\), two negative sectors trap a positive sector away from \(\partial\Omega_L\); if \(c < 0\) and \(m = 1\), joining a negative point of \(D_-\) on \(\Sigma_{\mathrm{ax}}\) to a negative point on \(\Sigma_0\) near \((0,0)\) inside \(D_-\) traps the positive sector along \(\Sigma_{\mathrm{ax}}\) away from \(\Sigma_0 \cup \Sigma_L\). Hence \(c > 0\), so \(\psi_{H_0}(x_1, 0) > 0\) for small \(x_1 > 0\) while~\eqref{eq:signint} gives \(x_2 > x_1\) with \(\psi_{H_0}(x_2, 0) < 0\); nearby \(H' \in I\) then exhibit the forbidden pattern \(-, +, -\) on \(\Sigma_0\). Thus \(I\) is open and closed in \((0, \frac{4}{3})\), and symmetrically so is \(\{H \in (0, \frac{4}{3}) : \psi_H(0,L) > 0\}\). Along the local branch \(U_b(x,y) = w(x) + b\phi(x)\cos(\omega(b,0)y) + O(b^2)\) of Lemma~\ref{lem:bifurcation-branch}, we have \(k_0 = 3b\phi + O(b^2)\), \(\frac{dH}{db} = -6b\int_0^\infty \phi^2\,dx + O(b^2) < 0\), \(\partial_b U_b(0,0) = 1 + O(b)\), and \(\partial_b(U_b(0,L(b))) = -1 + O(b)\), giving \(\psi(0,0) < 0 < \psi(0,L)\) near \(H = \frac{4}{3}\) and hence on \((0, \frac{4}{3})\).

Thus \(\{x > 0 : \psi(x,0) < 0\}\) and \(\{x > 0 : \psi(x,L) > 0\}\) are initial intervals. Differentiating~\eqref{eq:tail-green} in \(H\) via Proposition~\ref{prop:local-H} gives, for \(y_* \in \{0, L\}\),
\begin{equation}\label{eq:psi-tail}
 \psi(x, y_*) = c_0'(H)e^{-x} \pm \bigl(c_1'(H) - x\kappa_1'(H)c_1(H)\bigr)e^{-\kappa_1 x} + O(e^{-\beta x}) \qquad (x \to \infty),
\end{equation}
with \(+\) at \(y_* = 0\) and \(-\) at \(y_* = L\). Since \(\psi\) (resp.\ \(\hat{\psi}\)) has no critical zeros on \(\Sigma_0\) (resp.\ \(\Sigma_L\)), \(c_0'(H) < 0\) forces \(\psi(\cdot, 0) < 0\) on \([0,\infty)\), \(c_0'(H) > 0\) forces \(\psi(\cdot, L) > 0\), and \(c_0'(H) = 0\) with \(L'(H) < 0\) (so \(\kappa_1'(H) > 0\)) forces both. At an isolated zero of \(L'\) with \(c_0' = 0\), passing to a limit along \(L'(H_j) < 0\) and excluding critical zeros yields strict constant sign on at least one of \(\Sigma_0, \Sigma_L\).

Finally, for any \(c \in \R\), \(\varphi_c = \psi - c v\) solves \(\La_1\varphi_c = 0\) with \(\partial_\nu\varphi_c = 0\) on \(\Sigma_{\mathrm{ax}}\) and \(\varphi_c = \psi\) on \(\Sigma_0 \cup \Sigma_L\). By Lemma~\ref{lem:psi-bvp}(2), every nodal component of \(\varphi_c\) meets \(\Sigma_0 \cup \Sigma_L\), and by the boundary sign structure just proved, one of the two sign sets of \(\varphi_c\) is connected in \(\Omega_L\). By~\eqref{eq:corners} this sign set meets the axis and remains connected after even reflection. Joining two of its sectors would trap an opposite-sign component away from both horizontal sides. Thus \(\varphi_c\) has no zero of order \(m \ge 2\) in \(\Omega_L \cup \Sigma_{\mathrm{ax}}\), so \(r_{\mathrm{ax}}(y) = \frac{\psi(0,y)}{v(0,y)}\) (which runs from \(-\infty\) to \(+\infty\) on \((0,L)\)) has no critical points on \((0,L)\). Hence \(W_{\mathrm{ax}}(y) = v(0,y)^2 r_{\mathrm{ax}}'(y) > 0\) on \((0,L)\), while \(W_{\mathrm{ax}}(0) = -\psi(0,0)k_0(0) > 0\) and \(W_{\mathrm{ax}}(L) = \psi(0,L)k_L(0) > 0\).
\end{proof}

We now pass to the full strip \(\mathcal{S}_L = \R \times (0, L)\) with horizontal boundaries \(\Gamma_0 = \{(x,0) \in \R^2 : x \in \R\}\) and \(\Gamma_L = \{(x,L) \in \R^2 : x \in \R\}\) to prove strict negativity of the evaluation Jacobian.

\begin{lemma}\label{lem:evaluation-jacobian}
For every \(H \in (0, \frac{4}{3})\) and every \((x,y) \in \R^2\),
\[
 J(H, x, y) := \det\frac{\partial(U_H, \partial_x U_H, \partial_y U_H)}{\partial(H, x, y)}(x,y) < 0.
\]
\end{lemma}
\begin{proof}
On \(\mathcal{S}_L\), \(\varphi = \psi - c v - d h\) solves \(\La_1\varphi = 0\) with \(\partial_\nu\varphi(x,0) = c k_0(x)\) and \(\partial_\nu\varphi(x,L) = (c - L'(H))k_L(x)\). For \(Z_d = \psi - d h\) (\(c = 0\)), we have \(\partial_\nu Z_d = 0\) on \(\Gamma_0\), \(\partial_\nu Z_d = -L'(H)k_L \ge 0\) on \(\Gamma_L\), and \(Z_d(0,0) < 0 < Z_d(0,L)\). By Lemma~\ref{lem:psi-bvp}(1) on \(\mathcal{S}_L\), \(\{(x,y)\in\mathcal{S}_L : Z_d < 0\}\) is connected and every positive nodal component meets \(\Gamma_L\); hence \(\{x \in \R : Z_d(x,0) < 0\}\) is an open interval containing \(0\) and \(Z_d(\cdot, 0)\) has no critical zeros. Symmetrically, applying Lemma~\ref{lem:psi-bvp}(1) to \(Y_d = \psi - L'(H)v - d h\) shows that \(Y_d(\cdot, L)\) has no critical zeros. Setting \(r_0(x) = \frac{\psi(x,0)}{h(x,0)}\), \(r_L(x) = \frac{\psi(x,L)}{h(x,L)}\) (\(x > 0\)), and \(\alpha(H) = \frac{c_0'(H)}{c_0(H)}\), the limits \(r_0(0^+) = -\infty\), \(r_L(0^+) = +\infty\), \(r_0(\infty) = r_L(\infty) = \alpha(H)\) (from~\eqref{eq:corners},~\eqref{eq:asymptotic-decay},~\eqref{eq:psi-tail}) together with the absence of critical zeros yield
\begin{equation}\label{eq:r0-rL}
 \begin{aligned}
 r_0'(x) &> 0, &\quad r_0\bigl((0,\infty)\bigr) &= (-\infty, \alpha(H)), \\
 r_L'(x) &< 0, &\quad r_L\bigl((0,\infty)\bigr) &= (\alpha(H), +\infty).
 \end{aligned}
\end{equation}

Now consider any \(\varphi = \psi - c v - d h\) on \(\mathcal{S}_L\). By Lemma~\ref{lem:psi-bvp}(2), every nodal component of \(\varphi\) meets \(\Gamma_0 \cup \Gamma_L\). On \(y_* \in \{0, L\}\), \(\varphi(\pm x, y_*) = h(x, y_*)(r_{y_*}(x) \mp d)\) for \(x > 0\). By~\eqref{eq:r0-rL}:
\begin{itemize}
\item if \(\alpha(H) \ge |d|\), then \(\varphi > 0\) on \(\Gamma_L\) and \(\{x\in\R : \varphi(x,0) < 0\}\) is a single interval, so the negative set of \(\varphi\) is connected;
\item if \(\alpha(H) \le -|d|\), then \(\varphi < 0\) on \(\Gamma_0\) and \(\{x\in\R : \varphi(x,L) > 0\}\) is a single interval, so the positive set of \(\varphi\) is connected;
\item if \(|d| > |\alpha(H)|\), then \(\varphi(\cdot, 0)\) and \(\varphi(\cdot, L)\) each change sign once on \(\R\), while \(\varphi(x,y) = c_0(H)(\alpha(H) - d\operatorname{sgn} x)e^{-|x|} + o(e^{-|x|})\) as \(|x| \to \infty\) joins like-sign rays at \(\pm\infty\), making both the positive and negative sets of \(\varphi\) connected.
\end{itemize}
Likewise, \(h + c v\) has both sign sets connected, and \(v > 0\) in \(\mathcal{S}_L\). Consequently, no nontrivial linear combination \(\varphi = \lambda_1\psi + \lambda_2 h + \lambda_3 v\) can have a zero of order \(m \ge 2\) in \(\Omega_L\) (joining two sectors of a connected sign set would trap an opposite-sign sector strictly inside \(\mathcal{S}_L\)), so \(J(H,x,y) \ne 0\) in \(\Omega_L\). On \(\partial\Omega_L\), direct determinant evaluation with~\eqref{eq:W} and~\eqref{eq:r0-rL} gives
\[
 \begin{aligned}
 J(H, 0, y) &= U_{xx}(0,y)W_{\mathrm{ax}}(y) < 0, \\
 J(H, x, 0) &= -k_0(x)h(x,0)^2 r_0'(x) < 0, \\
 J(H, x, L) &= k_L(x)h(x,L)^2 r_L'(x) < 0.
 \end{aligned}
\]
Thus \(J < 0\) on \(\overline{\Omega_L}\), and even/odd reflections across \(x = 0\) and \(y = 0, L\) preserve the sign of \(J\), yielding \(J < 0\) on \(\R^2\).
\end{proof}

Global invertibility of \(\Psi\) now follows by a properness and covering argument.

\begin{proposition}\label{prop:evaluation}
The map \(\Psi(U) = (U(0,0), U_x(0,0), U_y(0,0))\) is a real-analytic diffeomorphism from \(\mathcal{M}\) onto \(\mathcal{O} = \{(a,p,q) \in \R^3 : 0 < a < M,\ p^2 + q^2 < F(a)\}\).
\end{proposition}
\begin{proof}
Away from translates of \(w\), \(\mathcal{M}\) carries global real-analytic coordinates \((H, X, e^{i\theta})\) in \((0, \frac{4}{3}) \times \R \times \mathbb{S}^1\) via \((x,y) \mapsto U_H(x + X, y + \frac{\theta}{\omega(H)})\). Near \(w(\cdot + X)\), Lemma~\ref{lem:bifurcation-branch} gives local real-analytic coordinates \((X, b_1, b_2) \in \R \times B_\delta(0)\) via \((x,y) \mapsto G_{(b_1, b_2)}(x + X, \omega(b_1, b_2)y)\), with Jacobian at \((X, 0, 0)\) equal to
\[
 \begin{aligned}
 \det\begin{pmatrix}
 w'(X) & \phi(X) & 0 \\
 w''(X) & \phi'(X) & 0 \\
 0 & 0 & \sqrt{3}\,\phi(X)
 \end{pmatrix}
 &= \sqrt{3}\,\phi(X)\bigl(w'(X)\phi'(X) - w''(X)\phi(X)\bigr) \\
 &= \sqrt{6}\,\sech^5 X > 0.
 \end{aligned}
\]
Pulling back~\eqref{eq:pde} on \(B_\delta(z_0)\) by \(z \mapsto z + \chi(z)\xi\) (\(\chi \in C_c^\infty(B_\delta(z_0))\), \(\chi = 1\) near \(z_0\)) shows joint real analyticity of \(\Psi\). By Theorem~\ref{th:rad} and Lemma~\ref{lem:evaluation-jacobian}, \(\Psi : \mathcal{M} \to \mathcal{O}\) is a local real-analytic diffeomorphism.

To prove properness, let \(K \subset \mathcal{O}\) be compact with \(a_* = \inf_{(a,p,q)\in K} a > 0\), and let \(m_j \in \Psi^{-1}(K)\). Translates \(w(\cdot + X_j)\) have \(|X_j|\) bounded by \(w(X_j) \ge a_*\). Otherwise, passing to a subsequence, write \(m_j = U_{H_j}(\cdot + X_j, \cdot + Y_j)\) with \(|Y_j| \le L(H_j)\) and \(H_j \to H_\infty \in [0, \frac{4}{3}]\). By Lemma~\ref{lem:large-period}, \(a_* \le C_\eta e^{-\eta|X_j|}\) bounds \(|X_j|\); thus \(H_\infty \in (0, \frac{4}{3})\) or \(H_\infty = \frac{4}{3}\) yields a convergent subsequence in \(\mathcal{M}\). If \(H_\infty = 0\), then \(L(H_j) \to \infty\); for any \(R > 0\) with \(Q(R) < a_*\), monotonicity gives \(a_* \le \max\{U_{H_j}(R,0), U_{H_j}(0,R)\} \to Q(R)\) whenever \(\max\{|X_j|, |Y_j|\} \ge R\), so \((X_j, Y_j)\) stays bounded. Passing to a subsequence \((X_j, Y_j) \to (X_\infty, Y_\infty)\), Lemma~\ref{lem:large-period} gives \(\Psi(m_j) \to (Q, \nabla Q)(X_\infty, Y_\infty) \in \partial\mathcal{O}\), contradicting \(K \subset \mathcal{O}\).

Hence \(\Psi : \mathcal{M} \to \mathcal{O}\) is a proper local diffeomorphism from the connected manifold \(\mathcal{M}\) onto \(\mathcal{O}\), thus a covering map. Since \((a, p, q) \mapsto (a, \frac{(p,q)}{\sqrt{F(a)}})\) maps \(\mathcal{O}\) homeomorphically onto \((0, M) \times B_1(0)\), \(\mathcal{O}\) is simply connected, so \(\Psi\) is a global real-analytic diffeomorphism.
\end{proof}

\section{Proof of the main theorems}\label{sec:comparison}

In this section we construct an integral comparison function from the global diffeomorphism \(\Psi : \mathcal{M} \to \mathcal{O}\) of Proposition~\ref{prop:evaluation} and prove Theorems~\ref{th:main} and~\ref{th:branch}.

For any positive solution \(u \in C^2(\R^2)\) of~\eqref{eq:pde}--\eqref{eq:decay}, define
\begin{equation}\label{eq:R-definition}
 R_u(x,y) = \int_x^{\infty} u_x(t,y)u_y(t,y)\,dt \qquad ((x,y) \in \R^2).
\end{equation}
By Lemma~\ref{lem:decay}, the integral converges absolutely and differentiates under the integral sign. Using the second divergence identity \(\partial_y(u_x u_y) = \partial_x(V(u) + \frac{1}{2}(u_y^2 - u_x^2))\) in~\eqref{eq:localflux}, we obtain
\begin{equation}\label{eq:R-derivatives}
 \partial_x R_u(x,y) = -u_x u_y, \qquad
 \partial_y R_u(x,y) = -V(u) + \frac{u_x^2 - u_y^2}{2}.
\end{equation}
Differentiating the first identity in \(x\) and the second in \(y\) gives \(\partial_{xx} R_u = -u_{xx}u_y - u_x u_{xy}\) and \(\partial_{yy} R_u = -V'(u)u_y + u_x u_{xy} - u_y u_{yy}\). Summing cancels \(u_x u_{xy}\) and, using \(\Delta u = u - u^3 = V'(u)\), yields
\begin{equation}\label{eq:R-laplacian}
 \Delta R_u(x,y) = -(u_{xx} + u_{yy})u_y - V'(u)u_y = -2V'\bigl(u(x,y)\bigr)u_y(x,y).
\end{equation}
Thus \(\nabla R_u\) and \(\Delta R_u\) are explicit algebraic functions of \((u, u_x, u_y)\) alone (compare~\cite[Proposition~6]{GMX},~\cite[Proof of Theorem~1.2]{Mal}).

For each \((a, p, q) \in \mathcal{O}\), let \(U = \Psi^{-1}(a, p, q) \in \mathcal{M}\) be the unique comparison solution satisfying \(U(0,0) = a\), \(U_x(0,0) = p\), \(U_y(0,0) = q\), and define
\begin{equation}\label{eq:comparison-definitions}
 \begin{aligned}
 R_c(a, p, q) &= R_U(0,0) = \int_0^{\infty} U_x(t,0)U_y(t,0)\,dt, \\
 M_c(a, p, q) &= \begin{pmatrix} m_{11} & m_{12} \\ m_{12} & m_{22} \end{pmatrix} = D^2 U(0,0),
 \end{aligned}
\end{equation}
where \(m_{11} + m_{22} = \Delta U(0,0) = V'(a)\). Splitting \(\int_X^\infty U_x U_y\,dt = \int_X^{X_0} U_x U_y\,dt + \int_{X_0}^\infty U_x U_y\,dt\) in the exponentially weighted charts of Lemma~\ref{lem:bifurcation-branch} and Proposition~\ref{prop:local-H} shows that \(R_c\) and \(M_c\) are real analytic on \(\mathcal{O}\). By translation invariance of \(\mathcal{M}\), every \(U \in \mathcal{M}\) satisfies
\begin{equation}\label{eq:comparison-on-family}
 \begin{aligned}
 R_U(x,y) &= R_c\bigl(U(x,y), U_x(x,y), U_y(x,y)\bigr), \\
 D^2 U(x,y) &= M_c\bigl(U(x,y), U_x(x,y), U_y(x,y)\bigr).
 \end{aligned}
\end{equation}

To control \(D^2 u - M_c(u, u_x, u_y)\) by the gradient of \(R_u - R_c(u, u_x, u_y)\), we first prove that \(\partial_p R_c\) and \(\partial_q R_c\) never vanish simultaneously on \(\mathcal{O}\).

\begin{lemma}\label{lem:B}
At every \((a, p, q) \in \mathcal{O}\),
\[
 \bigl(\partial_p R_c(a,p,q)\bigr)^2 + \bigl(\partial_q R_c(a,p,q)\bigr)^2 > 0.
\]
\end{lemma}
\begin{proof}
Fix \(H \in (0, \frac{4}{3})\), write \(U = U_H\), \(L = L(H)\), \(\psi = \partial_H U_H\), and for \((X, Y) \in \overline{\Omega_L}\) put \(p = U_x(X,Y)\), \(q = U_y(X,Y)\), \(\mathcal{R}(H, X, Y) = R_{U_H}(X,Y)\), and
\[
 E(X, Y) = V(U) - \frac{p^2 + q^2}{2}, \qquad
 Z(X, Y) = -\partial_H\mathcal{R}(H, X, Y) - q\psi(X, Y).
\]
By~\eqref{eq:R-derivatives}, \(\mathcal{R}_X = -p q\) and \(\mathcal{R}_Y = -V(U) + \frac{1}{2}(p^2 - q^2) = -E - q^2\). Differentiating \(\mathcal{R}(H, X, Y) = R_c(U(X,Y), p(X,Y), q(X,Y))\) in \(X, Y, H\) gives the linear system
\begin{equation}\label{eq:comparison-chain-rule}
 \begin{aligned}
 -p q &= p\,\partial_a R_c + p_X\,\partial_p R_c + q_X\,\partial_q R_c, \\
 -E - q^2 &= q\,\partial_a R_c + p_Y\,\partial_p R_c + q_Y\,\partial_q R_c, \\
 -Z - q\psi &= \psi\,\partial_a R_c + \psi_X\,\partial_p R_c + \psi_Y\,\partial_q R_c,
 \end{aligned}
\end{equation}
with derivatives of \(R_c\) evaluated at \((U, p, q)\). Whenever \(X > 0\) (so \(p < 0\)), if \(\partial_p R_c = \partial_q R_c = 0\) then the first equation forces \(\partial_a R_c = -q\), and the second and third force \(E = Z = 0\).

On \(\Omega_L\), both \(p < 0\) and \(q < 0\), so define \(r = -\frac{\psi}{p}\) and \(s = -\frac{q}{p} < 0\). Adding \(r\) times the second column to the first and \(s\) times the second column to the third in the determinant defining \(J(H, X, Y)\) (using \(\psi_X + r p_X = -p r_X\), \(q_X + s p_X = -p s_X\), etc.) gives
\[
 J(H, X, Y) = \det\begin{pmatrix}
 0 & p & 0 \\
 -p r_X & p_X & -p s_X \\
 -p r_Y & p_Y & -p s_Y
 \end{pmatrix}
 = -p^3(r_X s_Y - r_Y s_X) =: -p^3 j_0.
\]
Since \(p < 0\) and \(J < 0\) (Lemma~\ref{lem:evaluation-jacobian}), \(j_0 = -\frac{J}{p^3} < 0\) in \(\Omega_L\). Moreover, \((X, Y) \mapsto (r, s)\) is proper from \(\Omega_L\) into the lower half-plane \(\mathbb{H}_- = \{(r, s) \in \R^2 : s < 0\}\): as \(X_n \to \infty\) (by Lemma~\ref{lem:asymptotic-decay}) or as \(Y_n \to 0, L\) with \(X_n\) bounded away from \(0, \infty\), we have \(s = -\frac{q}{p} \to 0\); as \(X_n \to 0^+\), \(p \to 0^-\) while \(|\psi| + |q|\) is bounded below on \(\{(0,Y) : 0 \le Y \le L\}\) by~\eqref{eq:corners} and \(q < 0\) on \((0,L)\), so \(|(r,s)| \to \infty\). Because \(\Omega_L\) is connected and \(\mathbb{H}_-\) is simply connected, \((X,Y) \mapsto (r,s)\) is a global diffeomorphism from \(\Omega_L\) onto \(\mathbb{H}_-\).

Using \(p_Y = q_X\) and \(p_X + q_Y = V'(U)\), direct differentiation of \(E\) and \(Z\) (with \(\mathcal{R}_{HX} = -p\psi_Y - q\psi_X\) and \(\mathcal{R}_{HY} = -(p_X + q_Y)\psi + p\psi_X - q\psi_Y\)) yields
\begin{equation}\label{eq:EZ-derivatives}
 E_X = -p^2 s_Y, \qquad E_Y = p^2 s_X, \qquad Z_X = -p^2 r_Y, \qquad Z_Y = p^2 r_X.
\end{equation}
Viewing \(G = (E, -Z)\) as a function of \((r, s) \in \mathbb{H}_-\), the chain rule gives
\begin{equation}\label{eq:G-positive}
 \begin{aligned}
 \frac{\partial(E, -Z)}{\partial(r, s)}
 &= \frac{\partial(E, -Z)}{\partial(X, Y)}\left(\frac{\partial(r, s)}{\partial(X, Y)}\right)^{-1}
 = \frac{p^2}{j_0}\begin{pmatrix} -s_Y & s_X \\ r_Y & -r_X \end{pmatrix}\begin{pmatrix} s_Y & -r_Y \\ -s_X & r_X \end{pmatrix} \\
 &= -\frac{p^2}{j_0}\begin{pmatrix}
 s_X^2 + s_Y^2 & -(r_X s_X + r_Y s_Y) \\
 -(r_X s_X + r_Y s_Y) & r_X^2 + r_Y^2
 \end{pmatrix}.
 \end{aligned}
\end{equation}
For any nonzero \(e = (e_1, e_2) \in \R^2\),
\[
 e^T\frac{\partial(E, -Z)}{\partial(r, s)}e = -\frac{p^2}{j_0}\Bigl((e_1 s_X - e_2 r_X)^2 + (e_1 s_Y - e_2 r_Y)^2\Bigr) > 0,
\]
since \(-\frac{p^2}{j_0} > 0\) and \(j_0 \ne 0\); thus \(\frac{\partial(E, -Z)}{\partial(r, s)}\) is symmetric and strictly positive definite on \(\mathbb{H}_-\).

Put \(\xi_* = (\alpha(H), 0) \in \partial\mathbb{H}_-\), where \(\alpha(H) = \frac{c_0'(H)}{c_0(H)}\) is from~\eqref{eq:r0-rL}. If a sequence \((r(X_n, Y_n), s(X_n, Y_n))\) in \(\mathbb{H}_-\) converges to \(\xi_*\), then \(X_n\) cannot approach \(0\) (since \(|(r,s)| \to \infty\)) or any finite limit \(X_\infty > 0\) (since \(s \to 0\) forces \(Y_n\) to accumulate on \(0\) or \(L\), where \(r_0(X_\infty) < \alpha(H) < r_L(X_\infty)\) by~\eqref{eq:r0-rL}). Hence \(X_n \to \infty\), so \(E \to 0\), \(q\psi \to 0\), and \(\partial_H\mathcal{R} = \int_X^\infty (\psi_x U_y + U_x\psi_y)(t,Y)\,dt \to 0\) by Lemma~\ref{lem:decay} and Proposition~\ref{prop:local-H}, giving \(G(r,s) \to (0,0)\) as \((r,s) \to \xi_*\). Along every ray \(t \mapsto \xi_* + t e\) (\(t > 0\), \(|e| = 1\), \(e_2 < 0\)), we have \(\frac{d}{dt}(G(\xi_* + t e)\cdot e) > 0\) with limit \(0\) at \(t = 0^+\), whence \(G(\xi_* + t e)\cdot e > 0\) for all \(t > 0\). Writing \((r,s) = \xi_* + t e\) yields
\begin{equation}\label{eq:convex}
 \bigl(r(X,Y) - \alpha(H)\bigr)E(X,Y) - s(X,Y)Z(X,Y) > 0 \qquad \text{in } \Omega_L.
\end{equation}
On \(Y = 0\), \(q = 0\) and \(E_X = U_x U_{yy} = -U_x k_0 > 0\) give \(E(X,0) < 0\) for all \(X \ge 0\); on \(Y = L\), \(E_X = U_x k_L < 0\) gives \(E(X,L) > 0\) for all \(X \ge 0\). Thus \((E, Z) \ne (0,0)\) everywhere on \((0,\infty) \times [0, L]\), so~\eqref{eq:comparison-chain-rule} gives \((\partial_p R_c, \partial_q R_c) \ne (0,0)\) there.

On the axis \(X = 0\) (\(0 \le Y \le L\)), evenness gives \(p = p_Y = q_X = \psi_X = 0\). Eliminating \(\partial_a R_c\) from the second and third equations of~\eqref{eq:comparison-chain-rule} yields
\begin{equation}\label{eq:Rc-axis}
 W_{\mathrm{ax}}(Y)\,\partial_q R_c\bigl(U(0,Y), 0, q(0,Y)\bigr) = q(0,Y)Z(0,Y) - \psi(0,Y)E(0,Y).
\end{equation}
For \(0 < Y < L\), write \((r(X,Y), s(X,Y)) = \xi_* + t_X e_X\) with \(t_X > 0\) and \(|e_X| = 1\). As \(X \to 0^+\), \(p \to 0^-\) implies \(t_X \to \infty\) and
\[
 \begin{aligned}
 e_X &= \frac{\bigl(\psi(X,Y) + \alpha(H)p(X,Y),\ q(X,Y)\bigr)}{\sqrt{\bigl(\psi(X,Y) + \alpha(H)p(X,Y)\bigr)^2 + q(X,Y)^2}} \\
 &\to e_0 := \frac{\bigl(\psi(0,Y), q(0,Y)\bigr)}{\sqrt{\psi(0,Y)^2 + q(0,Y)^2}}
 \end{aligned}
\]
with negative second component. For \(t_X \ge 1\), monotonicity along rays gives \(G(\xi_* + t_X e_X)\cdot e_X \ge G(\xi_* + e_X)\cdot e_X\); letting \(X \to 0^+\) yields \((E(0,Y), -Z(0,Y))\cdot e_0 \ge G(\xi_* + e_0)\cdot e_0 > 0\), so \(\psi E - q Z > 0\). At \(Y = 0, L\), \(q = 0\) and \(\psi E > 0\) (since \(\psi(0,0), E(0,0) < 0\) and \(\psi(0,L), E(0,L) > 0\)). Since \(W_{\mathrm{ax}}(Y) > 0\) by~\eqref{eq:W},~\eqref{eq:Rc-axis} gives \(\partial_q R_c(U(0,Y), 0, q(0,Y)) < 0\) for all \(Y \in [0, L]\).

Reflecting \(U\) in \(y\) reverses \(R_U(0,0)\), while reflecting in \(x\) preserves \(R_U(0,0)\) by Lemma~\ref{lem:flux} (\(\int_{-\infty}^\infty U_x U_y\,dt = 0\)). Hence \(R_c(a, p, -q) = -R_c(a, p, q)\) and \(R_c(a, -p, q) = R_c(a, p, q)\), extending \((\partial_p R_c)^2 + (\partial_q R_c)^2 > 0\) to all translates of \(U_H\). Finally, for a translate \(w(\cdot + X)\), consider the curve \(U^{(b_2)}(x,y) = G_{(0,b_2)}(x + X, \omega(0, b_2)y) = w(x + X) + b_2\phi(x + X)\sin(\omega(0, b_2)y) + O(b_2^2)\) of Lemma~\ref{lem:bifurcation-branch}. At \(b_2 = 0\), \(\partial_{b_2} U^{(b_2)}(0,0) = \partial_{b_2} U^{(b_2)}_x(0,0) = 0\) and \(\partial_{b_2} U^{(b_2)}_y(0,0) = \sqrt{3}\,\phi(X)\). Differentiating \(R_{U^{(b_2)}}(0,0) = R_c(U^{(b_2)}(0,0), \nabla U^{(b_2)}(0,0))\) at \(b_2 = 0\) and using \(\phi = \frac{1}{2}w^2\) gives
\[
 \sqrt{3}\,\phi(X)\,\partial_q R_c\bigl(w(X), w'(X), 0\bigr)
 = \frac{\sqrt{3}}{2}\int_X^{\infty} w^2 w'\,ds
 = -\frac{\sqrt{3}}{3}w(X)\phi(X),
\]
so \(\partial_q R_c(w(X), w'(X), 0) = -\frac{1}{3}w(X) < 0\), exhausting \(\mathcal{O}\) by Proposition~\ref{prop:evaluation}.
\end{proof}

Next we show that \(R_c\) extends continuously to \(\overline{\mathcal{O}}\), matching \(R_{Q_c}(0,0)\) on \(\partial\mathcal{O}\).

\begin{lemma}\label{lem:comparison-extension}
The function \(R_c\) extends continuously from \(\mathcal{O}\) to \(\overline{\mathcal{O}}\), with \(R_c(0,0,0) = 0\). At any boundary point \((a, p, q) \in \partial\mathcal{O}\) with \(0 < a \le M\) and \(p^2 + q^2 = F(a)\), put \(r = Q^{-1}(a) \ge 0\) and \(c = \frac{r}{\sqrt{F(a)}}(p, q)\) if \(0 < a < M\) (and \(c = (0,0)\) if \(a = M\)). Then \(Q_c(x,y) = Q(|(x,y) - c|)\) satisfies \(Q_c(0,0) = a\), \(\nabla Q_c(0,0) = (p, q)\), and
\[
 R_c(a, p, q) = R_{Q_c}(0,0) = -c_y\int_r^{\infty} \frac{Q'(\tau)^2}{\tau}\,d\tau,
\]
where \(c = (c_x, c_y)\).
\end{lemma}
\begin{proof}
By Theorem~\ref{th:rad}, Harnack's inequality, and gradient estimates on unit balls \(B_1(x,y)\), there is a universal constant \(C_1 > 0\) such that \(0 < U \le M\) and \(|\nabla U| \le C_1 U\) in \(\R^2\) for all \(U \in \mathcal{M} \cup \{Q_c : c \in \R^2\}\). Every such \(U\) is symmetric about some vertical line \(x = x_*\) and decreasing in \(|x - x_*|\). Choosing \(\varepsilon = +1\) if \(x_* \le 0\) and \(\varepsilon = -1\) if \(x_* > 0\), the function \(b(t) := U(\varepsilon t, 0)\) decreases to \(0\) on \([0,\infty)\). By Lemma~\ref{lem:flux}, \(R_U(0,0) = \varepsilon\int_0^\infty U_x(\varepsilon t, 0)U_y(\varepsilon t, 0)\,dt\), and since \(b'(t) = \varepsilon U_x(\varepsilon t, 0) \le 0\) and \(|U_y(\varepsilon t, 0)| \le C_1 b(t)\), we get for all \(A \ge 0\),
\begin{equation}\label{eq:outward-tail}
 \int_A^{\infty} \bigl|U_x(\varepsilon t, 0)U_y(\varepsilon t, 0)\bigr|\,dt
 \le C_1\int_A^{\infty} b(t)\bigl(-b'(t)\bigr)\,dt = \frac{C_1}{2}U(\varepsilon A, 0)^2.
\end{equation}
Taking \(A = 0\) gives \(|R_c(a,p,q)| \le \frac{C_1}{2}a^2 \to 0\) as \((a,p,q) \to (0,0,0)\).

Let \((a_j, p_j, q_j) \in \mathcal{O}\) converge to \((a, p, q) \in \partial\mathcal{O}\) with \(a > 0\), and put \(U_j = \Psi^{-1}(a_j, p_j, q_j)\). Any subsequence of \(\{U_j\}\) subconverges in \(C^2_{\mathrm{loc}}(\R^2)\) to a positive solution \(U_\infty\) of~\eqref{eq:pde} with \(U_\infty(0,0) = a\) and \(\nabla U_\infty(0,0) = (p, q)\). Since \(p^2 + q^2 = F(a)\), Theorem~\ref{th:rad} forces \(U_\infty = Q_c\) for the unique \(c\) above, so \(U_j \to Q_c\) in \(C^2_{\mathrm{loc}}(\R^2)\). Passing to a subsequence with constant sign \(\varepsilon \in \{-1, 1\}\),~\eqref{eq:outward-tail} gives
\[
 \limsup_{j\to\infty}\left|R_{U_j}(0,0) - \varepsilon\int_0^A (Q_c)_x(\varepsilon t, 0)(Q_c)_y(\varepsilon t, 0)\,dt\right| \le \frac{C_1}{2}Q_c(\varepsilon A, 0)^2
\]
for every \(A > 0\); letting \(A \to \infty\) yields \(R_{U_j}(0,0) \to R_{Q_c}(0,0)\). Finally, if \(c_y = 0\) then both sides of the boundary formula vanish; if \(c_y \ne 0\), then \(\rho(t) = |(t,0) - c| \ge |c_y| > 0\) satisfies \((Q_c)_x(t,0)(Q_c)_y(t,0) = -c_y\frac{Q'(\rho(t))^2}{\rho(t)}\rho'(t)\). Putting \(F_1(\rho) = -\int_\rho^\infty \frac{Q'(\tau)^2}{\tau}\,d\tau\), we have \(\frac{d}{dt}(-c_y F_1(\rho(t))) = (Q_c)_x(t,0)(Q_c)_y(t,0)\), and the fundamental theorem of calculus gives \(R_{Q_c}(0,0) = c_y F_1(r) = -c_y\int_r^\infty \frac{Q'(\tau)^2}{\tau}\,d\tau\), which is continuous on \(\partial\mathcal{O}\) (including at \(r = 0\) and \(a = 0\)).
\end{proof}

We can now prove Theorems~\ref{th:main} and~\ref{th:branch}.

\begin{proof}[Proof of Theorem~\ref{th:main}]
Let \(u \in C^2(\R^2)\) be a positive solution of~\eqref{eq:pde}--\eqref{eq:decay}. By Theorem~\ref{th:rad}, either \(u\) is a translate of \(Q\) (giving \(H[u] = 0\)), or else \((u, u_x, u_y)\) takes values in \(\mathcal{O}\) everywhere on \(\R^2\). Assume the latter and set
\[
 S(x,y) = R_u(x,y) - R_c\bigl(u(x,y), u_x(x,y), u_y(x,y)\bigr) \qquad ((x,y) \in \R^2).
\]

Fix \((x_0, y_0) \in \R^2\) and put \((a_0, p_0, q_0) = (u, u_x, u_y)(x_0, y_0) \in \mathcal{O}\). Translating \(\Psi^{-1}(a_0, p_0, q_0)\) yields a unique \(U \in \mathcal{M}\) with \((U, U_x, U_y)(x_0, y_0) = (a_0, p_0, q_0)\). Set \(t_{11} = (u_{xx} - U_{xx})(x_0, y_0)\), \(t_{12} = (u_{xy} - U_{xy})(x_0, y_0)\), and \(t_{22} = (u_{yy} - U_{yy})(x_0, y_0)\). Since \(\Delta u = V'(a_0) = \Delta U\) at \((x_0, y_0)\), we have \(t_{22} = -t_{11}\). By~\eqref{eq:R-derivatives} and~\eqref{eq:comparison-on-family}, \(\nabla R_u = \nabla(R_c(U, U_x, U_y))\) at \((x_0, y_0)\); subtracting the chain rule for \(R_c(u, u_x, u_y)\) and \(R_c(U, U_x, U_y)\) at \((x_0, y_0)\) yields
\[
 S_x(x_0, y_0) = -\partial_p R_c\,t_{11} - \partial_q R_c\,t_{12}, \quad
 S_y(x_0, y_0) = -\partial_p R_c\,t_{12} + \partial_q R_c\,t_{11},
\]
where \(\partial_p R_c, \partial_q R_c\) are evaluated at \((a_0, p_0, q_0)\). Squaring and adding cancels \(2t_{11}t_{12}\partial_p R_c\,\partial_q R_c\):
\begin{equation}\label{eq:grad}
 |\nabla S(x_0, y_0)|^2 = \bigl(t_{11}^2 + t_{12}^2\bigr)\Bigl(\bigl(\partial_p R_c(a_0, p_0, q_0)\bigr)^2 + \bigl(\partial_q R_c(a_0, p_0, q_0)\bigr)^2\Bigr).
\end{equation}

Next write \(\Phi = (\Phi_1, \Phi_2, \Phi_3) = (u, u_x, u_y)\), \(\widetilde{\Phi} = (U, U_x, U_y)\), and \(\partial_1 = \partial_a\), \(\partial_2 = \partial_p\), \(\partial_3 = \partial_q\). By the chain rule,
\[
 \Delta\bigl(R_c(\Phi)\bigr) = \sum_{\alpha=1}^3 \partial_\alpha R_c(\Phi)\,\Delta\Phi_\alpha + \sum_{\alpha,\beta=1}^3 \partial_{\alpha\beta} R_c(\Phi)\,\nabla\Phi_\alpha\cdot\nabla\Phi_\beta.
\]
At \((x_0, y_0)\), \(\Delta\Phi = (V'(u), V''(u)u_x, V''(u)u_y) = \Delta\widetilde{\Phi}\) and~\eqref{eq:R-laplacian} gives \(\Delta R_u = -2V'(a_0)q_0 = \Delta R_U = \Delta(R_c(\widetilde{\Phi}))\). Subtracting cancels all first-derivative terms and yields
\[
 \Delta S(x_0, y_0) = -\sum_{\alpha,\beta=1}^3 \partial_{\alpha\beta} R_c(a_0, p_0, q_0)\,\Bigl(\nabla(\Phi_\alpha + \widetilde{\Phi}_\alpha)\cdot\nabla(\Phi_\beta - \widetilde{\Phi}_\beta)\Bigr)\Big|_{(x_0, y_0)}.
\]
At \((x_0, y_0)\), \(\nabla(\Phi_1 - \widetilde{\Phi}_1) = (0,0)\), \(\nabla(\Phi_2 - \widetilde{\Phi}_2) = (t_{11}, t_{12})\), and \(\nabla(\Phi_3 - \widetilde{\Phi}_3) = (t_{12}, -t_{11})\), while \(|\nabla\Phi_\alpha|\) is globally bounded (Lemma~\ref{lem:decay}) and \(|\nabla\widetilde{\Phi}_\alpha|\) is controlled by \(M_c(a_0, p_0, q_0)\). On any compact subset \(K \subset \mathcal{O}\), \((\partial_p R_c)^2 + (\partial_q R_c)^2\) is bounded below by a positive constant (Lemma~\ref{lem:B}), while \(\partial_{\alpha\beta} R_c\) and \(M_c\) are bounded; combining with~\eqref{eq:grad} yields a constant \(C_K > 0\) such that
\begin{equation}\label{eq:S-inequality}
 |\Delta S(x_0, y_0)| \le C_K|\nabla S(x_0, y_0)| \qquad \text{whenever } \bigl(u(x_0, y_0), \nabla u(x_0, y_0)\bigr) \in K.
\end{equation}

Moreover, \(S\) decays uniformly as \(|x| \to \infty\):
\begin{equation}\label{eq:S-decay}
 \lim_{|x|\to\infty}\ \sup_{y\in\R} |S(x,y)| = 0.
\end{equation}
Indeed, Lemma~\ref{lem:decay} and Lemma~\ref{lem:flux} (giving \(R_u(x,y) = -\int_{-\infty}^x u_x u_y\,dt\) for \(x < 0\)) imply \(|R_u(x,y)| \le \frac{C_\eta^2}{2\eta}e^{-2\eta|x|}\), while Lemma~\ref{lem:comparison-extension} gives \(R_c(u, u_x, u_y) \to 0\) uniformly in \(y\) as \(|x| \to \infty\).

We claim that \(S \equiv 0\) in \(\R^2\). For either \(\varepsilon \in \{-1, 1\}\), suppose \(m := \sup_{\R^2} \varepsilon S > 0\) (finite since \(R_u\) is bounded and \(R_c \in C(\overline{\mathcal{O}})\)). Choose \((x_j, y_j)\) with \(\varepsilon S(x_j, y_j) \to m\). By~\eqref{eq:S-decay}, \(\{x_j\}\) is bounded, so along a subsequence \(x_j \to x_* \in \R\) and \(u_j(x,y) := u(x, y + y_j) \to \tilde{u}\) in \(C^2_{\mathrm{loc}}(\R^2)\), where \(\tilde{u} \ge 0\) solves~\eqref{eq:pde} with \(\tilde{u} + |\nabla\tilde{u}| + |D^2\tilde{u}| \le C_\eta e^{-\eta|x|}\). Hence \(R_{u_j} \to R_{\tilde{u}}\) locally uniformly, and by continuity of \(R_c\) on \(\overline{\mathcal{O}}\), the limit difference \(\widetilde{S} := R_{\tilde{u}} - R_c(\tilde{u}, \tilde{u}_x, \tilde{u}_y)\) satisfies \(\varepsilon\widetilde{S} \le m = \varepsilon\widetilde{S}(x_*, 0)\) on \(\R^2\). Since \(\tilde{u} \equiv 0\) and \(\tilde{u} = Q_c\) give \(\widetilde{S} \equiv 0\) (Lemma~\ref{lem:comparison-extension}), the strong maximum principle and Theorem~\ref{th:rad} force \(\tilde{u} > 0\) and \((\tilde{u}, \tilde{u}_x, \tilde{u}_y) \in \mathcal{O}\) everywhere in \(\R^2\). Applying~\eqref{eq:S-inequality} on each ball \(B_R(0)\) gives \(|\Delta\widetilde{S}| \le C_R|\nabla\widetilde{S}|\). Defining the locally bounded vector field \(b = -\frac{\Delta\widetilde{S}}{|\nabla\widetilde{S}|^2}\nabla\widetilde{S}\) where \(\nabla\widetilde{S} \ne (0,0)\) and \(b = (0,0)\) where \(\nabla\widetilde{S} = (0,0)\), we have
\[
 \Delta(\varepsilon\widetilde{S}) + b\cdot\nabla(\varepsilon\widetilde{S}) = 0 \qquad \text{in } \R^2.
\]
Since \(\varepsilon\widetilde{S}\) attains its global maximum \(m > 0\) at \((x_*, 0)\), the strong maximum principle forces \(\varepsilon\widetilde{S} \equiv m > 0\), contradicting~\eqref{eq:S-decay} for \(\tilde{u}\). Thus \(S \equiv 0\) in \(\R^2\).

Consequently \(\nabla S \equiv (0,0)\), so~\eqref{eq:grad} and Lemma~\ref{lem:B} force \(t_{11} = t_{12} = t_{22} = 0\), whence \(D^2 u = M_c(u, u_x, u_y)\) in \(\R^2\). Put \(U = \Psi^{-1}(u(0,0), \nabla u(0,0)) \in \mathcal{M}\). For any unit vector \(e = (e_1, e_2)\), the triples \((a_1, p_1, q_1)(t) = (u, u_x, u_y)(t e)\) and \((a_2, p_2, q_2)(t) = (U, U_x, U_y)(t e)\) stay in \(\mathcal{O}\) and solve the locally Lipschitz ODE system
\[
 \begin{cases}
 a_i'(t) = e_1 p_i(t) + e_2 q_i(t), \\
 p_i'(t) = e_1 m_{11}\bigl(a_i(t), p_i(t), q_i(t)\bigr) + e_2 m_{12}\bigl(a_i(t), p_i(t), q_i(t)\bigr), \\
 q_i'(t) = e_1 m_{12}\bigl(a_i(t), p_i(t), q_i(t)\bigr) + e_2 m_{22}\bigl(a_i(t), p_i(t), q_i(t)\bigr),
 \end{cases}
\]
with identical initial data at \(t = 0\). By ODE uniqueness, \(u(t e_1, t e_2) = U(t e_1, t e_2)\) for all \(t \in \R\) and all \(e\), so \(u \equiv U \in \mathcal{M}\). Translation invariance of \(H\) and the strict monotonicity of \(Q, w, U_H\) give the Hamiltonian classification and the stated uniqueness of peak locations.
\end{proof}

\begin{proof}[Proof of Theorem~\ref{th:branch}]
Any symmetric periodic solution \(U\) of~\eqref{eq:pde}--\eqref{eq:decay} is, by Theorem~\ref{th:main}, a translate of \(U_{H[U]}\) with \(H[U] \in (0, \frac{4}{3})\). Since both attain their maxima at \((0,0)\), \(U = U_{H[U]}\). The properties of \(P(H)\) follow from Proposition~\ref{prop:global-H}.
\end{proof}

Theorem~\ref{th:main} directly yields a rigidity criterion for vertical shifts of a solution.

\begin{corollary}\label{prop:translate}
Let \(u \in C^2(\R^2)\) be a positive solution of~\eqref{eq:pde}--\eqref{eq:decay}. If there exist \(\ell > 0\) and \(y_0 \in \R\) such that \(u(x, y + \ell) - u(x, y)\) does not change sign on \(\{(x,y) \in \R^2 : y > y_0\}\), then either \(u\) is a translate of \(Q\), or \(\ell\) is a period of \(u\) in \(y\).
\end{corollary}
\begin{proof}
If \(u\) is not a translate of \(Q\), Theorem~\ref{th:main} gives a period \(P > 0\) in \(y\). Then \(\int_{y_0}^{y_0 + P} (u(x, y + \ell) - u(x, y))\,dy = 0\) for all \(x \in \R\), so constant sign forces \(u(x, y + \ell) = u(x, y)\) for all \(y > y_0\) and hence on \(\R^2\).
\end{proof}

\begin{remark}\label{rem:comparison-periodic}
More generally, if \(u \in C^2(\R^2)\) is a positive solution of~\eqref{eq:pde}--\eqref{eq:decay}, \(v \in C^2(\R^2)\) is a positive \(y\)-periodic solution of~\eqref{eq:pde}, \(u \not\equiv v\), and \(u - v\) has constant weak sign on \(\Omega_+ = \{(x,y)\in\R^2 : y > y_0\}\), then \(d := |u - v| > 0\) in \(\Omega_+\) solves \((-\Delta + 1 - u^2 - uv - v^2)d = 0\). Applying~\eqref{eq:picone-stability} with \(\varphi = d\) and \(\zeta = \chi v\) (\(\chi \in C_c^\infty(\Omega_+)\)) gives \(\int_{\Omega_+} u(u + v)v^2\chi^2\,dx\,dy \le \int_{\Omega_+} v^2|\nabla\chi|^2\,dx\,dy\). Choosing \(\chi = \chi_N \in C_c^\infty((-2N, 2N) \times (y_0 + \frac{N}{2}, y_0 + 3N))\) equal to \(1\) on \([-N, N] \times [y_0 + N, y_0 + 2N]\) with \(|\nabla\chi_N| \le \frac{C}{N}\) keeps the right-hand side bounded independently of \(N\) (by Lemma~\ref{lem:decay}), whereas if \(u\) were a translate of \(w\) or \(U_H\) the left-hand side would grow at least linearly in \(N\). By Theorem~\ref{th:main}, \(u\) must be a translate of \(Q\).
\end{remark}

\appendix
\section{Pointwise bounds for higher derivatives}\label{sec:moments}

We prove Lemma~\ref{lem:derivative-ratios} along \(\{U_\omega : 0 < \omega < \sqrt{3}\}\) (note that Propositions~\ref{prop:coercivity-1d} and~\ref{prop:coercivity-radial} did not use Lemma~\ref{lem:derivative-ratios}). Along \(y = 0\), retain \(f(x) = U(x,0)\), \(g = \Gamma f\), \(k(x) = -U_{yy}(x,0) > 0\), \(R = \frac{f\Gamma g}{g^2}\), and \(r = \frac{g\Gamma^2 g}{(\Gamma g)^2}\). By Proposition~\ref{prop:order} and Lemma~\ref{lem:positive-derivatives}, \(R > 1\) and \(r \ge 1\) on \([0,\infty)\). By Lemma~\ref{lem:asymptotic-decay}, \(f(x) = c_0 e^{-x} + O(e^{-\kappa_1 x})\) together with its derivatives, giving \(\lim_{x\to\infty} R(x) = \lim_{x\to\infty} r(x) = 1\) locally uniformly on \(\omega \in (0, \sqrt{3}]\) (with \(U_{\sqrt{3}} = w\)). By Proposition~\ref{prop:AB-continuum}, \(\omega \mapsto \sup_{x\ge 0} R_\omega(x)\) and \(\omega \mapsto \sup_{x\ge 0} r_\omega(x)\) are continuous on \((0, \sqrt{3}]\).

Set \(\mu = \frac{g}{f}\), \(p = x\mu = -\frac{f'}{f}\), \(\gamma = \frac{k}{g} \in (0,1)\), \(\widetilde{S} = \frac{\Gamma k}{\mu k}\), and \(v_k = \frac{\Gamma^2 k}{k} - (\frac{\Gamma k}{k})^2 \ge 0\) (Lemma~\ref{lem:positive-derivatives}). By Proposition~\ref{prop:order}, \((\frac{k}{g})' < 0\) gives \(\widetilde{S} \ge R\) (strictly for \(x > 0\)), and \(\Gamma(g - k) > 0\) gives \(\gamma\widetilde{S} < R\). Rewriting \(-f'' + f - f^3 = -k\) as \(x^2\Gamma g - g - k = f - f^3\) and dividing by \(f\) yields
\begin{equation}\label{eq:Rp2}
 R p^2 = (1 + \gamma)\mu + 1 - f^2.
\end{equation}
Differentiating \(2\sigma\mu^2 R = (1 + \gamma)\mu + 1 - f^2\) in \(\sigma = \frac{x^2}{2}\) (using \(f_\sigma = -\mu f\), \(\mu_\sigma = (1 - R)\mu^2\), \(\gamma_\sigma = \gamma\mu(R - \widetilde{S})\)) and dividing by \(p = x\mu\) gives
\[
 p R' = 2 - \alpha + 2R p^2(R - 2), \qquad \alpha = \mu\bigl[3(R - 1) + \gamma(\widetilde{S} - 3)\bigr] = 3\mu(R - 1 - \gamma) + \frac{\Gamma k}{g}.
\]
At any \(x_0 > 0\) where \(R(x_0) = 2\) and \(R'(x_0) = 0\), differentiating \(\alpha\) gives
\[
 \alpha_\sigma(x_0) = \Bigl[-3 + \gamma\bigl(-\widetilde{S}^2 + 5\widetilde{S} - 3\bigr)\Bigr]\mu^2 - \gamma v_k.
\]
Since \(\widetilde{S} > 2\) and \(\gamma < \frac{2}{\widetilde{S}}\), if \(-\widetilde{S}^2 + 5\widetilde{S} - 3 > 0\) the bracket is less than \(-3 + \frac{2}{\widetilde{S}}(-\widetilde{S}^2 + 5\widetilde{S} - 3) = -\frac{(2\widetilde{S} - 3)(\widetilde{S} - 2)}{\widetilde{S}} < 0\), so \(\alpha_\sigma(x_0) < 0\) and hence \(R''(x_0) = -\frac{\alpha_\sigma(x_0)}{\mu(x_0)} > 0\), ruling out a local maximum at height \(2\). At \(x = 0\), \(a_0 := f(0) > \sqrt{2}\), \((1 + \gamma(0))\mu(0) = a_0^2 - 1\), and \((\La_3 g)(0,0) = 0\) gives \(3R(0) + \gamma(0)\widetilde{S}(0) = \frac{3a_0^2 - 1}{\mu(0)}\). Since \(\widetilde{S}(0) \ge R(0)\),
\[
 R(0) \le \frac{3a_0^2 - 1}{2\mu(0) + a_0^2 - 1} < 2,
\]
because \(4\mu(0) > a_0^2 + 1\) holds from \(\mu(0) > \frac{1}{2}(a_0^2 - 1)\) (as \(\gamma(0) < 1\)) when \(a_0^2 \ge 3\), and from \(\mu(0) \ge 2 - \frac{\sqrt{2}}{a_0} > 1\) (Proposition~\ref{prop:coercivity-1d}) when \(2 < a_0^2 < 3\).

At \(w(x) = \sqrt{2}\,\sech x\) (with \(\tau = \tanh x\)), direct computation yields \(R_w(0) = \frac{5}{3}\), \(r_w(0) = \frac{183}{125} < \frac{5}{3}\), and for \(x > 0\), \(R_w(x) = 2 - \frac{x - \tau}{x\tau^2} < 2\) and \(3(\Gamma^2 w)^2 - 2(\Gamma w)(\Gamma^3 w) = \frac{w^2}{x^6}[(3 - 2\tau^2)x^2 - 3\tau^2]\). Expanding \(\sinh^2 x = \sum_{n=1}^\infty \frac{2^{2n-1}}{(2n)!}x^{2n}\) gives
\[
 \cosh^2 x\bigl[(3 - 2\tau^2)x^2 - 3\tau^2\bigr] = \sum_{m=3}^{\infty} \frac{2^{2m-3}}{(2m)!}\bigl(2m(2m - 1) - 12\bigr)x^{2m} > 0,
\]
so \(r_w < \frac{3}{2} < \frac{5}{3}\) on \([0,\infty)\). By continuity on \((0, \sqrt{3}]\), we obtain \(1 < R < 2\) everywhere, and proving \(\sup_{x\ge 0} r(x) < \frac{5}{3}\) reduces to ruling out a solution \(U\) in \(\{U_\omega : 0 < \omega < \sqrt{3}\}\) with \(1 < R < 2\), \(r \le \frac{5}{3}\) on \([0,\infty)\), and \(r(x_0) = \frac{5}{3}\) at some \(x_0 \ge 0\).

Write \(\widehat a(\sigma)=\Gamma g/g\). At such a point \(x_0 \ge 0\), set \(a=\widehat a(x_0^2/2)\), \(C = \frac{6f(x_0)^2}{a R(x_0)}\), \(M_j = \frac{(\Gamma^j g)(x_0)}{a^j g(x_0)}\) (\(j \ge -1\)), and \(s_j = \frac{(\Gamma^j k)(x_0)}{a^j g(x_0)}\) (\(j \ge 0\)), so \(M_{-1} = R(x_0)\), \(M_0 = M_1 = 1\), and \(M_2 = \frac{5}{3}\). By~\eqref{eq:bernstein}, the linear functionals \(I_g(t^j) = M_j\) and \(I_k(t^j) = s_j\) satisfy \(0 \le I_k(p) \le I_g(p)\) whenever \(t p(t) \ge 0\) on \([0,\infty)\). Nonnegativity of the \(3\times 3\) Hankel determinant \(\det(M_{i+j-1})_{0\le i,j\le 2} \ge 0\) gives
\begin{equation}\label{eq:gram-bound}
 (R - 1)\left(M_3 - \frac{25}{9}\right) \ge \frac{4}{9}.
\end{equation}
We also record the differentiation identity and the \(\Gamma^j\)-derivatives of \(2\sigma\Gamma g - g = f - f^3 + k\):
\begin{equation}\label{eq:norm-deriv}
 \begin{gathered}
 \frac{1}{\widehat a}\partial_\sigma\left(\frac{\Gamma^j g}{\widehat a^j g}\right) = \bigl(1 + j(r - 1)\bigr)\frac{\Gamma^j g}{\widehat a^j g} - \frac{\Gamma^{j+1} g}{\widehat a^{j+1} g}, \\
 x^2\Gamma^{j+1} g - (2j + 1)\Gamma^j g = \Gamma^j(f - f^3) + \Gamma^j k.
 \end{gathered}
\end{equation}

We first exclude \(x_0 = 0\).

\begin{lemma}\label{lem:axis}
If \(U\) in \(\{U_\omega : 0 < \omega < \sqrt{3}\}\) satisfies \(1 < R < 2\) and \(r \le \frac{5}{3}\) on \([0,\infty)\), then \(r(0) < \frac{5}{3}\).
\end{lemma}
\begin{proof}
Suppose \(r(0) = \frac{5}{3}\). From \(r_\sigma(0) \le 0\) and~\eqref{eq:norm-deriv} at \(j = 2\), we get \(M_3 \ge \frac{35}{9}\). Dividing the second identity of~\eqref{eq:norm-deriv} at \(x = 0\) by \(a^j g(0)\) for \(j = 1, 2, 3\) gives \((3 + s_1)a = 3f(0)^2 - 1\), \(\frac{25}{3} + s_2 = 3 + s_1 + C\), and \(7M_3 + s_3 = \frac{5}{3}(3 + s_1) + (3 + \frac{1}{R})C\). Eliminating \(C = \frac{16}{3} + s_2 - s_1\), using \(s_3 \ge \frac{s_2^2}{s_1}\) (Cauchy--Schwarz on \(I_k\)), completing the square in \(s_2\), and noting \(0 < s_1 < 1 < R\) yields
\[
 7M_3 = 21 + \frac{16}{3R} - \left(s_3 - \left(3 + \frac{1}{R}\right)s_2 + \left(\frac{4}{3} + \frac{1}{R}\right)s_1\right)
 < 21 + \frac{16}{3R} + \frac{5}{3},
\]
so \(21M_3 < 68 + \frac{16}{R} < 84\), whence \(M_3 < 4\). By~\eqref{eq:gram-bound}, \((R - 1)\frac{11}{9} > \frac{4}{9}\), so \(R > \frac{15}{11}\), and substituting back gives the contradiction \(\frac{245}{3} \le 21M_3 < 68 + \frac{16}{15/11} = \frac{1196}{15} < \frac{245}{3}\).
\end{proof}

Now suppose \(r\) attains its maximum \(\frac{5}{3}\) at \(x_0 > 0\), so \(r_\sigma(x_0) = 0\) and \(r_{\sigma\sigma}(x_0) \le 0\). By~\eqref{eq:norm-deriv}, \(M_3 = \frac{35}{9}\) and \(M_4 \le \frac{35}{3}\); then~\eqref{eq:gram-bound} yields \(R \ge \frac{7}{5}\). Set \(z = x_0^2 a > 0\) and \(Y = (1 - \frac{1}{R})z\). Evaluating~\eqref{eq:norm-deriv} at \(x_0\) for \(j = 0, 1, 2, 3\) yields
\begin{equation}\label{eq:substitutions}
 \begin{gathered}
 \frac{1}{a} = \frac{C R}{6} + \frac{z - 1 - s_0}{R}, \qquad
 s_1 = \frac{5}{3}z - 3 - \frac{1}{a} + \frac{C R}{2}, \\
 s_2 - s_1 = C - \frac{16}{3} + \frac{20}{9}z, \\
 z M_4 = \frac{245}{9} + \frac{5}{3}\left(\frac{1}{a} - \frac{C R}{2}\right) - \left(3 + \frac{1}{R}\right)C + s_3.
 \end{gathered}
\end{equation}
Eliminating \(\frac{1}{a} - \frac{C R}{2}\) and \(z\) from \(z(M_4 - \frac{35}{3}) \le 0\), and differentiating \(V_k = 2\sigma\frac{\Gamma^2 k}{k} - \frac{\Gamma k}{k} - 1 + 3f^2\) using \((V_k)_\sigma(x_0) \le 0\) (Proposition~\ref{prop:order}), we obtain
\begin{align}
 D := \frac{z}{a^2}r_{\sigma\sigma}(x_0) &= \frac{8}{9} + \left(1 - \frac{1}{R}\right)C + \frac{7}{3}s_1 - 4s_2 + s_3 \le 0, \label{eq:curv-bound}\\
 \mathcal{V} := \frac{1}{a^2}(V_k)_\sigma(x_0) &= -C + \frac{3s_2}{s_0} - \frac{s_1^2}{s_0^2} - z\left(\frac{s_3}{s_0} - \frac{s_1 s_2}{s_0^2}\right) \le 0. \label{eq:potential-bound}
\end{align}

Using \(24(t - t^2) \le (t - 3)^2\) gives \((I_g - I_k)(t - t^2) \le \frac{1}{24}I_g((t - 3)^2) = \frac{7}{36}\), so \(s_2 - s_1 \le \frac{2}{3} + \frac{7}{36} = \frac{31}{36}\) and~\eqref{eq:substitutions} gives \(z \le \frac{223}{80} - \frac{9}{20}C\). On the other hand, substituting \(s_3 \ge \frac{10}{3}s_2 - \frac{25}{9}s_1\) (from \(I_k(t(t - \frac{5}{3})^2) \ge 0\)) and \(C = s_2 - s_1 + \frac{16}{3} - \frac{20}{9}z\) into~\eqref{eq:curv-bound} yields
\[
 \begin{aligned}
 0 \ge D &\ge \frac{16}{3} - \frac{6}{R} - \frac{20}{9}Y + \left(\frac{13}{9} - \frac{1}{R}\right)(1 - s_1) + \left(\frac{1}{R} - \frac{1}{3}\right)\left(\frac{5}{3} - s_2\right) \\
 &> \frac{16}{3} - \frac{6}{R} - \frac{20}{9}Y,
 \end{aligned}
\]
and hence
\begin{equation}\label{eq:z-basic}
 z > \frac{12}{5} - \frac{3}{10(R - 1)} \ge \frac{33}{20}, \qquad z \le \frac{223}{80} - \frac{9}{20}C.
\end{equation}
Set \(N = 1 - s_1 > 0\), \(e = s_1 - s_0 > 0\), \(\delta = s_2 - s_1 > 0\), and \(d = \delta - \frac{2}{3}\). Cauchy--Schwarz for \(I_g - I_k\) gives \((N + e)(N - d) \ge N^2\), whence
\begin{equation}\label{eq:d-bound}
 d \le \frac{N e}{N + e} \le \frac{1 - s_0}{4}.
\end{equation}
Splitting \(R - 1 = (I_k + (I_g - I_k))(\frac{(t - 1)^2}{t}) \ge \frac{e^2}{s_1} + \frac{e^2}{N} \ge 4e^2\) gives \(e < \frac{1}{2}\) since \(R < 2\). Eliminating \(\frac{1}{a}\) in~\eqref{eq:substitutions} gives
\begin{equation}\label{eq:mass-balance}
 \begin{aligned}
 z &= \frac{27}{10} + \frac{9}{20}(d - C), &\qquad
 e &= \frac{1}{2}\left(R - \frac{7}{5}\right) + K C + \ell d + (R - 1)N, \\
 K &= \frac{1}{3}R^2 - \frac{3}{4}R + \frac{9}{20} \ge \frac{4}{75}, &\qquad \ell &= \frac{3}{4}R - \frac{9}{20}.
 \end{aligned}
\end{equation}

Integrating the energy along \(y = 0\) from \(x_0\) to \(\infty\) provides lower bounds on \(Y\) and \(R\).

\begin{lemma}\label{lem:energy-bound}
Under the hypotheses of Lemma~\ref{lem:axis}, if \(r(x_0) = \frac{5}{3}\) at some \(x_0 > 0\), then
\begin{equation}\label{eq:energy-bound}
 Y + \frac{1}{12}R^2 C \ge 1 + s_0\frac{(R - 1)^2}{R(\frac{5}{3}R - 1)}.
\end{equation}
In particular, if \(C \le 1\), then \(R > \frac{3}{2}\) and \(R \ge \frac{8}{5} - \frac{1}{10}(1 - s_0)\); if \(C \le 2\), then \(R > \frac{29}{20}\).
\end{lemma}
\begin{proof}
Set \(A(\sigma) = f\Gamma g - g^2 = (R - 1)g^2 > 0\). Writing \(f(\sigma) = \int_0^\infty e^{-t\sigma}\,d\nu(t)\) via~\eqref{eq:bernstein}, we find
\[
 2(\Gamma^j A)(\sigma) = \int_0^{\infty}\int_0^{\infty} (t_1 + t_2)^j (t_1 - t_2)^2 e^{-(t_1 + t_2)\sigma}\,d\nu(t_1)\,d\nu(t_2) \ge 0.
\]
Thus \(\log A\) is convex (Lemma~\ref{lem:positive-derivatives}), so \(A(\tau) \ge A(\sigma_0)\exp(-\frac{(\Gamma A)(\sigma_0)}{A(\sigma_0)}(\tau - \sigma_0))\) for \(\tau \ge \sigma_0 = \frac{x_0^2}{2}\), giving \(\int_{\sigma_0}^\infty A(\tau)\,d\tau \ge \frac{A(\sigma_0)^2}{(\Gamma A)(\sigma_0)} = \frac{g(x_0)^2}{a}\frac{(R - 1)^2}{\frac{5}{3}R - 1}\). For \(E_f(\sigma) = \frac{1}{2}f'(x)^2 - V(f(x))\), \((E_f)_\sigma = -g k\), \(\frac{k}{g} \le s_0\) on \([\sigma_0, \infty)\), and \(\Gamma(f g) = 2g^2 + A\) give
\[
 \begin{aligned}
 2E_f(\sigma_0) &= 2\int_{\sigma_0}^{\infty} g k\,d\tau \le s_0\left(f(x_0)g(x_0) - \int_{\sigma_0}^{\infty} A\,d\tau\right) \\
 &\le \frac{s_0 g(x_0)^2}{a}\left(R - \frac{(R - 1)^2}{\frac{5}{3}R - 1}\right).
 \end{aligned}
\]
On the other hand,~\eqref{eq:substitutions} yields \(\frac{a}{g(x_0)^2}(2E_f(\sigma_0)) = R(-Y + 1 + s_0 - \frac{1}{12}R^2 C)\); comparing gives~\eqref{eq:energy-bound}.

If \(R \in [\frac{7}{5}, \frac{8}{5}]\), multiplying~\eqref{eq:energy-bound} by \(R\) and inserting \(z \le \frac{27}{10} + \frac{9}{20}(\frac{1 - s_0}{4} - C)\), together with \(\frac{1}{12}R^3 - \frac{9}{20}(R - 1) < \frac{1}{14}\) and \(\frac{9}{80}(R - 1) < \frac{1}{14}\), yields \(\frac{17}{10}R \ge \frac{27}{10} + s_0\frac{(R - 1)^2}{\frac{5}{3}R - 1} - \frac{C + (1 - s_0)}{14}\). If \(C \le 2\), testing \(R = \frac{29}{20}\) gives \(\frac{17}{10}\cdot\frac{29}{20} = \frac{493}{200} < \frac{27}{10} - \frac{3}{14} = \frac{87}{35}\), so \(R > \frac{29}{20}\). If \(C \le 1\), then \(\frac{17}{10}R\ge\frac{27}{10}-\frac17>\frac{51}{20}\) gives \(R>\frac32\), so we may use \(\frac{(R - 1)^2}{\frac{5}{3}R - 1} \ge \frac{1}{6}\) to obtain \(\frac{17}{10}R \ge \frac{293}{105} - \frac{5}{21}(1 - s_0) > \frac{17}{10}(\frac{8}{5} - \frac{1}{10}(1 - s_0))\), proving both claims.
\end{proof}

Integrating backward from \(\sigma_0\) to \(0\) yields a lower bound on \(C\) for \(R \ge \frac{3}{2}\).

\begin{lemma}\label{lem:backward-bound}
Under the hypotheses of Lemma~\ref{lem:energy-bound}, if \(R \ge \frac{3}{2}\), then \(C \ge \frac{8}{15}(1 + \frac{1}{3}s_0)\).
\end{lemma}
\begin{proof}
On \([0, \frac{z}{2}]\), set \(H(s) = \frac{g(\sigma_0 - s/a)}{g(\sigma_0)}\) and \(h(s) = (\log H)'(s) = \frac{\widehat a(\sigma_0 - s/a)}{a}\). Since \(\widehat a_\sigma = -(r - 1)\widehat a^2\) with \(0 \le r - 1 \le \frac{2}{3}\), we have \(h(0) = 1\) and \(0 \le h'(s) \le \frac{2}{3}h(s)^2\). Putting \(A_0 = h(\frac{z}{2}) \ge 1\) and \(v = A_0^{-1/2} \in [\sqrt{1 - \frac{z}{3}}, 1]\), integrating \(h(s) \le \min\{A_0, (1 - \frac{2}{3}s)^{-1}\}\) over \([0, s_*]\) and \([s_*, \frac{z}{2}]\) (with \(s_* = \frac{3}{2}(1 - v^2)\)) yields \(\int_0^{z/2} H(s)\,ds \le \frac{1}{v}(2 + \exp(\frac{3}{2} - \frac{3 - z}{2v^2}) - 3v)\). Inserting this into \(f(0) = f(x_0)(1 + \frac{1}{R}\int_0^{z/2} H(s)\,ds)\) gives
\[
 \frac{R f(0)}{f(x_0)\sqrt{A_0}} \le \varphi(v) := 2 + \exp\left(\frac{3}{2} - \frac{3 - z}{2v^2}\right) - (3 - R)v.
\]
Since \(\varphi''(v) = \frac{(z - 3)(3v^2 + z - 3)}{v^6}\exp(\frac{3}{2} - \frac{3 - z}{2v^2}) \le 0\) on \([\sqrt{1 - \frac{z}{3}}, 1]\), concavity gives \(\varphi(v) \le \varphi(1) + \varphi'(1)(v - 1) \le B(z) := \max\{R - 1 + e^{z/2},\ 2 + (z - 2)e^{z/2}\}\). At \(x = 0\), \((\La_3 g)(0,0) = 0\) gives \(3f(0)^2 = 1 + 3\widehat a(0) + (\Gamma k)(0)/g(0) > (3 + s_0)a A_0\), and combining with \(f(x_0)^2 = \frac{a R C}{6}\) yields \(C B(z)^2 \ge 6R(1 + \frac{1}{3}s_0)\).

Put \(Z(s) = \frac{223}{80} - \frac{9}{20}s\) and \(\bar{s} = \frac{8}{15}(1 + \frac{1}{3}s_0) \in (\frac{8}{15}, \frac{32}{45})\). On \((0, \bar{s}]\), \(s B(Z(s))^2\) is strictly increasing in \(s\), and at \(Z(\bar{s}) \le Z(\frac{8}{15}) = \frac{1019}{400}\) we have \(B(Z(\bar{s})) < R + \frac{13}{5}\). Since \(z \le Z(C)\) by~\eqref{eq:z-basic}, assuming \(C < \bar{s}\) gives \(6R(1 + \frac{1}{3}s_0) \le C B(Z(C))^2 < \frac{8}{15}(1 + \frac{1}{3}s_0)(R + \frac{13}{5})^2\), contradicting \(\frac{6R}{(R + 13/5)^2} \ge \frac{900}{1681} > \frac{8}{15}\) for \(R \in [\frac{3}{2}, 2]\). Thus \(C \ge \bar{s}\).
\end{proof}

Finally, we rule out an interior maximum \(x_0 > 0\), completing the proof of Lemma~\ref{lem:derivative-ratios}.

\begin{lemma}\label{lem:interior}
If \(U\) in \(\{U_\omega : 0 < \omega < \sqrt{3}\}\) satisfies \(1 < R < 2\) and \(r \le \frac{5}{3}\) on \([0,\infty)\), then \(r(x) < \frac{5}{3}\) for all \(x > 0\).
\end{lemma}
\begin{proof}
Suppose \(r(x_0) = \frac{5}{3}\) at \(x_0 > 0\), and form \(\mathcal{W} := z D + s_0\mathcal{V} \le 0\) from~\eqref{eq:curv-bound}--\eqref{eq:potential-bound} (cancelling \(z s_3\)):
\[
 \mathcal{W} = z\left(\frac{8}{9} + \left(1 - \frac{1}{R}\right)C + \frac{7}{3}s_1 - 4s_2\right) - s_0 C + 3s_2 + \frac{s_1}{s_0}\bigl((z - 1)s_1 + z\delta\bigr).
\]
Using \(\frac{s_1}{s_0} = 1 + \frac{e}{s_0} > 1\), \(s_0^{-1} > 1\), and \(z > 1\) gives \(\frac{e}{s_0}((z - 1)s_1 + z\delta) > e(z - 1 + z\delta)\). Substituting \(s_0 = 1 - N - e\), \(s_1 = 1 - N\), \(s_2 = 1 - N + d + \frac{2}{3}\), subtracting \(\frac{5}{2}(e - \frac{1}{2}(R - \frac{7}{5}) - K C - \ell d - (R - 1)N) = 0\), and inserting \(z = \frac{27}{10} + \frac{9}{20}(d - C)\) into \(-\frac{16}{9}z\) yields \(0 \ge \mathcal{W} > B_0 + c_1 N + c_2 e - \beta d\), where
\[
 \begin{aligned}
 B_0 &= -\frac{4}{5} + C\left(Y - \frac{1}{5} + \frac{5}{2}K\right) + \frac{5}{4}\left(R - \frac{7}{5}\right), \qquad
 \beta = 3z - \frac{11}{5} - \frac{5}{2}\ell - z e, \\
 c_1 &= \frac{2}{3}z - 2 + C + \frac{5}{2}(R - 1), \qquad c_2 = \frac{5}{3}z - \frac{7}{2} + C.
 \end{aligned}
\]
When \(C \le 1\), write \(Y = Y_0 + \frac{9}{20}(1 - \frac{1}{R})d\) with \(Y_0 = (1 - \frac{1}{R})(\frac{27}{10} - \frac{9}{20}C)\), replacing \(Y\) by \(Y_0\) in \(B_0\) and \(\beta\) by \(\tilde{\beta} = \beta - \frac{9}{20}(1 - \frac{1}{R})C\) (set \(\tilde{\beta} = \beta\) for \(C > 1\)).

We check \(c_1 N + c_2 e - \tilde{\beta} d \ge \frac{1}{4}(1 - s_0)\):
\begin{itemize}
\item If \(d \le 0\), then \(e < \frac{1}{2}\) and~\eqref{eq:z-basic} give \(\tilde{\beta} > \frac{197}{40} - \frac{3}{4(R-1)} - \frac{15}{8}R - \frac{9}{40} > 0\), so \(-\tilde{\beta} d \ge 0\), while \(c_1 > 1\) and \(c_2 > \frac{1}{2}\).
\item If \(d > 0\), then~\eqref{eq:d-bound} and \((5N - 4e)^2 \ge 0\) give \(d \le \frac{25}{81}N + \frac{16}{81}e\). With \(\tilde{\beta} \le \beta_0 := 3z - \frac{11}{5} - \frac{5}{2}\ell\) and \(\frac{27}{10} - \frac{9}{20}C < z \le \frac{223}{80} - \frac{9}{20}C\), we get
\[
 c_1 - \frac{25}{81}\beta_0 \ge \frac{67}{60}C + \frac{665}{216}R - \frac{31693}{6480} > \frac{1}{4}, \quad
 c_2 - \frac{16}{81}\beta_0 > \frac{31}{60}C + \frac{10}{27}R - \frac{157}{405} > \frac{1}{4},
\]
evaluated at \((C, R) = (\frac{8}{15}, \frac{3}{2})\) (for \(C \le 1\)) and \((1, \frac{7}{5})\) (for \(C > 1\)).
\end{itemize}
Thus \(\mathcal{W} > B_0 + \frac{1}{4}(1 - s_0)\), which contradicts \(\mathcal{W} \le 0\) in all three ranges of \(C\):
\begin{enumerate}
\item For \(C \le 1\), Lemmas~\ref{lem:energy-bound} and~\ref{lem:backward-bound} give \(R > \frac{3}{2}\), \(R \ge \frac{8}{5} - \frac{1}{10}(1 - s_0)\), and \(C \ge \frac{8}{15}(1 + \frac{1}{3}s_0)\); since \(Y_0 - \frac{1}{5} + \frac{5}{2}K \ge \frac{71}{80} - \frac{3}{20}C\) for \(R \ge \frac{3}{2}\), minimizing the concave quadratic in \(C\) at the left endpoint and \(s_0 = 1\) yields \(\mathcal{W} > -\frac{11}{20} + \frac{1}{8}(1 - s_0) + C(\frac{71}{80} - \frac{3}{20}C) \ge \frac{71}{13500} > 0\).
\item For \(1 < C \le 2\), Lemma~\ref{lem:energy-bound} gives \(R > \frac{29}{20}\) and \(Y \ge 1 - \frac{1}{12}R^2 C\), whence \(\mathcal{W} > -\frac{4}{5} + C(\frac{4}{5} + \frac{5}{2}K - \frac{1}{12}C R^2) + \frac{5}{4}(R - \frac{7}{5}) \ge \frac{73}{1600} > 0\), minimized at \((C, R) = (1, \frac{29}{20})\).
\item For \(C > 2\), \(R \ge \frac{7}{5}\), \(Y > \frac{33}{70}\), and \(K \ge \frac{4}{75}\) give \(\mathcal{W} > -\frac{4}{5} + 2(\frac{33}{70} - \frac{1}{5} + \frac{5}{2}\cdot\frac{4}{75}) = \frac{1}{105} > 0\). \qedhere
\end{enumerate}
\end{proof}

\section{Bounds for the maximum of the radial ground state}\label{app:height}

As a byproduct of Lemma~\ref{lem:dim-raising}, we establish explicit two-sided bounds for \(M = Q(0)\).

\begin{proposition}\label{prop:Q-height}
The radial ground state \(Q \in C^2([0,\infty))\) of~\eqref{eq:pde} satisfies \(2 < Q(0) < \frac{4}{\sqrt{3}} < \frac{58}{25}\).
\end{proposition}
\begin{proof}
The lower bound \(M > 2\) was proved in Proposition~\ref{prop:coercivity-radial}. For the upper bound, recall Weinstein's variational characterization~\cite{Wein}:
\[
 \|Q\|_{L^4(\R^2)}^4 = \inf_{\varphi \in H^1(\R^2)\setminus\{0\}} \frac{(\|\nabla\varphi\|_{L^2(\R^2)}^2 + \|\varphi\|_{L^2(\R^2)}^2)^2}{\|\varphi\|_{L^4(\R^2)}^4}.
\]
Testing with \(\varphi(x,y) = (1 + \frac{5}{12}(x^2 + y^2))^{-2}\) (giving \(\|\varphi\|_{L^2(\R^2)}^2 = \|\nabla\varphi\|_{L^2(\R^2)}^2 = \frac{4\pi}{5}\) and \(\|\varphi\|_{L^4(\R^2)}^4 = \frac{12\pi}{35}\)) yields \(\|Q\|_{L^4(\R^2)}^4 \le \frac{112\pi}{15}\).

Suppose \(M^2 \ge \frac{16}{3}\) and set \(s = \frac{1}{M^2 - 1} \in (0, \frac{3}{13}]\), \(F_0(\sigma) = \frac{Q(\sqrt{2\sigma})}{M}\), \(h = F_0^4\), and \(H_0(\sigma) = \frac{1}{s}\int_\sigma^\infty h(\tau)\,d\tau\). Differentiating \(2(\sigma F_0')' = F_0 - (1 + \frac{1}{s})F_0^3\) at \(\sigma = 0\) gives \(n_j := (s\Gamma)^j h(0) = (s\Gamma)^{j+1} H_0(0)\) as \(n_0 = 1\), \(n_1 = 2\), \(n_2 = \frac{9 + 2s}{2}\), and \(n_3 = \frac{69 + 39s + 2s^2}{6}\). Applying Lemma~\ref{lem:positive-derivatives} to \(H_0\) at \(\sigma = 0\) with \(p(t) = (1 - s t + \frac{1}{5}s^2 t^2)^2 \ge 0\) yields
\[
 n_{-1} := H_0(0) \ge 2n_0 - \frac{7}{5}n_1 + \frac{2}{5}n_2 - \frac{1}{25}n_3 = \frac{27}{50} + \frac{7}{50}s - \frac{1}{75}s^2 \ge \frac{27}{50} + \frac{2}{15}s
\]
for \(s \in (0, \frac{3}{13}]\). Combining with \(\frac{112\pi}{15} \ge \|Q\|_{L^4(\R^2)}^4 = 2\pi\frac{(1+s)^2}{s}n_{-1}\) yields the contradiction
\[
 \frac{27}{50} \le \frac{56s}{15(1 + s)^2} - \frac{2}{15}s \le \left.\left(\frac{56s}{15(1 + s)^2} - \frac{2}{15}s\right)\right|_{s = 3/13} = \frac{1119}{2080} < \frac{27}{50}. \qedhere
\]
\end{proof}

\medskip

\begin{center}
\textbf{Acknowledgments.}
\end{center}

Juncheng Wei was supported by the National Key R\&D Program of China
  2022YFA1005602 and the Hong Kong General Research Fund
  ``New frontiers in singular limits of nonlinear partial differential equations.''
Wen Yang was partially supported by the National Key R\&D Program of
  China 2022YFA1006800, NSFC grant 12531010, FDCT grant 0070/2024/RIA1,
  and University of Macau research grants UMDF-TISF/2025/006/FST,
  MYRG-GRG2025-00051-FST, and MYRG-GRG2026-00034-FSC.
\medskip

\noindent {\bf Delaration of AI tools}. The authors used ChatGPT 6.2 to explore the proof. They did not
treat its output as a mathematical authority. The authors independently
verified all theorem statements and proofs and take full responsibility
for the contents of the paper.

\end{document}